\documentclass[10pt]{article}

\usepackage[a4paper]{geometry}
\usepackage[utf8]{inputenc}

\usepackage{authblk}

\usepackage{graphicx}
\graphicspath{{img/}}

\usepackage{amsmath}
\usepackage{amssymb}
\usepackage{amsthm}
\usepackage{mathtools}

\usepackage{bbm}
\usepackage{accents}

\usepackage[acronym,nogroupskip,sort=none]{glossaries-extra}
\usepackage{subcaption}
\usepackage{enumitem}

\usepackage[svgnames]{xcolor}

\usepackage{hyperref}
\hypersetup{
	colorlinks=true,
	linkcolor=Navy
}
\usepackage[capitalise,nameinlink,noabbrev]{cleveref}
 \setabbreviationstyle[acronym]{long-short}

\newacronym{AA}{AA}{Applied Analysis}
\newacronym{AMI}{AMI}{Adjusted Mutual Information}
\newacronym{BMC}{BMC}{Block Markov Chain}
\newacronym[\glslongpluralkey={Block Markov Decision Processes}]{BMDP}{BMDP}{Block Markov Decision Process}
\newacronym{CASA}{CASA}{Centre for Analysis, Scientific Computing and Applications}
\newacronym{CAIC}{CAIC}{Consistent Akaike Information Criterion}
\newacronym{CPSRL}{CPSRL}{Clustered Posterior Sampling for Reinforcement Learning}
\newacronym{CQT}{CQT}{Coherence \& Quantum Technology}
\newacronym{CWI}{CWI}{National Research Institute for Mathematics and Computer Science}
\newacronym{CUDA}{CUDA}{Compute Unified Device Architecture}
\newacronym{DNA}{DNA}{Deoxyribonucleic acid}
\newacronym{DIAM}{DIAM}{Applied Mathematics}
\newacronym{ERRG}{ERRG}{Erd\"{o}s--R\'{e}nyi Random Graph}
\newacronym{EEMCS}{EEMCS}{Electrical Engineering, Mathematics \&{} Computer Science}
\newacronym{EURANDOM}{EURANDOM}{European Institute for Statistics, Probability, Stochastic Operations Research and their Applications}
\newacronym{GPU}{GPU}{Graphics Processing Unit}
\newacronym{HMM}{HMM}{Hidden Markov Model}
\newacronym{INSY}{INSY}{Intelligent Systems}
\newacronym{KS}{KS}{Kesten-Stigum}
\newacronym{LMAB}{LMAB}{Latent Multi-Armed Bandit}
\newacronym{LSBM}{LSBM}{Labeled Stochastic Block Model}
\newacronym{MAB}{MAB}{Multi-Armed Bandit}
\newacronym{MC}{MC}{Markov Chain}
\newacronym{MCS}{M\&{}CS}{Mathematics and Computer Science}
\newacronym[\glslongpluralkey={Markov Decision Processes}]{MDP}{MDP}{Markov Decision Process}
\newacronym{MI}{MI}{Mutual Information}
\newacronym{NAS}{NAS}{Network Architectures and Services}
\newacronym{PSRL}{PSRL}{Posterior Sampling for Reinforcement Learning}
\newacronym{PROB}{PROB}{Probability}
\newacronym[\glslongpluralkey={Partially Observable Markov Decision Processes}]{POMDP}{POMDP}{Partially Observable Markov Decision Process}
\newacronym{PyPI}{PyPI}{Python Package Index}
\newacronym[\glslongpluralkey={Rich Observation Markov Decision Processes}]{ROMDP}{ROMDP}{Rich Observation Markov Decision Process}
\newacronym{RL}{RL}{Reinforcement Learning}
\newacronym{SBM}{SBM}{Stochastic Block Model}
\newacronym{SNR}{SNR}{Signal to Noise Ratio}
\newacronym{SPOR}{SPOR}{Statistics, Probability, and Operations Research}
\newacronym{SOR}{SOR}{Stochastic Operations Research}
\newacronym{SRW}{SRW}{Simple Random Walk}
\newacronym{ST}{ST}{Software Technology}
\newacronym{STO}{STO}{Stochastics}
\newacronym{STAT}{STAT}{Statistics}
\newacronym{SVD}{SVD}{Singular Value Decomposition}
\newacronym{TS}{TS}{Thompson Sampling}
\newacronym{TUDelft}{TU Delft}{Delft University of Technology}
\newacronym{TUe}{TU/e}{Eindhoven University of Technology}
\newacronym{UCB}{UCB}{Upper Confidence Bound}
\newacronym{UTQ}{UTQ}{University Teaching Qualification}
\newacronym{QCE}{Q\&{}CE}{Quantum \& Computer Engineering}
\newacronym{QED}{QED}{Quality--and--Efficiency--Driven}
\newacronym{WiCoS}{WiCoS}{Wireless Communication and Sensing}
\newacronym[longplural={Spatialized Random Graphs}]{SRG}{SRG}{Spatialized Random Graph}
\newacronym[longplural={Random Sequential Adsorption}]{RSA}{RSA}{Random Sequential Adsorption}
 
\newcommand{\eqdef}{\vcentcolon=}

\newcommand{\mf}[1]{\mathfrak{#1}}
\newcommand{\mbf}[1]{\mathbf{#1}}
\newcommand{\msf}[1]{\mathsf{#1}}
\newcommand{\mcA}{\mathcal{A}}
\newcommand{\mcB}{\mathcal{B}}

\newcommand{\mcE}{\mathcal{E}}

\newcommand{\mcH}{\mathcal{H}}
\newcommand{\mcI}{\mathcal{I}}

\newcommand{\mcP}{\mathcal{P}}

\newcommand{\mcX}{\mathcal{X}}
\newcommand{\mcY}{\mathcal{Y}}

\newcommand{\mbbP}{\mathbb{P}}
\newcommand{\mbbE}{\mathbb{E}}

\newcommand{\mbbN}{\mathbb{N}}
\newcommand{\mbbR}{\mathbb{R}}

\newcommand{\mbbQ}{\mathbb{Q}}

\newcommand{\mbbZ}{\mathbb{Z}}
\newcommand{\indicator}[1]{\mathbbm{1}\{#1\}}

\newcommand{\window}[2]{[#1\pm#2]}
\newcommand{\traj}[2]{#1\mkern-1.0mu\langle #2\rangle}

\newcommand{\pinningSetFixed}{\mathfrak{P}}
\newcommand{\actFixed}{\mathfrak{T}}
\newcommand{\forbiddenSet}{\mathfrak{F}}
\newcommand{\horizon}{\Theta}

\newcommand{\tLeft}[1]{t^{\smash{(#1)}}_-}
\newcommand{\tRight}[1]{t^{\smash{(#1)}}_+}
\newcommand{\tLeftRight}[1]{t^{(#1)}_{\pm}}
\newcommand{\sLeft}[1]{s^{\smash{(#1)}}_-}
\newcommand{\sRight}[1]{s^{\smash{(#1)}}_+}
\newcommand{\sLeftRight}[1]{s^{(#1)}_{\pm}}
\newcommand{\ordComp}[1]{S^{\smash{(#1)}}}
\newcommand{\ordCompInt}[1]{S^{(#1)}_{\mathrm{int}}}
\newcommand{\paddedOrdComp}[1]{S^{(#1)}_{\mathrm{buf}}}
\newcommand{\paddedOrdCompBoundary}[1]{\partial_{\pinningSetFixed}\paddedOrdComp{#1}}
\newcommand{\paddedOrdCompExterior}[1]{(\horizon \cup \pinningSetFixed)\setminus \paddedOrdComp{#1}}

\newcommand{\hitSetComp}[2]{\{\hitTimeComp{#1}{#2}{m'}\}_{m'}}
\newcommand{\hitTimeComp}[3]{h^{(#2,#3)}(#1)}
\newcommand{\hitVertexComp}[3]{y^{(#2,#3)}(#1)}
\newcommand{\hitTimeVertex}[3]{h^{(#3)}_{#1,#2}}
\newcommand{\nHits}[2]{N_{#1,#2}}
\newcommand{\nHitsFix}[2]{n_{#2}(#1)}
\newcommand{\nHitsCompFix}[2]{n^{(#2)}(#1)}
\newcommand{\sepRecords}[1]{\mf{I}^{(#1)}_{\mathrm{sep}}}

\newcommand{\avoidPast}[1]{\mcA_{#1}}
\newcommand{\avoidPastCompBuf}[2]{\mcA^{\mathrm{buf},(#2)}_{#1}}
\newcommand{\avoidPastCompInt}[2]{\mcA^{(#2)}_{#1}}

\newcommand{\pinning}[1]{\mcP_{#1}}
\newcommand{\pinningComp}[2]{\mcP_{#1}^{\partial_{\smash{\pinningSetFixed}},(#2)}}

\newcommand{\widthFixed}{\rho}

\newcommand{\PhiMixHit}{\Phi_1^{\mathrm{h}}}
\newcommand{\PhiMixPin}{\Phi_1^{\mathrm{p}}}
\newcommand{\PhiColHit}{\Phi_2^{\mathrm{h}}}
\newcommand{\PhiColPin}{\Phi_2^{\mathrm{p}}}

\newcommand{\condProb}[2]{\mathbb{P}[#1\mid #2]}
\newcommand{\condProbbig}[2]{\mathbb{P}\big[#1\mid #2\big]}

\newcommand{\law}[1]{\mbbP[#1\in \,\cdot\,]}
\newcommand{\lawbig}[1]{\mbbP\bigl[#1\in\,\cdot\,\bigr]}

\newcommand{\lawUnder}[2]{#2[#1\in \,\cdot\,]}
\newcommand{\lawUnderbig}[2]{#2\bigl[#1\in \,\cdot\,\bigr]}

\newcommand{\statWeight}[1]{\Pi^Q(#1)}

\newcommand{\conditionalLaw}[2]{\mbbP[#1\in\,\cdot\mid #2]}
\newcommand{\conditionalLawbig}[2]{\mbbP\bigl[#1\in\,\cdot\mid #2\bigr]}

\newcommand{\conditionalLawUnder}[3]{#3[#1\in \, \cdot \mid #2]}
\newcommand{\conditionalLawUnderbig}[3]{#3\bigl[#1\in \, \cdot \mid #2\bigr]}

\newcommand{\condP}[1]{\mathbb{P}^{\smash{#1}}}
\newcommand{\condE}[1]{\mathbb{E}^{\smash{#1}}}

\newcommand{\mcAex}{\mcA^{\mathrm{ex}}}
\newcommand{\mcAred}{\mcA^{\mathrm{red}}}
\newcommand{\mcEin}{\mcE^{\mathrm{in}}}
\newcommand{\mcEex}{\mcE^{\mathrm{ex}}}

\newcommand{\avSeg}[1]{\mcA^{(#1)}_Y}
\newcommand{\avAll}{\mcA_Y}
\newcommand{\avAllSeg}[1]{\mcA^{\mathrm{all},(#1)}_Y}
\newcommand{\avWindow}[2]{\mcA^{(#1,#2)}_Y}
\newcommand{\recordEv}{\mcI_Y}
\newcommand{\recordEvSeg}[1]{\mcI^{(#1)}_Y}
\newcommand{\hitSeg}[1]{\mcH^{(#1)}_Y}
\newcommand{\hitSegWindow}[2]{\mcH^{(#1,#2)}_Y}
\newcommand{\pinWindows}[2]{\mcP^{(#1,<#2)}_Y}

\DeclarePairedDelimiterX{\TV}[1]{\lVert}{\rVert_{\textnormal{TV}}}{#1}
 \newtheorem{theorem}{Theorem}[section]
\newtheorem{corollary}[theorem]{Corollary}
\newtheorem{lemma}[theorem]{Lemma}
\newtheorem{proposition}[theorem]{Proposition}

\newtheorem{assumption}[theorem]{Assumption}
\newtheorem{remark}[theorem]{Remark}

\AddToHook{env/lemma/begin}{\crefalias{theorem}{lemma}}
\AddToHook{env/corollary/begin}{\crefalias{theorem}{corollary}}
\AddToHook{env/proposition/begin}{\crefalias{theorem}{proposition}}
\AddToHook{env/definition/begin}{\crefalias{theorem}{definition}}
\AddToHook{env/remark/begin}{\crefalias{theorem}{remark}}
\AddToHook{env/assumption/begin}{\crefalias{theorem}{assumption}}
\AddToHook{env/convention/begin}{\crefalias{theorem}{convention}}
\AddToHook{cmd/appendix/after}{\crefalias{section}{appendix}\crefalias{subsection}{subappendix}}

\crefname{theorem}{Theorem}{Theorems}
\crefname{lemma}{Lemma}{Lemmas}
\crefname{corollary}{Corollary}{Corollaries}
\crefname{proposition}{Proposition}{Propositions}
\crefname{definition}{Definition}{Definitions}
\crefname{assumption}{Assumption}{Assumptions}
\crefname{remark}{Remark}{Remarks}
\crefname{convention}{Convention}{Conventions}

\newlist{assumptionenum}{enumerate}{1} \setlist[assumptionenum]{label=(\roman*), ref=\thetheorem\,(\roman*)}
\crefname{assumptionenumi}{assumption}{assumptions}
\newlist{definitionenum}{enumerate}{1} \setlist[definitionenum]{label=(\roman*), ref=\thetheorem\,(\roman*)}
\crefname{definitionenumi}{definition}{definitions}
\newlist{lemmaenum}{enumerate}{1} \setlist[lemmaenum]{label=(\roman*), ref=\thetheorem\,(\roman*)}
\crefname{lemmaenumi}{lemma}{lemmas}
\newlist{propenum}{enumerate}{1} \setlist[propenum]{label=(\roman*), ref=\thetheorem\,(\roman*)}
\crefname{propenumi}{proposition}{propositions}
\newlist{corollaryenum}{enumerate}{1} \setlist[corollaryenum]{label=(\roman*), ref=\thetheorem\,(\roman*)}
\crefname{corollaryenumi}{corollary}{corollaries}
\newlist{defenum}{enumerate}{1}  
\hypersetup{
    pdftitle={Poisson approximation for windows around visits to a rare set by a conditioned Markov chain},
    pdfauthor={Thomas van Vuren, Jaron Sanders},
    pdfsubject={Poisson approximation for windows around visits to a rare set by a conditioned Markov chain},
    pdfkeywords={Poisson approximation, conditioned Markov chain, rare event, psi-mixing, Chen--Stein method}
}

\title{Poisson approximation for windows around visits to a rare set by a conditioned Markov chain}
\author{Thomas van Vuren\thanks{Corresponding author: \href{mailto:t.p.a.v.vuren@tue.nl}{t.p.a.v.vuren@tue.nl}}\ }
\author{Jaron Sanders}
\affil{Department of Mathematics and Computer Science, Eindhoven University of Technology, Eindhoven, The Netherlands}

\begin{document}

\maketitle

\begin{abstract}
We study fixed-length windows around visits to a rare set in a finite trajectory of a Markov chain.
The underlying chain is stationary and irreducible on a finite state space, and is conditioned on (i) its values at prescribed times and (ii) avoiding a second rare set on the rest of the horizon.
We show that the windows are close in total variation to independent stationary windows of the chain, each conditioned on the state it visits at its center.
The number of visits is approximately Poisson for each state in the rare set.
The challenge is that the visits, the surrounding windows, and the conditioning all depend on the same trajectory.
We disentangle them through mixing and visitation bounds for conditioned chains.
The approximation's error is controlled by the $\psi$-mixing coefficient and another quantifying the effect of conditioning at nearby times.
This error is small when the mixing time and window length are short compared to a lower bound, uniform in the chain's values at nearby times, on the time it takes to reach the rare sets.


\end{abstract}

\glsresetall

\section{Introduction}

The visits of a \gls{MC} to a rare set are a classical object of study.
When this target set has small stationary mass, the number of visits is approximately Poisson if these visits are typically well separated~\cite{AldousBrown:1993:Inequalities}, or compound Poisson if they tend to occur close together~\cite{Erhardsson:1999:Compound,Hsiau:1997:Compound}.
Their locations in time are approximated by a Poisson or compound Poisson process, depending on the regime~\cite{BarbourMansson:2002:Compound,reinert1998compound}.

Such approximations have been derived for various classes of \glspl{MC}, and differ in how they quantify their error.
For example,~\cite{AldousBrown:1993:Inequalities} compares the relaxation time with the time it takes to reach the target set for reversible chains, and~\cite{Erhardsson:1999:Compound} uses the expected time to reach a regeneration set for Harris recurrent chains.
Beyond \glspl{MC}, similar approximations have been derived for mixing processes~\cite{AbadiVergne:2008:Sharp}, locally dependent point processes~\cite{ChenXia:2004:Palm}, and dynamical systems~\cite{GalloHaydnVaienti:2021:Visits,LucariniEtAl:2016:Extremes}.

We are interested not just in the number or locations of visits, but also the path the chain traces in a fixed-width time window around each of them.
These windows capture local features of the visits that cannot be recovered from their timing alone.
They describe, for example, how the chain approaches the target set, and what it does after leaving it.
In the regime where visits are well separated, one expects these windows to behave like independent stationary copies of the chain, each conditioned to reproduce the visit around which they are recorded.

\begin{figure}[tbp]
    \centering
    \includegraphics[width=1.0\linewidth]{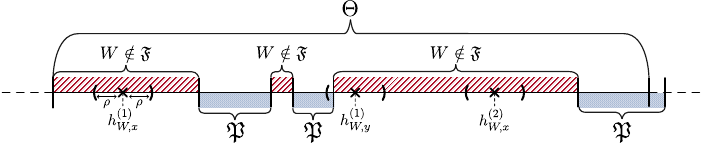}
    \caption{
        Illustration of the setup.
        Here, the pinned times $\pinningSetFixed$ consist of three runs, one of which extends past the horizon $\horizon$, while still intersecting it (\Cref{asm:main_assumption:runs}).
        The trajectory avoids the forbidden set $\forbiddenSet$ at the remaining times in the horizon, where we record its hits of the target set $\actFixed$.
        In this case, there are two hits of $x$ and one of $y$, and we record a window of half-width $\widthFixed$ around each.
    }
    \label{fig:setup}
\end{figure}

Our main result confirms this picture for the joint law of the windows around the hits of the target set, up to an error controlled in total variation.
The number of hits is approximately Poisson, independently for each state.
We prove both for a stationary finite-state chain subject to two types of conditioning.
Over a finite horizon, the chain is pinned at a prescribed set of times and avoids a forbidden set of states at the remaining times (\Cref{fig:setup}).
Our result thus extends the classical approximation from counts to paths, and from a stationary chain to a conditioned one.

These conditionings include classical ones as special cases.
Under pinning, the chain between consecutive pinned times is a Markov bridge~\cite{Vigon:2011:Homogeneous}.
Under avoidance, the chain's law over the horizon is given, up to normalization, by its taboo probabilities for the forbidden set~\cite{Chung:1967:Markov}.
Together, they describe a chain that is conditioned on its hits of a given set, obtained by taking that set as the forbidden one and pinning the chain to the states that it hit.

The accuracy of the approximation is controlled via a separation of timescales.
Roughly, we require that the chain is unlikely to reach the target or forbidden set within its mixing time or the time window half-width, even when it is pinned at nearby times.
Our result makes this separation precise (\Cref{cor:canonical_buffer_bound}).

A first difficulty in proving our result is that the same trajectory determines both the hits and the windows around them.
This constrains and couples the windows, making them nonstationary and dependent.
We control these effects by first approximating the times of the hits by a Poisson process~\cite{arratia1989two}, and then comparing the windows with stationary ones conditional on those locations.
This second step conditions the chain on its hits of the target set, and hence equivalently on additional pinning and avoidance constraints.

A second difficulty, then, is to carry out these arguments under pinning and avoidance constraints, which perturb the law of the trajectory.
We control their effect on a window by showing that the chain rarely hits the target or forbidden set in a mixing buffer around it.
The effect of conditioning outside this buffer is then bounded through mixing.
For the times of the hits, we perform a similar argument, but around each possible hit.
The resulting errors add up over the horizon and target set, but remain controlled as each is bounded relative to the small probability of any given hit.

The windows we study arise in applications.

A first example arises in weather forecasting, where the chain models the daily state of the atmosphere~\cite{Springer.ea:2024:Unsupervised,Miloshevich.ea:2024:Extreme}.
There, analogue methods base forecasts on what followed past days that resemble today~\cite{Lorenz:1969:Atmospheric,YiouDeandreis:2019:Stochastic}.
Days that closely resemble today are rare~\cite{Lorenz:1969:Atmospheric}, and Poisson approximations have already been used to describe their number~\cite{Platzer.ea:2021:Probability}.
Our result extends this approximation to what followed each of these days, and quantifies the error from treating these windows as independent copies of what will follow today.

A second example arises in industrial plant monitoring.
There, the chain models a plant's sensor readings~\cite{Wang.ea:2016:Overview}.
Faults can often be diagnosed from the trend in the readings around them \cite{Venkatasubramanian.ea:2003:Review}.
Our result describes these readings as independent copies of the stationary chain around the states in which the faults begin, up to an explicit error.
A fault can thus be diagnosed when the stationary chain enters and leaves different fault states differently, provided the error is small.
Here, pinning and avoidance can model fault monitoring in a record of operation that ends at an emergency shutdown~\cite{Wang.ea:2016:Overview}.

\subsection{Setting}\label{sec:setting}

Let $W=(W_t)_{t\in\mbbZ}$ be a stationary \gls{MC} with state space $[n]=\{1,\ldots,n\}$, irreducible transition matrix $Q$, and stationary distribution $\Pi^Q$.
Let $\horizon\subset\mbbZ$ be the \emph{observation horizon}; a finite interval over which we record the chain's visits.

Fix two sets of states: the \emph{forbidden set} $\forbiddenSet\subseteq[n]$ and the \emph{target set} $\actFixed\subseteq[n]$.
The chain that we will consider will be conditioned to avoid the forbidden set except at a prescribed finite set of \emph{pinned times} $\pinningSetFixed\subset\mbbZ$ at which the chain's state is fixed to $\mbf{w}\in[n]^{\pinningSetFixed}$.
Formally, we condition on the \emph{avoidance event} $\avoidPast{W}$ and the \emph{pinning event} $\pinning{W}$
\begin{equation}
    \label{eqn:definition_of_avoidance_and_pinning_events}
    \avoidPast{W}
    \eqdef
    \{W_t\notin\forbiddenSet\textnormal{ for }t\in \horizon\setminus\pinningSetFixed\}
    \quad
    \mathrm{and}
    \quad
    \pinning{W}
    \eqdef
    \{\traj{W}{\pinningSetFixed}=\mbf{w}\}
    .
\end{equation}
Here, $\traj{W}{\pinningSetFixed}\eqdef {(W_t)}_{t\in\pinningSetFixed}$ refers to the trajectory at the pinned times.

\begin{assumption}
    \label{asm:main_assumption}
    \leavevmode
    \begin{assumptionenum}
        \item
        \label{asm:main_assumption:positivity}
        $\mbbP\bigl[\avoidPast{W}\cap\pinning{W}\bigr]>0$;
        \item
        \label{asm:main_assumption:runs}
        every maximal run\footnote{A maximal run of $S\subset \mbbZ$ is a set of consecutive integers contained in $S$ that cannot be extended in either direction while remaining in $S$.} of $\pinningSetFixed$ intersects $\horizon$;
        \item
        \label{asm:main_assumption:disjointness}
        the sets $\forbiddenSet$ and $\actFixed$ are disjoint.
    \end{assumptionenum}
\end{assumption}

We record a window of the trajectory around each hit of the target set $\actFixed$ at nonpinned times.
For each state $x$ in the target set, we define the \emph{hitting times} $\hitTimeVertex{W}{x}{1}<\dots<\hitTimeVertex{W}{x}{\nHits{W}{x}}$ as the nonpinned times in the horizon at which $W$ visits $x$, and $\nHits{W}{x}$ as their number.
Note that
\begin{equation}
    \label{eqn:definition_of_hitting_times}
    \{t\in \horizon\setminus\pinningSetFixed : W_t=x\}
    =
    \bigl\{\hitTimeVertex{W}{x}{k} : k\in\bigl[\nHits{W}{x}\bigr]\bigr\}
    .
\end{equation}
For a \emph{window half-width} $\widthFixed\in\mbbN_+$, the \emph{window} around the $k$th hit will be denoted by
\begin{equation}
    \label{eqn:definition_of_windows}
    W^{(k)}_x
    \eqdef
    \bigl(W_{\smash{\hitTimeVertex{W}{x}{k}+s}}\bigr)_{s\in\window{0}{\widthFixed}}
    ,
    \qquad
    k\in\bigl[\nHits{W}{x}\bigr]
    ,
    x\in\actFixed
    .
\end{equation}
Here, $\window{t}{s}\eqdef\{t-s,\ldots,t+s\}$ is the \emph{time window} of half-width $s$ centered at $t$.

\subsection{The approximation parameters}\label{sec:approximation_parameters}

Our approximation is quantified through two parameters of the chain.

The chain's long-range dependence is controlled via the \emph{$\psi$-mixing coefficient}~\cite[p.~10]{blum1963strong},
\begin{equation}
    \label{eqn:definition_of_psi_mixing_coefficient}
    \psi_Q(t)
    \eqdef
    \max_{x,y}\frac{|{(Q^t)}_{x,y}-\Pi^Q_y|}{\Pi^Q_y}
    \quad
    \textnormal{for }
    t>0
    .    
\end{equation}
The coefficient $\psi_Q(t)$ is the largest relative deviation of the probability of a state from its stationary value, given the chain's state $t$ steps earlier.

To control how conditioning at nearby times affects the chain, we define the \emph{bridge coefficient}
\begin{gather}
    \label{eqn:definition_of_bridge_coefficient}
    \chi_Q
    \eqdef
    \max_{x,y,z:\;(Q^{\smash{2}})_{\smash{x,z}}>0}\frac{Q_{x,y}Q_{y,z}}{{(Q^2)}_{x,z}\,\Pi^Q_y}
    .
\end{gather}
Here, $\chi_Q\Pi^Q_y$ bounds the probability of visiting a state $y$ given the chain's adjacent states.
This bound is large whenever the chain's transitions concentrate on just a few states.

\Cref{sec:technical_estimates} derives mixing and visitation bounds for the conditioned chain using these parameters.
\Cref{sec:parameter_estimates} bounds them for several classes of chains.

\subsection{Main result}\label{sec:main_result}

\Cref{thm:segment_approximation} approximates the joint law of the windows.

To state it, let $\kappa_x$ for $x\in \actFixed$ be the law of a stationary \gls{MC} indexed by $\window{0}{\widthFixed}$ with transition matrix $Q$, conditioned on its value at $t=0$ being $x$.
We will compare the windows of the trajectory with
\begin{equation}
    \label{eqn:definition_of_comparison_family}
    \tilde{W}^{(k)}_x
    \sim
    \kappa_x
    \quad
    \mathrm{for}
    \quad
    k\in [\tilde{N}_x],
    \quad
    \mathrm{with}
    \quad
    \tilde{N}_x
    \sim
    \mathrm{Poi}(|\horizon\setminus\pinningSetFixed|\Pi^Q_x)
    \quad
    \mathrm{for}
    \quad
    x\in\actFixed,
    \quad
    \textnormal{all independent}.
\end{equation}
We write $\statWeight{V}\eqdef\sum_{x\in V}\Pi^Q_x$ for the stationary mass of a set $V\subseteq[n]$.
\begin{theorem}
    \label{thm:segment_approximation}
    Under \Cref{asm:main_assumption}, for every $\delta^*\in \mbbN_+$,
    \begin{equation}
        \label{eqn:segment_approximation}
        \TV[\big]{
            \conditionalLawbig{{(W^{(k)}_x)}_{x,k}}{\avoidPast{W}\cap\pinning{W}}
            -
            \lawbig{{(\tilde{W}^{(k)}_x)}_{x,k}}
        }
        \leq
        106(
            \Phi_1(\delta^*) + \Phi_2(\delta^*)
        )
        .
    \end{equation}
    Here, $M$ denotes the number of maximal runs of $\horizon\setminus \pinningSetFixed$ (the nonpinned times in the horizon), and
    \begin{align}
        \Phi_1(\delta^*) &\eqdef \bigl(M+|\horizon|\statWeight{\actFixed}\bigr)\psi_Q(\delta^*),
        &
        \Phi_2(\delta^*) &\eqdef \bigl(M+|\horizon|\statWeight{\actFixed} \bigr) (\delta^*+\widthFixed)\chi_Q\statWeight{\forbiddenSet\cup\actFixed}.
        \label{eqn:segment_approximation:error_terms}
    \end{align}
\end{theorem}

The parameter $\delta^*$ is the size of a mixing buffer around each window, which allows the windows to decouple.
The approximation is accurate when the chain mixes across such a buffer, which $\Phi_1$ measures, and when it rarely visits the target or forbidden sets within a buffer or window, which $\Phi_2$ measures.
The factor $M+|\horizon|\statWeight{\actFixed}$ counts the mixing buffers.
The buffers between a window and a pinned time contribute $M$, and those between consecutive windows contribute $|\horizon|\statWeight{\actFixed}$.
Increasing $\delta^*$ shrinks $\Phi_1$ but grows $\Phi_2$.

Balancing this tradeoff requires a separation of timescales.
Indeed, both terms are small only if the buffer is long compared to the mixing time of the chain, yet short compared to
\begin{equation}
  \tau_{\ast} 
  \eqdef 
  1/(\chi_Q\statWeight{\forbiddenSet\cup\actFixed})
  ,
  \label{eqn:tau_ast}
\end{equation}
which is a lower bound on the time the chain takes to reach the target or forbidden sets, even when it is pinned at nearby times.
\Cref{cor:canonical_buffer_bound} makes this separation of timescales precise.
It is proved in \Cref{sec:proof_of_canonical_buffer_bound}.
\begin{corollary}
    \label{cor:canonical_buffer_bound}
    Presume \Cref{asm:main_assumption}.
    Let $\tau_Q\eqdef\inf\{t\geq1:\psi_Q(t)\leq 1/4\}$ be the $\psi$-mixing time, and $\Lambda\eqdef\max\{1,M+|\horizon|\statWeight{\actFixed}\}$.
    There exists an absolute constant $c>0$ such that, for $\varepsilon\in(0,1)$, if
    \begin{equation}
        \label{eqn:separation_of_timescales}
        \tau_Q<\infty
        ,
        \quad
        \frac{\tau_Q}{\tau_\ast}
        \leq
        c\varepsilon\bigl(\Lambda\ln(e\Lambda/\varepsilon)\bigr)^{-1}
        ,
        \qquad\text{and}\qquad
        \frac{\widthFixed}{\tau_\ast}
        \leq
        c\varepsilon \Lambda^{-1}
        ,
    \end{equation}
    then
    \begin{equation}
        \label{eqn:canonical_buffer_bound:bound}
        \TV[\big]{
            \conditionalLawbig{{(W^{(k)}_x)}_{x,k}}{\avoidPast{W}\cap\pinning{W}}
            -
            \lawbig{{(\tilde{W}^{(k)}_x)}_{x,k}}
        }
        \leq
        \varepsilon
        .
    \end{equation}
\end{corollary}

Neither the bound~\eqref{eqn:segment_approximation} nor the separation~\eqref{eqn:separation_of_timescales} involves the states $\mbf{w}$ at the pinned times, so the approximation holds uniformly in them.
This is made possible by the bridge coefficient.
When it is small, pinning can never force the chain to hit the target set near a pinned time.
The windows around such hits contain pinned times, but the family of stationary windows $\tilde{W}^{(k)}_x$ does not depend on $\mbf{w}$.
The approximation can therefore hold uniformly in $\mbf{w}$ only if pinning can never force such hits.

\Cref{thm:segment_approximation}'s remaining conditions are mild.
\Cref{asm:main_assumption:positivity} ensures that the conditioning in~\eqref{eqn:segment_approximation} is well-defined.
The bound itself does not depend on the probability of the conditioning event.
\Cref{asm:main_assumption:runs} lets a run of pinned times extend beyond the horizon, but not lie entirely outside it, which simplifies the proofs.
\Cref{asm:main_assumption:disjointness} costs nothing, as the avoidance event ensures that states in $\actFixed\cap\forbiddenSet$ are never visited, so we may pass to the disjoint target set $\actFixed\setminus\forbiddenSet$ without changing the windows.

\begin{remark}
    \Cref{thm:segment_approximation} records the windows and their counts, but not the time at which the target set is hit.
    We prove it via a stronger statement (\Cref{sec:proof_outline_marked}) that also tracks these times.
    The latter shows that the hits are approximately a Poisson process.
    The windows are then marks attached to this process, analogous to how compound Poisson approximations mark groups of visits by their sizes~\cite{BarbourMansson:2002:Compound,reinert1998compound}.
\end{remark}

\subsection{Further related literature}
\label{sec:related_literature}

Approximations for the hits of a rare set are typically obtained via the Chen--Stein method~\cite{Chen:1975:Poisson}.
This technique yields a compound Poisson approximation when distant hits are approximately independent~\cite{BarbourMansson:2002:Compound,reinert1998compound}.
A Poisson approximation further requires control of how often hits occur close together.

Reference~\cite{arratia1989two} uses this technique to reduce a Poisson process approximation to estimates of the long-range dependence between hits and of their separation.
Such estimates have been established for word sequences~\cite{roquain2007improved}, $\psi$-mixing processes~\cite{KiferRapaport:2014:Poisson}, and block Markov chains~\cite{Sanders_2023}.
We establish them for a Markov chain under pinning and avoidance constraints, uniformly in the probability of the conditioning event.

In each of these cases, the long-range dependence between hits is controlled through mixing.
Other works~\cite{Erhardsson:1999:Compound,BarbourMansson:2002:Compound} instead control it via the regeneration method.
Here, one decomposes the chain into independent segments, separated by its visits to a regeneration set~\cite{Nummelin:1984:General,levin2017markov}.
Hits in different segments are then independent, though it remains to control the distribution of these segments.
In the unconditioned setting these techniques offer an alternative to our approach.
Whether they extend to the conditioned setting we consider remains open.

A separate branch of literature studies the trajectory around rare events as we do, but for real-valued chains, where the rare event is the chain exceeding a threshold.
It describes the trajectory around such an exceedance in the limit as the threshold grows~\cite{BasrakSegers:2009:Regularly,JanssenSegers:2014:Markov,planinic2023palm,MikoschWintenberger:2024:Extreme}.
Reference~\cite{ResnickZeber:2013:Clustering}, for example, assembles these segments into a cluster Poisson process, mirroring our independent windows with Poisson multiplicities.
These results are not directly comparable to ours, however, as our rare event is instead a visit to a set of small stationary mass, and our bounds are nonasymptotic.

A further line of research conditions a Markov chain on avoiding a set, as we do, and studies the surviving chain in the long-time limit~\cite{ChampagnatVillemonais:2016:Exponential,ChampagnatVillemonais:2023:General,ColletMartinezSanMartin:2013:Quasi,GlynnThorisson:2001:Taboo}.
In particular, the conditions in~\cite{ChampagnatVillemonais:2016:Exponential} bound ratios of probabilities, as do our bridge and $\psi$-mixing coefficients.
Within this line, the work closest to ours is~\cite{BassolsCornudellaCastro:2026:Conditional}, which also shows that the number of visits of the surviving chain to a rare set is approximately Poisson, but for continuous state spaces and in the limit as this set shrinks.
To our knowledge, our result is the first nonasymptotic Poisson approximation for the visits of a Markov chain under pinning and avoidance constraints, and for the windows around them.
 \section{Outline of the proof}\label{sec:proof_outline}

For the remainder of this paper, let $\forbiddenSet$, $\actFixed$, $\pinningSetFixed$, $\mbf{w}$, and $\delta^*\in\mbbN_+$ be fixed and satisfy \Cref{asm:main_assumption}.
Write $\Phi_1$ and $\Phi_2$ for $\Phi_1(\delta^*)$ and $\Phi_2(\delta^*)$, and define
\begin{align}
    \label{eqn:marked_segment_approximation:error_split}
    \PhiMixHit&\eqdef|\horizon|\statWeight{\actFixed}\psi_Q(\delta^*),
    &
    \PhiMixPin&\eqdef M\psi_Q(\delta^*),
    \\
    \PhiColHit&\eqdef |\horizon|\statWeight{\actFixed}(\delta^*+\widthFixed)\chi_Q\statWeight{\forbiddenSet\cup\actFixed},
    &
    \PhiColPin&\eqdef M(\delta^*+\widthFixed)\chi_Q\statWeight{\forbiddenSet\cup\actFixed},
    \nonumber
\end{align}
so that $\Phi_1=\PhiMixHit+\PhiMixPin$ and $\Phi_2=\PhiColHit+\PhiColPin$.

Write $[a:b]\eqdef\{a,a+1,\ldots,b\}$ and $(a:b)\eqdef[a:b]\setminus\{a,b\}$; recall $\window{a}{b}=\{a-b,\ldots,a+b\}$.

\subsection{Strengthening to a process approximation}\label{sec:proof_outline_marked}

The proof approximates the windows given the times of the hits.
We therefore strengthen \Cref{thm:segment_approximation} to also record the time of each hit, and recover the theorem by projecting out these times.

To state this strengthening, define the family of \emph{hitting indicators of $W$},
\begin{equation}
    \label{eqn:definition_of_hitting_indicator_array_W}
    I_W
    \eqdef
    {\bigl((I_W)_{t,x}\bigr)}_{\smash{(t,x)\in(\horizon\setminus\pinningSetFixed)\times\actFixed}}
    ,
    \quad
    {(I_W)}_{t,x}
    \eqdef
    \indicator{W_t=x}
    .
\end{equation}
The hits of the target set by $W$ are the times $t$ with $(I_W)_{t,x}=1$, of which there are $\nHits{W}{x}=\sum_t(I_W)_{t,x}$.
The window at the $k$th such hit is $W^{(k)}_x$.

The comparison replaces $W$'s hitting indicators with a family of independent Poisson counts,
\begin{equation}
    \label{eqn:definition_of_poisson_array}
    \tilde{J}
    \eqdef
    {(\tilde{J}_{t,x})}_{\smash{(t,x)\in(\horizon\setminus\pinningSetFixed)\times\actFixed}}
    ,
    \quad
    \tilde{J}_{t,x}
    \sim
    \mathrm{Poi}(\Pi^Q_x)
    \textnormal{ independently}
    .
\end{equation}
We take the window counts $\tilde{N}_x$ in~\eqref{eqn:definition_of_comparison_family} to be the sums $\tilde{N}_x\eqdef\sum_t\tilde{J}_{t,x}$, which are $\mathrm{Poi}(|\horizon\setminus\pinningSetFixed|\Pi^Q_x)$-distributed, independently over $x$ as required.
Then $\tilde{J}_{t,x}$ records the number of windows at time $t$.
Unlike $I_W$, $\tilde{J}$ may record several windows at one time, but the probability of this is small.

Projecting onto the window component maps $(I_W,(W^{(k)}_x)_{x,k})$ to $(W^{(k)}_x)_{x,k}$ and $(\tilde{J},(\tilde{W}^{(k)}_x)_{x,k})$ to $(\tilde{W}^{(k)}_x)_{x,k}$.
By the data processing inequality (\Cref{lem:data_processing_inequality}), it therefore suffices to show that
\begin{equation}
    \label{eqn:marked_segment_approximation}
    \TV[\big]{
        \conditionalLawbig{\bigl(I_W,\,(W^{(k)}_x)_{x,k}\bigr)}{\avoidPast{W}\cap\pinning{W}}
        -
        \lawbig{\bigl(\tilde{J},\,(\tilde{W}^{(k)}_x)_{x,k}\bigr)}
    }
    \leq
    106(\Phi_1+\Phi_2)
    .
\end{equation}

We prove~\eqref{eqn:marked_segment_approximation} in three steps.
\Cref{sec:proof_outline_reduction} first removes the pinning, by comparing the hits and windows of the trajectory outside the pinned times with the hits and windows of independent stationary segments.
\Cref{sec:proof_outline_poisson} then compares the hits of these segments with $\tilde{J}$, and their windows given the hits with the stationary windows $\tilde{W}^{(k)}_x$.
\Cref{sec:proof_outline_assembly} combines these to prove~\eqref{eqn:marked_segment_approximation} and hence \Cref{thm:segment_approximation}.

These steps reduce the proof to a sequence of mixing and visitation bounds for the conditioned chain.
These bounds control how conditioning affects the chain's distribution and visitation probabilities, in terms of the $\psi$-mixing and bridge coefficients.
They are established in \Cref{sec:technical_estimates}, which is the technical core of the proof.

\subsection{Reduction to independent and stationary segments}\label{sec:proof_outline_reduction}

We first treat the effect of the pinning.
Our mixing bounds control this effect at times far from the pinned times.
We therefore construct a mixing buffer around the pinned times and exclude hits inside it.
The trajectory at the remaining times decomposes into approximately stationary segments through mixing.
The pinned times between these segments make them independent, by the Markov property.

Specifically, we exclude from the horizon a $\delta^*$-neighborhood of the pinned times,
\begin{equation}
    \label{eqn:definition_of_padded_pinning_set}
    \pinningSetFixed_{\delta^*}
    \eqdef
    \{
        t\in\horizon
        :
        \min_{s\in \pinningSetFixed}|t-s|
        <
        \delta^*
    \}
    .
\end{equation}
The remaining times decompose into \emph{components} $\ordComp{i}$, which are the maximal runs of $\horizon\setminus \pinningSetFixed_{\delta^*}$,
\begin{equation}
    \label{eqn:definition_of_ordered_components}
    \horizon\setminus \pinningSetFixed_{\delta^*}
    =
    \cup_{i=1}^K
    \ordComp{i}
    \quad\!\!
    \mathrm{with}
    \quad\!\!
    \ordComp{i}
    \eqdef
    [\sLeft{i}:\sRight{i}]
    \quad\!\!
    \mathrm{and}
    \quad\!\!
    \sLeft{1}\leq \sRight{1} < \sLeft{2} \leq \ldots < \sLeft{K}\leq \sRight{K}
    .
\end{equation}
Define the \emph{interiors} of these components as
\begin{equation}
    \label{eqn:definition_of_interior_ordered_component}
    \ordCompInt{i}
    \eqdef
    [\sLeft{i}+\widthFixed : \sRight{i}-\widthFixed]
    =
    \{
        t\in \ordComp{i}:
        \window{t}{\widthFixed}
        \subset
        \ordComp{i}
    \}
    ,
\end{equation}
where $\ordCompInt{i}=\emptyset$ if $\sRight{i}-\sLeft{i} < 2\widthFixed$.

\begin{figure}[tbp]
    \centering
    \includegraphics[width=1.0\linewidth]{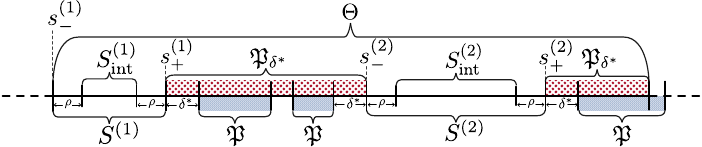}
    \caption{
        Illustration of the components for $K=2$.
        Here, the first two runs of pinned times lie within $\delta^*$ of each other, so they contribute one run to the $\delta^*$-neighborhood.
    }
    \label{fig:reduction_to_stationary_segments}
\end{figure}

\Cref{fig:reduction_to_stationary_segments} depicts these sets.
Each component sits at least $\delta^*$ steps from the pinned times, which will allow us to ensure that the chain is mixed there.
Their interiors collect the times $t$ whose time window $\window{t}{\widthFixed}$ lies inside these well-mixed components.

We compare the trajectory on the components with independent stationary chains, one per component.
Specifically, let $Y^{(i)}={(Y^{(i)}_t)}_{\smash{t\in \ordComp{i}}}$ for $i\in[K]$ be such independent stationary \glspl{MC} with transition matrix $Q$, and let $Y={(Y_t)}_{\smash{t\in\cup_i\ordComp{i}}}$ be their concatenation, with $Y_t\eqdef Y^{(i)}_t$ for $t\in\ordComp{i}$.
As for $W$, we condition the segments $Y^{(i)}$ on avoiding the forbidden set.
Define their avoidance events for $i\in[K]$ by
\begin{equation}
    \label{eqn:definition_of_avoidance_event_for_Y}
    \avSeg{i}
    \eqdef
    \{
        Y^{(i)}_t\notin \forbiddenSet \textnormal{ for } t\in \ordComp{i}
    \}
    \quad
    \mathrm{and}
    \quad
    \avAll
    \eqdef
    \cap_i\avSeg{i}
    .
\end{equation}

We record each segment's hits of the target set at times in the interior of its component, where the surrounding window is available, using the hitting indicators
\begin{equation}
    \label{eqn:definition_of_indicator_family}
    I^{(i)}
    \eqdef
    {\bigl(I^{(i)}_{t,x}\bigr)}_{\smash{(t,x)\in \ordCompInt{i}\times\actFixed}}
    ,
    \quad
    I^{(i)}_{t,x}
    \eqdef
    \indicator{Y^{(i)}_t=x}
    ,
    \qquad
    i\in[K]
    .
\end{equation}
To compare these indicators with the hitting indicators of $W$ in~\eqref{eqn:definition_of_hitting_indicator_array_W}, we extend them with zeroes off the interiors:
\begin{equation}
    \label{eqn:definition_of_hitting_indicator_array}
    I_Y
    \eqdef
    {\bigl((I_Y)_{t,x}\bigr)}_{\smash{(t,x)\in(\horizon\setminus\pinningSetFixed)\times\actFixed}}
    ,
    \quad
    (I_Y)_{t,x}
    \eqdef
    I^{(i)}_{t,x}
    \textnormal{ for } t\in\ordCompInt{i}
    ,
    \quad
    (I_Y)_{t,x}\eqdef 0
    \textnormal{ otherwise}
    .
\end{equation}
These determine the number of hits $\nHits{Y}{x} = \sum_t {(I_Y)}_{t,x}$ and their locations $\hitTimeVertex{Y}{x}{1}<\dots<\hitTimeVertex{Y}{x}{\nHits{Y}{x}}$.
The window around the $k$th such hit is
\begin{equation}
    \label{eqn:definition_of_window_around_hit_of_Y}
    Y^{(k)}_x
    \eqdef
    {\bigl(Y_{\smash{\hitTimeVertex{Y}{x}{k}+s}}\bigr)}_{\smash{s\in \window{0}{\widthFixed}}}
    ,
    \qquad
    k\in[\nHits{Y}{x}]
    ,
\end{equation}
which is well-defined since the hit lies in some interior $\ordCompInt{i}$.

\Cref{prop:reduction_to_stationary_segments} compares the hits and windows of $W$ with those of $Y$.
\begin{proposition}
    \label{prop:reduction_to_stationary_segments}
    Recall the hitting indicators $I_W$ in~\eqref{eqn:definition_of_hitting_indicator_array_W} and $I_Y$ in~\eqref{eqn:definition_of_hitting_indicator_array}, the windows $Y^{(k)}_x$ in~\eqref{eqn:definition_of_window_around_hit_of_Y}, and the avoidance event $\avAll$ in~\eqref{eqn:definition_of_avoidance_event_for_Y}.
    Then $\mbbP[\avAll] >0$ and
    \begin{equation}
        \label{eqn:reduction_to_stationary_segments}
        \TV[\big]{
            \conditionalLawbig{
                (I_W,\,(W^{(k)}_x)_{x,k})
            }{
                \avoidPast{W}\cap\pinning{W}
            }
            -
            \conditionalLawbig{
                (I_Y,\,(Y^{(k)}_x)_{x,k})
            }{
                \avAll
            }
        }
        \leq
        5\PhiMixPin+4\PhiColPin
        ,
    \end{equation}
    for $\PhiMixPin$ and $\PhiColPin$ as in~\eqref{eqn:marked_segment_approximation:error_split}.
\end{proposition}
\Cref{prop:reduction_to_stationary_segments} is proven in \Cref{sec:reduction_to_stationary_segments}.
Here, $\PhiColPin$ captures the effect of discarding both the hits and the avoidance constraint inside the mixing buffer, and $\PhiMixPin$ the extent to which the chain fails to mix across this buffer.

\subsection{Comparison with the Poisson family}\label{sec:proof_outline_poisson}

The remainder of the proof compares the hits and windows of $Y$ with $(\tilde{J},(\tilde{W}^{(k)}_x)_{x,k})$.

\Cref{prop:poisson_approximation_of_the_hitting_times} first compares the hits of $Y$ to the Poisson counts $\tilde{J}$.
\begin{proposition}
    \label{prop:poisson_approximation_of_the_hitting_times}
    Recall $I_Y$ in~\eqref{eqn:definition_of_hitting_indicator_array} and $\tilde{J}$ in~\eqref{eqn:definition_of_poisson_array}.
    If $32\psi_Q(\delta^*)\leq1$ and $20\delta^*\chi_Q\statWeight{\forbiddenSet}\leq1$, then
    \begin{equation}
        \label{eqn:poisson_approximation_of_the_hitting_times}
        \TV[\big]{
            \conditionalLawbig{
                I_Y
            }{
                \avAll
            }
            -
            \law{
                \tilde{J}
            }
        }
        \leq
        80\PhiMixHit+98\PhiColHit+2\PhiColPin
        ,
    \end{equation}
    for $\PhiMixHit,\PhiColHit,\PhiColPin$ as in~\eqref{eqn:marked_segment_approximation:error_split}.
\end{proposition}
\Cref{prop:poisson_approximation_of_the_hitting_times} is proven in \Cref{sec:poisson_approximation_of_the_hitting_times}.
We prove a Poisson approximation for the hits of $Y$ using the Chen--Stein bound of \cite{arratia1989two}.
This requires controlling the probability of two nearby hits and the long-range dependence between hits, each for the avoidance-conditioned segments and relative to the small probability of a single hit.
We derive both from our visitation bounds.

\Cref{prop:decoupling_the_hitting_times_from_the_trajectory} next compares the windows around $Y$'s hits, given these hits, with the $\tilde{W}^{(k)}_x$ in \Cref{thm:segment_approximation}.
Recall from the text above~\eqref{eqn:definition_of_comparison_family} that $\kappa_x$ is the common law of the $\tilde{W}^{(k)}_x$, that of a stationary \gls{MC} indexed by $\window{0}{\widthFixed}$ with transition matrix $Q$ conditioned on its value at $0$ being $x$.
\begin{proposition}
    \label{prop:decoupling_the_hitting_times_from_the_trajectory}
    Recall $Y^{(k)}_x$ in~\eqref{eqn:definition_of_window_around_hit_of_Y} and $I_Y$ in~\eqref{eqn:definition_of_hitting_indicator_array}.
    If $32\psi_Q(\delta^*)\leq1$ and $20\delta^*\chi_Q\statWeight{\forbiddenSet}\leq1$, then
    \begin{equation}
        \label{eqn:decoupling_the_hitting_times_from_the_trajectory}
        \mbbE\Bigl[
            \TV[\big]{
                \conditionalLawUnderbig{
                    {(Y^{(k)}_x)}_{x,k}
                }{
                    I_Y
                }{
                    \condP{\avAll}
                }
                -
                \otimes_x \kappa_x^{\otimes \nHits{Y}{x}}
            }
            \mid
            \avAll
        \Bigr]
        \leq
        10\PhiMixHit+8\PhiColHit
        ,
    \end{equation}
    where $\condP{\avAll}\eqdef\mbbP\bigl[\,\cdot\mid\avAll\bigr]$, and $\PhiMixHit$ and $\PhiColHit$ are as in~\eqref{eqn:marked_segment_approximation:error_split}.
\end{proposition}
\Cref{prop:decoupling_the_hitting_times_from_the_trajectory} is proven in \Cref{sec:decoupling_trajectory_from_hitting_times}.
Note that, here, the windows of $Y$ are not distributed as $\kappa_x$, because they are part of a larger trajectory and are conditioned on avoiding the forbidden set.
Specifically, given $I_Y$, each segment is pinned at its hits and avoids the target set at the remaining interior times.
The proof shows that the windows are typically well-separated, so that our mixing bounds limit the influence of the rest of the trajectory on each window.
The remaining effect of avoidance on each window is controlled whenever a window is short enough that the chain is unlikely to meet the target or forbidden set there.

\subsection{Proof of \texorpdfstring{\Cref{thm:segment_approximation}}{segment approximation}}\label{sec:proof_outline_assembly}

\begin{proof}
    Recall from \Cref{sec:proof_outline_marked} that it suffices to prove~\eqref{eqn:marked_segment_approximation}.
    We first do this assuming that
    \begin{equation}
        \label{eqn:smallness_outline}
        32\psi_Q(\delta^*)\leq1
        \quad
        \mathrm{and}
        \quad
        20\delta^*\chi_Q\statWeight{\forbiddenSet}\leq1
        ,
    \end{equation}
    so \Cref{prop:poisson_approximation_of_the_hitting_times,prop:decoupling_the_hitting_times_from_the_trajectory} apply.

    \Cref{prop:reduction_to_stationary_segments} bounds the difference between the hits and windows of $W$ and those of $Y$.
    Comparing the latter with $(\tilde{J},\,(\tilde{W}^{(k)}_x)_{x,k})$, we obtain by the triangle inequality
    \begin{align}
        \nonumber
        &
        \TV[\big]{
            \conditionalLaw{(I_W,\,(W^{(k)}_x)_{x,k})}{\avoidPast{W}\cap\pinning{W}}
            -
            \law{(\tilde{J},\,(\tilde{W}^{(k)}_x)_{x,k})}
        }
        \\
        &
        \qquad
        \leq
        5\PhiMixPin+4\PhiColPin
        +
        \TV[\big]{
            \conditionalLaw{(I_Y,\,(Y^{(k)}_x)_{x,k})}{\avAll}
            -
            \law{(\tilde{J},\,(\tilde{W}^{(k)}_x)_{x,k})}
        }
        .
        \label{eqn:marked_segment_approximation:triangle}
    \end{align}

    The remaining distance in~\eqref{eqn:marked_segment_approximation:triangle} is bounded by the terms in \Cref{prop:poisson_approximation_of_the_hitting_times,prop:decoupling_the_hitting_times_from_the_trajectory}.
    Specifically, apply \Cref{lem:total_variation_distance_joint_distribution_basic} with $\mbbP\equiv\condP{\avAll}$, $\mbbQ\equiv\mbbP$, and
    \begin{equation*}
        X_1\equiv I_Y,
        \quad
        X_2\equiv{(Y^{(k)}_x)}_{x,k},
        \quad
        Y_1\equiv \tilde{J},
        \quad
        Y_2\equiv(\tilde{W}^{(k)}_x)_{x,k},
        \quad
        \kappa^{\mbbQ}_{Y_2\mid Y_1}(Y_1)\equiv\otimes_x\kappa_x^{\otimes \tilde{N}_x}
        .
    \end{equation*}
    The kernel $\kappa^{\mbbQ}_{Y_2\mid Y_1}(Y_1)$ satisfies \Cref{lem:total_variation_distance_joint_distribution_basic}'s hypothesis that it equals the conditional law of $Y_2$ given $Y_1$ a.s., which holds since the $\tilde{N}_x$ windows are independent given $\tilde{J}$, with common law $\kappa_x$ by definition.
    Evaluating this kernel at $X_1$ gives $\otimes_x\kappa_x^{\smash{\otimes\nHits{Y}{x}}}$ (where $\nHits{Y}{x}=\sum_t(I_Y)_{t,x}$ replaces $\tilde{N}_x=\sum_t\tilde{J}_{t,x}$), so the lemma's conclusion reads
    \begin{align}
        \label{eqn:marked_segment_approximation:joint_split}
        &
        \TV[\big]{
            \lawUnderbig{(I_Y,\,(Y^{(k)}_x)_{x,k})}{\mbbP^{\avAll}}
            -
            \law{(\tilde{J},\,(\tilde{W}^{(k)}_x)_{x,k})}
        }
        \\
        &
        \qquad
        \leq
        \TV[\big]{
            \lawUnderbig{I_Y}{\mbbP^{\avAll}}
            -
            \law{\tilde{J}}
        }
        +
        \mbbE^{\avAll}\Bigl[
            \TV[\big]{
                \conditionalLawUnderbig{
                    {(Y^{(k)}_x)}_{x,k}
                }{
                    I_Y
                }{
                    \condP{\avAll}
                }
                -
                \otimes_x\kappa_x^{\otimes\nHits{Y}{x}}
            }
        \Bigr]
        ,
        \nonumber
    \end{align}
    where $\mbbE^{\avAll} = \mbbE[\,\cdot\mid \avAll]$ is the expectation under $\mbbP^{\avAll}$.
    Expanding $\mbbP^{\avAll}=\mbbP[\,\cdot\mid \avAll]$, inserting the bounds of \Cref{prop:poisson_approximation_of_the_hitting_times,prop:decoupling_the_hitting_times_from_the_trajectory} into~\eqref{eqn:marked_segment_approximation:joint_split} and substituting into~\eqref{eqn:marked_segment_approximation:triangle} gives
    \begin{align}
        \nonumber
        \TV[\big]{
            \conditionalLaw{(I_W,\,(W^{(k)}_x)_{x,k})}{\avoidPast{W}\cap\pinning{W}}
            -
            \law{(\tilde{J},\,(\tilde{W}^{(k)}_x)_{x,k})}
        }
        &
        \leq
        90\PhiMixHit+5\PhiMixPin+106\PhiColHit+6\PhiColPin
        \\
        &
        \leq
        106(\Phi_1+\Phi_2)
        ,
        \label{eqn:marked_segment_approximation:phi_reduction}
    \end{align}
    where the last step uses $\Phi_1=\PhiMixHit+\PhiMixPin$ and $\Phi_2=\PhiColHit+\PhiColPin$.
    This proves~\eqref{eqn:marked_segment_approximation}.

    It remains to treat the case that~\eqref{eqn:smallness_outline} fails.
    We may assume that $\horizon\setminus\pinningSetFixed$ is nonempty, for otherwise $(I_W,\,{(W^{\smash{(k)}}_x)}_{x,k})$ and $(\tilde{J},\,{(\tilde{W}^{\smash{(k)}}_x)}_{x,k})$ are both empty, satisfying~\eqref{eqn:marked_segment_approximation} trivially.
    There must thus be at least one maximal run of nonpinned times, i.e., $M\geq 1$.
    The bound in~\eqref{eqn:marked_segment_approximation} is then greater than $1$, because $\Phi_1\geq \psi_Q(\delta^*)$ and $\Phi_2\geq \delta^*\chi_Q\statWeight{\forbiddenSet\cup\actFixed}$ for $M\geq 1$, one of which is at least $1/32$ when~\eqref{eqn:smallness_outline} fails.
    Since total variation distance is at most $1$, this proves~\eqref{eqn:marked_segment_approximation} in this case as well.
\end{proof}
 \section{Mixing and visitation bounds for the conditioned chain}\label{sec:technical_estimates}

Assume throughout that $\msf{W}=(\msf{W}_t)_{t\in\msf{T}}$ is a stationary \gls{MC} with irreducible transition matrix $Q$.

\subsection{Bounds on visitation probabilities}\label{sec:bounds_on_visitation_probabilities}

This section bounds the probability that a conditioned \gls{MC} hits a set of states at specified times.

\Cref{lem:bound_on_visitation_probability} bounds the visitation probability in terms of the bridge coefficient in~\eqref{eqn:definition_of_bridge_coefficient} when the conditioning event depends only on the chain outside the times of interest.
It is proven in \Cref{sec:proof_of_bound_on_visitation_probability}.
\begin{lemma}
    \label{lem:bound_on_visitation_probability}
	Let $\msf{V}\subset [n]$ and $\msf{S}\subset \msf{T}$ be fixed, with $\msf{T}\subset\mbbZ$ a finite interval, and let $\mcE$ be $\traj{\msf{W}}{\msf{S}^{\mathrm{c}}}$-measurable.
	If $\mbbP[\mcE]>0$, then
    \begin{equation}
        \label{eqn:bound_on_visitation_probability}
        \condProbbig{\exists t\in \msf{S}: \msf{W}_t \in \msf{V}}{\mcE}
        \leq
        |\msf{S}|\chi_Q\statWeight{\msf{V}}
        .
    \end{equation}
\end{lemma}

\Cref{cor:bound_on_visitation_probability_while_avoiding} extends \Cref{lem:bound_on_visitation_probability} to avoidance-conditioned chains.
It is proven in \Cref{sec:proof_of_bound_on_visitation_probability_while_avoiding}.
\begin{corollary}
    \label{cor:bound_on_visitation_probability_while_avoiding}
    Adopt the notations and assumptions of \Cref{lem:bound_on_visitation_probability}.
    Let $\msf{V}'\subset [n]$ and $\msf{S}'\subset \msf{T}$.
    Then for $\mcA=\{\msf{W}_t\notin \msf{V}'\textnormal{ for }t\in \msf{S}'\}$, if $\mbbP[\mcA\cap\mcE]>0$,
    \begin{equation}
        \label{eqn:bound_on_visitation_probability_while_avoiding}
        \condProbbig{\exists t\in \msf{S} : \msf{W}_t \in \msf{V}}{\mcA \cap \mcE}
        \leq
        \chi_Q\bigl(|\msf{S}|\statWeight{\msf{V}}+|\msf{S}\cap\msf{S}'|\statWeight{\msf{V}'}\bigr)
        .
    \end{equation}
\end{corollary}

\subsection{Mixing bounds under avoidance}\label{sec:mixing_bounds_under_avoidance}

This section bounds how conditioning elsewhere in the chain perturbs the distribution of a segment, in terms of the mixing behavior of the unconditioned chain.

We quantify this mixing by the $\psi$-mixing coefficient in~\eqref{eqn:definition_of_psi_mixing_coefficient}.
Unlike total-variation mixing coefficients, $\psi_Q(t)$ measures the relative rather than absolute deviation from stationarity.
This makes the bounds below independent of the probability of the events conditioned on.

Near the segment, conditioning changes how the chain mixes; for an avoidance event, we control this effect through the visitation bounds of \Cref{sec:bounds_on_visitation_probabilities}.
\Cref{lem:mixing_under_avoidance} therefore restricts the conditioning near the segment to avoidance events.
It is proven in \Cref{sec:proof_of_mixing_under_avoidance}.
\begin{lemma}
    \label{lem:mixing_under_avoidance}
    Let $\delta\in \mbbN_+$ and $[\msf{s}_-:\msf{s}_+]\subset \msf{T}$, with $\msf{T}\subset\mbbZ$ a finite interval.
    Let $\mcEin$ be a $\traj{\msf{W}}{[\msf{s}_-:\msf{s}_+]}$-measurable event and $\mcEex$ a $\traj{\msf{W}}{\msf{T} \setminus(\msf{s}_- -\delta:\msf{s}_++\delta)}$-measurable event.
    Let $\msf{V}_j\subset[n]$ and $\msf{S}_j\subset \msf{T}$ for $j=1,\ldots,m$, with each $\msf{S}_j$ disjoint from $[\msf{s}_-:\msf{s}_+]$, and let
    \begin{equation}
        \label{eqn:mixing_under_avoidance:avoidance_event}
        \mcAex
        \eqdef
        \cap_{j}\{\msf{W}_t\notin \msf{V}_j \textnormal{ for }t\in \msf{S}_j\}
        .
    \end{equation}
    If $\mbbP[\mcEin\cap \mcEex\cap \mcAex]>0$, then
    \begin{align}
        \nonumber
        \TV[\big]{
            \conditionalLawbig{\traj{\msf{W}}{[\msf{s}_-:\msf{s}_+]}}{\mcEin \cap \mcEex \cap \mcAex}
            -
            \conditionalLawbig{\traj{\msf{W}}{[\msf{s}_-:\msf{s}_+]}}{\mcEin}
        }
        &
        \\
        \leq
        5\psi_Q(\delta)
        +
        2\delta\chi_Q\statWeight{\cup_j\msf{V}_j}
        &
        .
        \label{eqn:mixing_under_avoidance}
    \end{align}
\end{lemma}
The two terms in~\eqref{eqn:mixing_under_avoidance} bound the mixing and avoidance effects, respectively.
The avoidance term vanishes when no set is avoided ($\cup_j\msf{V}_j=\emptyset$).

\subsection{Relative visitation estimate}\label{sec:relative_visitation_estimate}

\Cref{lem:mixing_under_avoidance} controls the entire distribution of the trajectory but is loose for low-probability events.
\Cref{lem:relative_visitation_estimate} gives a sharper bound for the special case of single-state visitation probabilities.
This bound is proportional to the stationary probability of visiting that state, so it stays sharp even when that state is rarely visited.
It is proven in \Cref{sec:proof_of_relative_visitation_estimate}.
\begin{lemma}
    \label{lem:relative_visitation_estimate}
    Let $\delta\in\mbbN_+$, $\msf{V}\subset[n]$, and $\msf{S}\subset\msf{T}$, with $\msf{T}\subset\mbbZ$ a finite interval, and let
    \begin{equation}
        \label{eqn:relative_visitation_estimate:avoidance_event}
        \mcA = \{\msf{W}_s\notin \msf{V}\textnormal{ for }s\in\msf{S}\}.
    \end{equation}
    Assume that $32\psi_Q(\delta)\leq1$ and $20\delta\chi_Q\statWeight{\msf{V}}\leq1$.
    Then for $x\in \msf{V}^{\mathrm{c}}$, $t\in\msf{S}$, and any $\traj{\msf{W}}{\msf{T}\setminus \window{t}{(\delta-1)}}$-measurable event $\mcEex$ with $\mbbP[\mcA\cap \mcEex]>0$,
    \begin{equation}
        \label{eqn:relative_visitation_estimate}
        \bigl|
            \condProbbig{\msf{W}_t = x}{\mcA\cap \mcEex}
            -
            \Pi^Q_x
        \bigr|
        \leq
        \Pi^Q_x\,\varepsilon_Q(\delta,\statWeight{\msf{V}})
        ,
        \quad
        \mathrm{where}
        \quad
        \varepsilon_Q(\delta,w)
        \eqdef
        16\psi_Q(\delta)+10\delta\chi_Q w
        .
    \end{equation}
\end{lemma}
 \section{Reduction to independent and stationary segments}\label{sec:reduction_to_stationary_segments}

This section proves \Cref{prop:reduction_to_stationary_segments}, which compares the conditioned trajectory $W$ with the independent stationary segments $Y^{(i)}$.

We proceed in two steps.
\Cref{sec:hits_near_pinning_set_are_rare} first excludes hits of the target set by $W$ near the pinned times.
\Cref{sec:trajectory_on_components_independence,sec:trajectory_on_components_stationarity} then compare $W$ to $Y$ at the remaining times.
\Cref{sec:proof_of_approximation_of_trajectory_segments} combines these steps to prove \Cref{prop:reduction_to_stationary_segments}.

\subsection{Hits near the pinned times are rare}\label{sec:hits_near_pinning_set_are_rare}

We bound the probability that $W$ hits the target set at times outside the interiors $\ordCompInt{i}$.

\begin{figure}[tbp]
    \centering
    \includegraphics[width=1.0\linewidth]{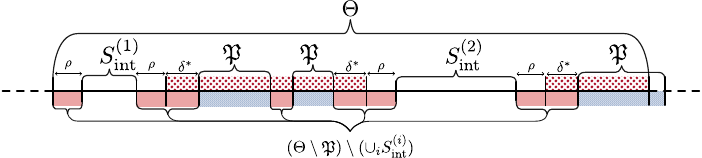}
    \caption{
        Illustration of the excluded times $(\horizon\setminus \pinningSetFixed)\setminus (\cup_i\ordCompInt{i})$.
        There are at most $2\widthFixed$ such times per interior $\ordCompInt{i}$, and at most $2\delta^*$ per run of the pinned times.
    }
    \label{fig:illustration_of_forbidden_hits}
\end{figure}

\Cref{lem:pinning_set_size_bounds} first bounds the number of excluded times, i.e., those outside the interiors.
These are depicted in \Cref{fig:illustration_of_forbidden_hits}.
A proof is in \Cref{sec:proof_of_pinning_set_size_bounds}.
\begin{lemma}
    \label{lem:pinning_set_size_bounds}
    Recall that $M$ and $K$ are the number of maximal runs of $\horizon\setminus \pinningSetFixed$ and $\horizon\setminus \pinningSetFixed_{\delta^*}$, respectively.
    Then
    \begin{equation}
        |(\horizon\setminus \pinningSetFixed)\setminus \cup_i \ordCompInt{i}|
        \leq
        2M(\delta^*+\widthFixed)
        \quad
        \mathrm{and}
        \quad
        K
        \leq
        M
        .
    \end{equation}
\end{lemma}

\Cref{lem:hits_near_pinning_set_are_rare} now bounds the probability of a hit outside the interiors.
\begin{lemma}
    \label{lem:hits_near_pinning_set_are_rare}
    With $\chi_Q$ as in~\eqref{eqn:definition_of_bridge_coefficient},
    \begin{align}
        \condProb{
            \exists t\in (\horizon\setminus \pinningSetFixed)\setminus \cup_i \ordCompInt{i}
            :
            W_t\in \actFixed
        }{\avoidPast{W}\cap\pinning{W}}
        \leq
        2M(\delta^*+\widthFixed)\chi_Q\statWeight{\forbiddenSet\cup\actFixed}
        &
        .
        \label{eqn:hits_near_pinning_set_are_rare}
    \end{align}
\end{lemma}
\begin{proof}
    \Cref{cor:bound_on_visitation_probability_while_avoiding}, applied to the stationary chain $W$ on $\msf{T}\equiv\horizon\cup\pinningSetFixed$, bounds the left-hand side of~\eqref{eqn:hits_near_pinning_set_are_rare} under the identifications
    \begin{gather}
        \label{eqn:hits_near_pinning_set_are_rare:identifications}
        \msf{S}=\msf{S}'\equiv (\horizon\setminus\pinningSetFixed)\setminus \cup_i \ordCompInt{i}
        ,
        \quad
        \msf{V}\equiv \actFixed
        ,
        \quad
        \msf{V}' \equiv \forbiddenSet
        ,
        \quad
        \mcE\equiv \{
            W_t\notin \forbiddenSet\textnormal{ for }t\in \cup_i \ordCompInt{i}
        \}
        \cap
        \pinning{W}
        .
    \end{gather}
    Indeed, the corollary's $\mcA\cap\mcE$ is then exactly the conditioning in~\eqref{eqn:hits_near_pinning_set_are_rare} (defined in~\eqref{eqn:definition_of_avoidance_and_pinning_events}), since the times $\msf{S}$ and $\cup_i \ordCompInt{i}$ at which the forbidden set is avoided partition $\horizon\setminus\pinningSetFixed$ and $\mcE$ contributes the pinning.
    Hence, its conclusion~\eqref{eqn:bound_on_visitation_probability_while_avoiding} reads
    \begin{align}
        \condProb{\exists t\in (\horizon\setminus\pinningSetFixed)\setminus \cup_i \ordCompInt{i}: W_t \in \actFixed}{\avoidPast{W}\cap\pinning{W}}
        &
        \leq
        |(\horizon\setminus\pinningSetFixed)\setminus \cup_i \ordCompInt{i}|\chi_Q\bigl(\statWeight{\actFixed}+\statWeight{\forbiddenSet}\bigr)
        \nonumber
        \\
        &
        \leq
        |\msf{S}|\chi_Q\statWeight{\forbiddenSet\cup\actFixed}
        \nonumber
        \\
        &
        \leq
        2M(\delta^*+\widthFixed)\chi_Q\statWeight{\forbiddenSet\cup\actFixed}
        ,
        \label{eqn:hits_near_pinning_set_are_rare:application}
    \end{align}
    where the first inequality used that $\msf{S}=\msf{S}'$, the second that $\statWeight{\forbiddenSet}+\statWeight{\actFixed}=\statWeight{\forbiddenSet\cup\actFixed}$ by disjointness of the target and forbidden sets (\Cref{asm:main_assumption:disjointness}), and the third that $|\msf{S}|\leq 2M(\delta^*+\widthFixed)$ (\Cref{lem:pinning_set_size_bounds}).

    The bound~\eqref{eqn:hits_near_pinning_set_are_rare:application} is~\eqref{eqn:hits_near_pinning_set_are_rare}, so it remains to check \Cref{cor:bound_on_visitation_probability_while_avoiding}'s assumptions.
    These hold, first because $\mcA\cap\mcE=\avoidPast{W}\cap\pinning{W}$ has positive probability by \Cref{asm:main_assumption:positivity}.
    Second, $\msf{T}$ is finite because it is a union of two finite sets (the horizon and the pinned times), and an interval because every maximal run of pinned times meets the horizon (\Cref{asm:main_assumption:runs}).
    Finally, $\mcE$ is $\traj{\msf{W}}{\msf{S}^{\mathrm{c}}}$-measurable because it only depends on $W$ at times in $\pinningSetFixed$ (through $\pinning{W}$) and $\cup_i \ordCompInt{i}$ (by requiring $W$ to avoid the forbidden set there), and the union of these times is exactly $\msf{S}^{\mathrm{c}}$.
\end{proof}

\subsection{Trajectory on the components: independence}\label{sec:trajectory_on_components_independence}

We show that the segments of $W$ are conditionally independent given avoidance and pinning.
This reduces the comparison with $Y$ to separate comparisons on the components, which are carried out in \Cref{sec:trajectory_on_components_stationarity}.

We first show that the pinned times separate the components.
This implies that these segments are independent under pinning, by the Markov property.

\begin{figure}[tbp]
    \centering
    \includegraphics[width=1.0\linewidth]{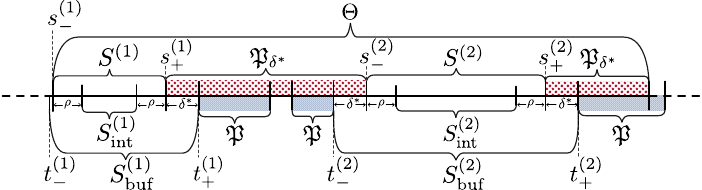}
    \caption{
        Illustration of $\ordComp{i}$, $\paddedOrdComp{i}$, and $\ordCompInt{i}$ for $K=2$.
        All $\tLeftRight{i}$ are in $\paddedOrdCompBoundary{i}$ except $\tLeft{1}$.
        Hence, there is no $\delta^*$-buffer there (look left).
        Two runs of pinned times within $\delta^*$ of each other contribute one run to the $\delta^*$-neighborhood (inspect the middle).
        A run may extend outside the observation horizon, but must intersect it (\Cref{asm:main_assumption:runs}) (see right).
    }
    \label{fig:illustration_of_buffered_components}
\end{figure}

The pinned times that separate the components lie outside the components.
We therefore extend each component to include the nearest pinned times on either side.
Specifically, for $i\in[K]$, define the \emph{buffered component} and its \emph{boundary} relative to the pinned times by
\begin{equation}
    \label{eqn:definition_of_buffered_components}
    \paddedOrdComp{i}
    \eqdef
    [\tLeft{i}:\tRight{i}]
    \quad
    \mathrm{and}
    \quad
    \paddedOrdCompBoundary{i}
    \eqdef
    \{\tLeft{i},\tRight{i}\}
    \cap
    \pinningSetFixed
    ,
\end{equation}
where
\begin{equation}
    \label{eqn:definition_of_window_end_points}
    \tLeft{i}
    \eqdef
    \max\{t\notin \horizon \setminus \pinningSetFixed: t<\sLeft{i}\}
    \quad
    \mathrm{and}
    \quad
    \tRight{i}
    \eqdef
    \min\{t\notin \horizon \setminus \pinningSetFixed: t>\sRight{i}\}
    .
\end{equation}
Thus, the buffered component $\paddedOrdComp{i}$ is the maximal interval containing component $i$ whose interior $(\tLeft{i}:\tRight{i})$ lies in  $\horizon \setminus \pinningSetFixed$.
\Cref{fig:illustration_of_buffered_components} depicts these constructions.

\Cref{lem:structure_of_buffered_components} records the properties of $\paddedOrdComp{i}$ that we use, namely that its boundary separates it from the rest of the trajectory, and that a pinned boundary time sits exactly $\delta^*$ from the component.
It is proven in \Cref{sec:proof_of_structure_of_buffered_components}.
\begin{lemma}
    \label{lem:structure_of_buffered_components}
    For $i\in [K]$, the sets $\paddedOrdComp{i}$ are well-defined and satisfy:
    \begin{lemmaenum}
        \item \label{lem:structure_of_buffered_components:separation_by_end_points}
        The boundary $\paddedOrdCompBoundary{i}$ separates\footnote{We say that $A$ and $B$ are separated by $C$ if for every $a\in A$ and $b\in B$, there exists $c\in C$ such that either $a\leq c\leq b$ or $b\leq c\leq a$.}
        $\paddedOrdComp{i}$ from $(\horizon \cup \pinningSetFixed) \setminus \paddedOrdComp{i}$, which contains $\cup_{j\neq i}\ordComp{j}$;
        \item \label{lem:structure_of_buffered_components:distance_to_interior}
        If $\tLeftRight{i}\in \pinningSetFixed$, then $\tLeftRight{i} = \sLeftRight{i} \pm \delta^*$;
        \item \label{lem:structure_of_buffered_components:only_endpoints_coincide}
        $\tLeftRight{i}\in \pinningSetFixed$ if and only if $\tLeftRight{i}\in \horizon$.
    \end{lemmaenum}
\end{lemma}

Pinning at $\paddedOrdCompBoundary{i}$ thus decouples the chain on $\paddedOrdComp{i}$ from the part outside it by the Markov property.
The avoidance and pinning events, however, constrain the trajectory across the whole horizon and so may couple the segments.
To show that this does not happen, we split each of $\avoidPast{W}$ and $\pinning{W}$ into a part inside a buffered component and a part outside it.
For $i\in[K]$, let
\begin{align}
    &
    \avoidPastCompBuf{W}{i}
    \eqdef
    \{
        W_t
        \notin
        \forbiddenSet
        \textnormal{ for }
        t\in (\tLeft{i}:\tRight{i})
    \}
    \quad
    \mathrm{and}
    \quad
    \pinningComp{W}{i}
    \eqdef
    \{
        \traj{W}{\paddedOrdCompBoundary{i}}
        =
        \traj{\mbf{w}}{\paddedOrdCompBoundary{i}}
    \}
    .
    \label{eqn:definition_of_avoidance_and_pinning_events_on_components}
\end{align}
These are the parts of $\avoidPast{W}$ and $\pinning{W}$ that depend only on $\traj{W}{\paddedOrdComp{i}}$, as shown in \Cref{sec:proof_of_measurability_of_avoidance_and_pinning_events}.
\begin{lemma}
    \label{lem:measurability_of_avoidance_and_pinning_events}
    For $i\in [K]$, the events $\avoidPastCompBuf{W}{i}$ and $\pinningComp{W}{i}$ are both $\traj{W}{\paddedOrdComp{i}}$-measurable.
    Moreover, there exists a $\traj{W}{\paddedOrdCompExterior{i}}$-measurable event $\mcE^{(i)}_W$ such that
    \begin{equation}
        \label{eqn:measurability_of_avoidance_and_pinning_events}
        \avoidPast{W}\cap\pinning{W}
        =
        (\avoidPastCompBuf{W}{i}\cap\pinningComp{W}{i})\cap \mcE^{(i)}_W.
    \end{equation}
    In particular, $\avoidPastCompBuf{W}{i}\cap\pinningComp{W}{i}$ has positive probability.
\end{lemma}

In this decomposition, the event $\pinningComp{W}{i}$ makes the trajectory on the buffered component independent of the rest of the trajectory.
This independence persists under the full conditioning because the remaining events each constrain $W$ only inside or only outside the buffered component, but not both.
\Cref{prop:characterization_of_trajectory_segment_given_pinning} makes this precise.

\begin{proposition}
    \label{prop:characterization_of_trajectory_segment_given_pinning}
    \begin{equation}
        \label{eqn:characterization_of_trajectory_segment_given_pinning}
        \conditionalLawbig{\traj{W}{\cup_i\ordComp{i}}}{\avoidPast{W}\cap\pinning{W}}
        =
        \otimes_{i}
        \conditionalLawbig{\traj{W}{\ordComp{i}}}{\avoidPastCompBuf{W}{i} \cap \pinningComp{W}{i}}
        .
    \end{equation}
\end{proposition}

\begin{proof}
  Both conditionings have positive probability by \Cref{asm:main_assumption:positivity} and \Cref{lem:measurability_of_avoidance_and_pinning_events}, respectively.

  It suffices to show that the part of the trajectory on a buffered component $\paddedOrdComp{i}$ is independent of the part on its \emph{exterior} $\paddedOrdCompExterior{i}$ given (i) $\avoidPastCompBuf{W}{i} \cap \pinningComp{W}{i}$ and given (ii) $\avoidPast{W}\cap\pinning{W}$.

  To see that this suffices, note that each segment $\traj{W}{\ordComp{i}}$ in~\eqref{eqn:characterization_of_trajectory_segment_given_pinning} is a function of the trajectory on the corresponding buffered component, while all other segments are functions of the trajectory on its exterior (\Cref{lem:structure_of_buffered_components:separation_by_end_points}).
  The claimed independence in (ii) therefore makes each segment conditionally independent of all the others, giving
    \begin{equation}
        \label{eqn:characterization_of_trajectory_segment_given_pinning:factorization}
        \conditionalLawbig{\traj{W}{\cup_i\ordComp{i}}}{\avoidPast{W}\cap\pinning{W}}
        =
        \otimes_{i}
        \conditionalLawbig{\traj{W}{\ordComp{i}}}{\avoidPast{W}\cap\pinning{W}}
        .
    \end{equation}
  The independence in (i) lets us drop $\mcE^{(i)}_W$ from the conditioning of each segment in~\eqref{eqn:characterization_of_trajectory_segment_given_pinning:factorization}, as that event depends only on the trajectory at times in the buffered component's exterior (\Cref{lem:measurability_of_avoidance_and_pinning_events}).
  This leaves only $\avoidPastCompBuf{W}{i} \cap \pinningComp{W}{i}$ by~\eqref{eqn:measurability_of_avoidance_and_pinning_events}, giving~\eqref{eqn:characterization_of_trajectory_segment_given_pinning}.

  To prove the independence claimed in (i) and (ii), we first prove it given just $\pinningComp{W}{i}$.
  Suppose firstly that the boundary $\smash{\paddedOrdCompBoundary{i}}$ is empty.
  \Cref{lem:structure_of_buffered_components:separation_by_end_points} then forces either the buffered component or its exterior to be empty, so the asserted independence is vacuous.
  Suppose secondly that the boundary contains only one time, say $t$.
  Because $W$ is a Markov chain (see~\Cref{sec:setting}), its past and future are conditionally independent given $W_t$.
  And since the buffered component and its exterior lie on opposite sides of $t$ (\Cref{lem:structure_of_buffered_components:separation_by_end_points}) and $\pinningComp{W}{i}$ fixes $W_t$, the buffered component and the exterior are independent given the pinned boundary.
  Suppose finally that the boundary contains two times, say $s$ and $t$. 
  The separation argument that we just applied in the previous case applies again because a \gls{MC} is a Markov random field~\cite[Proposition~2.1]{chandgotia2014one}.

  We have thus shown that the part of the trajectory on a buffered component is independent of the part on its exterior given $\pinningComp{W}{i}$.
  To get (i), we condition further on $\avoidPastCompBuf{W}{i}$, and then get (ii) by conditioning on $\mcE^{(i)}_W$ (by~\eqref{eqn:measurability_of_avoidance_and_pinning_events}).
  This leaves the two parts of the trajectory conditionally independent, because two conditionally independent random variables remain so when conditioning further on an event that is measurable with respect to just one of the two variables.
  As required, the events $\avoidPastCompBuf{W}{i}$ and $\mcE^{(i)}_W$ are measurable with respect to the trajectory on the buffered component and on its exterior, respectively (\Cref{lem:measurability_of_avoidance_and_pinning_events}), so this proves (i) and (ii).
\end{proof}

Each segment of $W$ is thus left conditioned on avoiding the forbidden set on its buffered component and pinned at its boundary.
We next bound the effect of these conditionings.

\subsection{Trajectory on the components: approximate stationarity}\label{sec:trajectory_on_components_stationarity}

The $Y^{(i)}$ are independent stationary segments, so it remains to show that each $\traj{W}{\ordComp{i}}$ is nearly stationary.
The mixing buffer limits the effect of the pinning and avoidance outside $\ordComp{i}$.
The avoidance on $\ordComp{i}$ itself need not be negligible, however, as a component may span the whole horizon, and avoiding the forbidden set on such a long timescale is typically unlikely.
\Cref{lem:error_from_taking_stationary_trajectory} therefore only bounds the effect outside $\ordComp{i}$.
\begin{lemma}
    \label{lem:error_from_taking_stationary_trajectory}
    For $i\in[K]$,
    \begin{align}
        \label{eqn:error_from_taking_stationary_trajectory}
        \TV[\big]{
            \conditionalLawbig{
                \traj{W}{\ordComp{i}}
            }{
                \avoidPastCompBuf{W}{i} \cap \pinningComp{W}{i}
            }
            \!-\!
            \conditionalLawbig{
                \traj{W}{\ordComp{i}}
            }{
                \avoidPastCompInt{W}{i}
            }
        }
        &
        \leq
        5\psi_Q(\delta^*)
        +
        2\delta^*\chi_Q\statWeight{\forbiddenSet}
        ,
    \end{align}
    where
    \begin{equation}
        \label{eqn:interior_avoidance_event}
        \avoidPastCompInt{W}{i}
        \eqdef
        \{
            W_t\notin \forbiddenSet
            \textnormal{ for }
            t\in\ordComp{i}
        \}
        \supset
        \avoidPastCompBuf{W}{i}
    \end{equation}
    is the avoidance event restricted to $\ordComp{i}$.
    In particular, $\avoidPastCompInt{W}{i}$ has positive probability.
\end{lemma}
\begin{proof}
    Fix $i\in[K]$.
    The claim~\eqref{eqn:error_from_taking_stationary_trajectory} is exactly \Cref{lem:mixing_under_avoidance}'s conclusion, applied to the stationary chain $W$ on the buffered component $\msf{T}\equiv\paddedOrdComp{i}$ (recall \Cref{fig:illustration_of_buffered_components}), under the identifications
    \begin{equation}
        \delta\equiv\delta^*
        ,\quad
        [\msf{s}_-:\msf{s}_+]
        \equiv
        \ordComp{i}
        ,
        \quad
        \msf{S}_1
        \equiv
        (\tLeft{i}:\tRight{i})\setminus \ordComp{i}
        ,
        \quad
        \msf{V}_1
        \equiv
        \forbiddenSet
        ,
        \quad
        \mcEin
        \equiv
        \avoidPastCompInt{W}{i}
        ,
        \quad
        \mcEex
        \equiv
        \pinningComp{W}{i}\!
        .
        \label{eqn:error_from_taking_stationary_trajectory:def_of_times}
    \end{equation}
    Here, $\mcEin\cap \mcEex\cap \mcAex=\avoidPastCompBuf{W}{i} \cap \pinningComp{W}{i}$ because $\msf{S}_1$ and $S^{(i)}$ partition $(\tLeft{i}:\tRight{i})$, so $\mcEin\cap \mcAex$ is $\avoidPastCompBuf{W}{i}$ in~\eqref{eqn:definition_of_avoidance_and_pinning_events_on_components}.
    It remains to verify \Cref{lem:mixing_under_avoidance}'s hypotheses.

    The identifications immediately give that $[\msf{s}_-:\msf{s}_+]\subset\msf{T}$, that $\mcEin$ is $\traj{\msf{W}}{[\msf{s}_-:\msf{s}_+]}$-measurable, and that $\msf{S}_1$ is disjoint from $[\msf{s}_-:\msf{s}_+]$.
    The conditioning $\mcEin\cap\mcEex\cap\mcAex$ has positive probability  by \Cref{lem:measurability_of_avoidance_and_pinning_events} because it equals $\avoidPastCompBuf{W}{i}\cap\pinningComp{W}{i}$.

    Finally, $\mcEex$ is $\traj{\msf{W}}{\msf{T}\setminus (\msf{s}_--\delta^*:\msf{s}_++\delta^*)}$-measurable under~\eqref{eqn:error_from_taking_stationary_trajectory:def_of_times}, as it only pins the trajectory at times in the boundary in~\eqref{eqn:definition_of_buffered_components} by~\eqref{eqn:definition_of_avoidance_and_pinning_events_on_components}.
    That boundary is at least $\delta^*$ steps from $\ordComp{i}$ by \Cref{lem:structure_of_buffered_components:only_endpoints_coincide,lem:structure_of_buffered_components:distance_to_interior}, as the boundary times are pinned.
\end{proof}

\subsection{Proof of \texorpdfstring{\Cref{prop:reduction_to_stationary_segments}}{reduction to independent and stationary segments}}\label{sec:proof_of_approximation_of_trajectory_segments}

\begin{proof}
	We first show that $\avAll$ in~\eqref{eqn:definition_of_avoidance_event_for_Y} has positive probability.
    It suffices that each $\avSeg{i}$ has positive probability, as it depends only on $Y^{(i)}$ (which are independent; recall the paragraph above~\eqref{eqn:definition_of_avoidance_event_for_Y}).
    This holds because $\avSeg{i}$ has the same probability as $\avoidPastCompInt{W}{i}$ in~\eqref{eqn:interior_avoidance_event}, which is positive by \Cref{lem:error_from_taking_stationary_trajectory}.
    Indeed, $Y^{(i)}$ and $\traj{W}{\ordComp{i}}$ are identically distributed, and $\avSeg{i}$ is obtained from $\avoidPastCompInt{W}{i}$ by replacing $\traj{W}{\ordComp{i}}$ with $Y^{(i)}$.
    This proves positivity.
    We also record the following implication used below:
    \begin{equation}
        \label{eqn:reduction_to_stationary_segments:equality_of_laws}
        \conditionalLawbig{
            Y^{(i)}
        }{
            \avSeg{i}
        }
        =
        \conditionalLawbig{
            \traj{W}{\ordComp{i}}
        }{
            \avoidPastCompInt{W}{i}
        }
        .
    \end{equation}

	It remains to prove~\eqref{eqn:reduction_to_stationary_segments}.
    We compare both laws in~\eqref{eqn:reduction_to_stationary_segments} to an intermediate law.
    Let $g$ be the construction that produced the hitting indicators and windows of $Y$ in~\eqref{eqn:definition_of_indicator_family} to~\eqref{eqn:definition_of_window_around_hit_of_Y} so that $g(Y)=(I_Y,\,{(Y^{(k)}_x)}_{x,k})$.
    We apply the same construction to $\traj{W}{\cup_i\ordComp{i}}$, so by the triangle inequality
    \begin{align}
        \nonumber
        &
        \TV[\big]{
            \conditionalLawbig{
                (I_{\smash{W}},\,{(W^{(k)}_x)}_{x,k})
            }{
                \avoidPast{W}\cap\pinning{W}
            }
            -
            \conditionalLawbig{
                (I_Y,\,{(Y^{(k)}_x)}_{x,k})
            }{
                \avAll
            }
        }
        \\
        &
        \qquad
        \leq
        \TV[\big]{
            \conditionalLawbig{
                (I_{\smash{W}},\,{(W^{(k)}_x)}_{x,k})
            }{
                \avoidPast{W}\cap\pinning{W}
            }
            -
            \conditionalLawbig{
                g(\traj{W}{\cup_i\ordComp{i}})
            }{
                \avoidPast{W}\cap\pinning{W}
            }
        }
        \nonumber
        \\
        &
        \qquad
        +
        \TV[\big]{
            \conditionalLawbig{
                g(\traj{W}{\cup_i\ordComp{i}})
            }{
                \avoidPast{W}\cap\pinning{W}
            }
            -
            \conditionalLawbig{
                g(Y)
            }{
                \avAll
            }
        }
        .
        \label{eqn:reduction_to_stationary_segments:triangle_inequality}
    \end{align}
    We bound the two terms on the right-hand side of~\eqref{eqn:reduction_to_stationary_segments:triangle_inequality} in turn.

    For the first term, note that the hitting indicators in $g(\traj{W}{\cup_i\ordComp{i}})$, obtained by replacing $\smash[t]{Y^{(i)}_t}$ with $W_t$ in~\eqref{eqn:definition_of_indicator_family} and~\eqref{eqn:definition_of_hitting_indicator_array}, only record hits of the target set by $W$ at times in the interiors.
    By contrast, $I_W$ in~\eqref{eqn:definition_of_hitting_indicator_array_W} records the hits at all nonpinned times.
    These indicators thus coincide whenever there are no hits of the target set at a nonpinned time outside the interiors.
    The pairs $g(\traj{W}{\cup_i\ordComp{i}})$ and $(I_W,(W^{(k)}_x)_{x,k})$ then also coincide, because the windows in~\eqref{eqn:definition_of_window_around_hit_of_Y} and~\eqref{eqn:definition_of_windows} are those of $W$ around the hits recorded by these common indicators.
    The coupling inequality~\cite[Lemma~4.1.11]{roch2024modern} therefore bounds the first term in~\eqref{eqn:reduction_to_stationary_segments:triangle_inequality} by the conditional probability of a hit of the target set at a nonpinned time outside the interiors.
    \Cref{lem:hits_near_pinning_set_are_rare} bounds precisely this probability, so
    \begin{align}
        \nonumber
        \TV[\big]{
            \conditionalLawbig{
                (I_{\smash{W}},\,{(W^{(k)}_x)}_{x,k})
            }{
                \avoidPast{W}\cap\pinning{W}
            }
            -
            \conditionalLawbig{
                g(\traj{W}{\cup_i\ordComp{i}})
            }{
                \avoidPast{W}\cap\pinning{W}
            }
        }
        &
        \\
        \leq
        2M(\delta^*+\widthFixed)\chi_Q\statWeight{\forbiddenSet\cup\actFixed}
        &
        .
        \label{eqn:reduction_to_stationary_segments:coupling_inequality}
    \end{align}
    
    The second term in~\eqref{eqn:reduction_to_stationary_segments:triangle_inequality} is handled by factorizing both laws over the components.
	Indeed, the data processing inequality (\Cref{lem:data_processing_inequality}) applied to $g$ gives
    \begin{align}
        &
        \TV[\big]{
            \conditionalLawbig{
                g(\traj{W}{\cup_i\ordComp{i}})
            }{
                \avoidPast{W}\cap\pinning{W}
            }
            -
            \conditionalLawbig{
                g(Y)
            }{
                \avAll
            }
        }
        \nonumber
        \\
        &
        \qquad\qquad
		\leq
        \TV[\big]{
            \conditionalLawbig{
                \traj{W}{\cup_i\ordComp{i}}
            }{
                \avoidPast{W}\cap\pinning{W}
            }
            -
            \conditionalLawbig{
                Y
            }{
                \avAll
            }
        }
        .
        \label{eqn:reduction_to_stationary_segments:data_processing}
    \end{align}
    Both conditional laws on the right-hand side factorize, the left one by \Cref{prop:characterization_of_trajectory_segment_given_pinning} and the right one by independence of $Y^{(i)}$.
    Subadditivity of total variation distance for product measures (\Cref{lem:subadditivity_of_total_variation}) hence reduces this to the sum of the distances between $W$ and $Y$ on the components:
	\begin{align}
        \textnormal{RHS of~\eqref{eqn:reduction_to_stationary_segments:data_processing}}
		&
		=
        \TV[\big]{
			\otimes_i
            \conditionalLawbig{
                \traj{W}{\ordComp{i}}
            }{
				\avoidPastCompBuf{W}{i} \cap \pinningComp{W}{i}
            }
            -
			\otimes_i
            \conditionalLawbig{
                Y^{(i)}
            }{
                \avSeg{i}
            }
        }
		\nonumber
		\\
		&
		\leq
		\sum_i
        \TV[\big]{
            \conditionalLawbig{
                \traj{W}{\ordComp{i}}
            }{
                \avoidPastCompBuf{W}{i} \cap \pinningComp{W}{i}
            }
            -
            \conditionalLawbig{
                Y^{(i)}
            }{
                \avSeg{i}
            }
        }
		.
        \label{eqn:reduction_to_stationary_segments:factorization} 
	\end{align}
    We rewrite each summand on the last line of~\eqref{eqn:reduction_to_stationary_segments:factorization} using~\eqref{eqn:reduction_to_stationary_segments:equality_of_laws}, giving
	\begin{align}
		&
        \TV[\big]{
            \conditionalLawbig{
                \traj{W}{\ordComp{i}}
            }{
                \avoidPastCompBuf{W}{i} \cap \pinningComp{W}{i}
            }
            -
            \conditionalLawbig{
                Y^{(i)}
            }{
                \avSeg{i}
            }
        }
		\label{eqn:reduction_to_stationary_segments:lemma_application}
		\\
		&
		\quad
		=
        \TV[\big]{
            \conditionalLawbig{
                \traj{W}{\ordComp{i}}
            }{
                \avoidPastCompBuf{W}{i} \cap \pinningComp{W}{i}
            }
            -
            \conditionalLawbig{
                \traj{W}{\ordComp{i}}
            }{
                \avoidPastCompInt{W}{i}
            }
        }
		\leq
        5\psi_Q(\delta^*)
        +
        2\delta^*\chi_Q\statWeight{\forbiddenSet}
		,
		\nonumber
	\end{align}
	where the inequality is \Cref{lem:error_from_taking_stationary_trajectory}.

    Combining~\eqref{eqn:reduction_to_stationary_segments:triangle_inequality} and~\eqref{eqn:reduction_to_stationary_segments:lemma_application} yields
	\begin{align}
        \nonumber
        \TV[\big]{
            \conditionalLawbig{
                (I_W,\,(W^{(k)}_x)_{x,k})
            }{
                \avoidPast{W}\cap\pinning{W}
            }
            -
            \conditionalLawbig{
                (I_Y,\,(Y^{(k)}_x)_{x,k})
            }{
                \avAll
            }
        }
        &
        \\
        \leq
		2M(\delta^*+\widthFixed)\chi_Q\statWeight{\forbiddenSet\cup\actFixed}
		+
		K\bigl(5\psi_Q(\delta^*)+2\delta^*\chi_Q\statWeight{\forbiddenSet}\bigr)
        &
        .
		\label{eqn:reduction_to_stationary_segments:reduction_to_epsilon}      
	\end{align}
    The first term on the right-hand side is exactly $2\PhiColPin$ in~\eqref{eqn:marked_segment_approximation:error_split}.
    The other term is at most $5M\psi_Q(\delta^*)+2M\delta^*\chi_Q\statWeight{\forbiddenSet}$ (using $K\leq M$ by \Cref{lem:pinning_set_size_bounds}), which is $5\PhiMixPin+2M\delta^*\chi_Q\statWeight{\forbiddenSet}$ and hence at most $5\PhiMixPin+2\PhiColPin$ (using $\statWeight{\forbiddenSet}\leq\statWeight{\forbiddenSet\cup\actFixed}$ and $\delta^*\leq\delta^*+\widthFixed$).
    Adding these bounds gives \Cref{prop:reduction_to_stationary_segments}.
\end{proof}
 \section{Poisson approximation of the hits}\label{sec:poisson_approximation_of_the_hitting_times}

This section proves \Cref{prop:poisson_approximation_of_the_hitting_times}, comparing the hits of $Y$ with the independent Poisson counts $\tilde{J}$.
Throughout, we assume the hypothesis~\eqref{eqn:smallness_outline}.

We proceed in two steps.
\Cref{sec:poisson_approximation_of_the_hitting_times:setup,sec:poisson_approximation_of_the_hitting_times:moment_bounds} first establish a Poisson approximation for the hitting indicators of each segment of $Y$.
This yields a family of independent Poisson variables, but with different rates than $\tilde{J}$.
\Cref{sec:bounding_the_mean_shift} bounds this discrepancy.
\Cref{sec:proof_of_poisson_approximation_of_the_hitting_times} combines these to prove \Cref{prop:poisson_approximation_of_the_hitting_times}.

\subsection{Segment-wise Poisson approximation}\label{sec:poisson_approximation_of_the_hitting_times:setup}

This section shows that the hitting indicators $I^{(i)}$ of the segment $Y^{(i)}$, defined in~\eqref{eqn:definition_of_indicator_family}, are approximately Poisson-distributed.

\begin{proposition}
    \label{prop:poisson_process_approximation_of_indicator_array}
    For $i\in[K]$, let
    \begin{equation}
        \label{eqn:definition_of_poisson_process}
        J^{(i)}
        \eqdef
        (J^{(i)}_{t,x})_{(t,x)\in\ordCompInt{i} \times \actFixed}
        \quad
        \mathrm{with}
        \quad
        J^{(i)}_{t,x}
        \sim
        \mathrm{Poi}(\mu^{(i)}_{t,x})
        \quad
        \mathrm{and}
        \quad
        \mu^{(i)}_{t,x}
        \eqdef
        \mbbE\bigl[I^{(i)}_{t,x}\mid\avSeg{i}\bigr]
        ,
    \end{equation}
    with the $J^{(i)}_{t,x}$ independent of each other and of the $Y^{(i)}$.
    Then, for $i\in[K]$,
    \begin{equation}
        \label{eqn:poisson_process_approximation_of_indicator_array}
        \TV[\big]{
            \conditionalLaw{I^{(i)}}{\avSeg{i}}
            -
            \law{J^{(i)}}
        }
        \leq
        \varepsilon_{\mathrm{seg}}^{(i)}
        ,
    \end{equation}
    where for $\chi_Q$ as in~\eqref{eqn:definition_of_bridge_coefficient} and $\varepsilon_Q$ as in~\eqref{eqn:relative_visitation_estimate},
    \begin{equation}
        \label{eqn:definition_of_epsilon_seg}
        \begin{split}
            \varepsilon_{\mathrm{seg}}^{(i)}
            \eqdef
            4|\ordCompInt{i}|
            \biggl(
            &
            2\delta^*\statWeight{\actFixed}^{2}\bigl(1+\varepsilon_Q(\delta^*,\statWeight{\forbiddenSet})\bigr)^2
            \\
            &
            +
            2\delta^*\chi_Q\statWeight{\actFixed}\statWeight{\forbiddenSet\cup\actFixed}\bigl(1+\varepsilon_Q(\delta^*,\statWeight{\forbiddenSet})\bigr)
            +
            \statWeight{\actFixed}\varepsilon_Q(\delta^*,\statWeight{\forbiddenSet})
            \biggr)
            .
        \end{split}
    \end{equation}
\end{proposition}

We will prove \Cref{prop:poisson_process_approximation_of_indicator_array} using a Poisson-approximation result for weakly-dependent Bernoulli random variables~\cite[Theorem~2]{arratia1989two}, applied under the conditional measure
\begin{equation}
    \label{eqn:definition_of_segment_conditional_measures}
    \condP{\avSeg{i}}\eqdef \mbbP\bigl[\,\cdot\mid\avSeg{i}\bigr]
    \quad\mathrm{with}\quad
    \condE{\avSeg{i}}\eqdef \mbbE\bigl[\,\cdot\mid\avSeg{i}\bigr]
    .
\end{equation}
These are well-defined since $\avSeg{i}$ in~\eqref{eqn:definition_of_avoidance_event_for_Y} contains $\avAll$, which has positive probability by \Cref{prop:reduction_to_stationary_segments}.

Define for $i\in[K]$ and $t\in \ordCompInt{i}$,
\begin{equation}
    \label{eqn:definition_of_neighborhood_of_times}
    B_t^{(i)}
    \eqdef
    \window{t}{(\delta^*-1)}\cap \ordCompInt{i}
    \subseteq
    \ordCompInt{i}
    .
\end{equation}
Then define for $(t,x),(s,y)\in\ordCompInt{i}\times\actFixed$,
\begin{equation}
    \label{eqn:definition_of_two_moments}
    \mu_{t,x;s,y}^{(i)}
    \eqdef
    \condE{\avSeg{i}}\bigl[
        I^{(i)}_{t,x}I^{(i)}_{s,y}
    \bigr]
    ,
    \quad
    \beta^{(i)}_{t,x}
    \eqdef
    \condE{\avSeg{i}}\Bigl[
        \bigl|
            \,
            \condE{\avSeg{i}}\bigl[
                I^{(i)}_{t,x}
                \mid
                I^{(i)}_{t',x'}:(t',x')\notin B_t^{(i)}\times\actFixed
            \bigr]
            -
            \mu_{t,x}^{(i)}
        \bigr|
    \Bigr]
    .
\end{equation}
\cite[Theorem~2]{arratia1989two} bounds the total variation distance between $I^{(i)}$ and $J^{(i)}$ in terms of $\mu^{(i)}_{t,x}$, $\mu^{(i)}_{t,x;s,y}$, and $\beta^{(i)}_{t,x}$.
\Cref{lem:bounds_on_moments} bounds these parameters.
It is proven in \Cref{sec:poisson_approximation_of_the_hitting_times:moment_bounds}.
\begin{lemma}
    \label{lem:bounds_on_moments}
    The following hold for $i\in[K]$:
    \begin{lemmaenum}
        \item \label{lem:bounds_on_moments:first_moment}
        $
        \sum_{x\in\actFixed}\mu_{t,x}^{(i)}
        \leq
        \statWeight{\actFixed}\bigl(1+\varepsilon_Q(\delta^*,\statWeight{\forbiddenSet})\bigr)
        $
        for $t\in\ordCompInt{i}$;
        \item \label{lem:bounds_on_moments:second_moment}
        $
        \sum_{x,y\in\actFixed}\mu_{t,x;s,y}^{(i)}
        \leq
        \chi_Q\statWeight{\actFixed}\statWeight{\forbiddenSet\cup\actFixed}\bigl(1+\varepsilon_Q(\delta^*,\statWeight{\forbiddenSet})\bigr)
        $
        for $t,s\in\ordCompInt{i}$ with $s\neq t$;
        \item \label{lem:bounds_on_moments:independence}
        $
        \beta^{(i)}_{t,x}
        \leq
        2\Pi^Q_x\,\varepsilon_Q(\delta^*,\statWeight{\forbiddenSet})
        $
        for
        $(t,x)\in\ordCompInt{i} \times \actFixed$.
    \end{lemmaenum}
\end{lemma}

\begin{proof}[Proof of \Cref{prop:poisson_process_approximation_of_indicator_array} assuming \Cref{lem:bounds_on_moments}]
    Fix $i\in[K]$.
    We apply \cite[Theorem~2]{arratia1989two} under $\condP{\avSeg{i}}$ to the family $I^{(i)}$, with neighborhoods $B_t^{(i)}\times\actFixed$ for $(t,x)\in\ordCompInt{i}\times\actFixed$.
        As required, these neighborhoods contain $(t,x)$, and $I^{(i)}$ has $\mathrm{Ber}(\mu^{(i)}_{t,x})$ components under $\condP{\avSeg{i}}$ by the definition of $\mu^{(i)}_{t,x}$ in~\eqref{eqn:definition_of_poisson_process}.
    The theorem compares $I^{(i)}$ with a family of independent Poisson variables with means $\mu^{(i)}_{t,x}$, and $J^{(i)}$ is such a family by its definition in~\eqref{eqn:definition_of_poisson_process}.
    It also requires these means to be positive.
    They need not be, but the components of $I^{(i)}$ and $J^{(i)}$ for which $\mu^{(i)}_{t,x}=0$ vanish almost surely under $\condP{\avSeg{i}}$ and $\mbbP$, respectively, so dropping them leaves the total variation distance unchanged.
    The theorem therefore gives
    \begin{equation}
        \label{eqn:conditional_AGG}
        \TV{
            \lawUnder{I^{(i)}}{\condP{\avSeg{i}}}
            -
            \law{J^{(i)}}
        }
        \leq
        2(2b_1^{(i)}+2b_2^{(i)}+b_3^{(i)})
        ,
    \end{equation}
    where
    \begin{equation}
        \label{eqn:definition_of_the_moments}
        b_1^{(i)}
        \eqdef
        \quad
        \sum_{\mathclap{\substack{(t,x)\in \ordCompInt{i} \times \actFixed \\ (s,y)\in B_t^{(i)} \times \actFixed}}}
        \quad
        \mu_{t,x}^{(i)}\mu_{s,y}^{(i)}
        ,
        \qquad
        b_2^{(i)}
        \eqdef
        \quad
        \sum_{\mathclap{\substack{(t,x) \in \ordCompInt{i} \times \actFixed\\ (s,y)\in B_t^{(i)} \times \actFixed\setminus \{(t,x)\}}}}
        \quad
        \mu_{t,x;s,y}^{(i)}
        ,
        \qquad
        b_3^{(i)}
        \eqdef
        \quad
        \sum_{\mathclap{(t,x)\in\ordCompInt{i}\times \actFixed}}
        \quad
        \beta^{(i)}_{t,x}
        .
    \end{equation}
    We bound $b_1^{(i)}$, $b_2^{(i)}$, and $b_3^{(i)}$ using \Cref{lem:bounds_on_moments}.

    For $b_1^{(i)}$, group the double sum in its definition by time, splitting the sum over $(s,y)\in B_t^{(i)} \times \actFixed$ into sums over $s$ and over $y$, and bound each sum over the target set by \Cref{lem:bounds_on_moments:first_moment}.
    The latter applies for each $t\in \ordCompInt{i}$ and $s\in B_t^{(i)}$ as $B_t^{(i)}\subseteq\ordCompInt{i}$ by~\eqref{eqn:definition_of_neighborhood_of_times}.
    This gives
    \begin{equation}
        \label{eqn:conditional_AGG:b1}
        b_1^{(i)}
        =
        \sum_{t\in\ordCompInt{i}}\sum_{s\in B_t^{(i)}}
        \Bigl(\sum_{x\in\actFixed}\mu_{t,x}^{(i)}\Bigr)
        \Bigl(\sum_{y\in\actFixed}\mu_{s,y}^{(i)}\Bigr)
        \leq
        2\delta^*|\ordCompInt{i}|\statWeight{\actFixed}^{2}\bigl(1+\varepsilon_Q(\delta^*,\statWeight{\forbiddenSet})\bigr)^2
        ,
    \end{equation}
    where we used that $B_t^{(i)}$ contains at most $2\delta^*$ times, since it lies in the $(\delta^*-1)$-time window around time $t$ by~\eqref{eqn:definition_of_neighborhood_of_times}.

    For $b_2^{(i)}$, group the sum by time and split each inner sum over $(s,y)\in B_t^{(i)} \times \actFixed\setminus\{(t,x)\}$ into its $s=t$ and $s\neq t$ parts.
    The $s=t$ part vanishes, since $\mu_{t,x;t,y}^{(i)}=0$ for the remaining indices $y\neq x$ (as the product of indicators is identically zero), leaving
    \begin{equation}
        \label{eqn:conditional_AGG:b2}
        b_2^{(i)}
        =
        \sum_{t\in \ordCompInt{i}}
        \sum_{s\in B_t^{(i)}\setminus\{t\}}
        \sum_{x\in\actFixed}
        \sum_{y\in\actFixed}
        \mu_{t,x;s,y}^{(i)}
        \leq
        2\delta^*|\ordCompInt{i}|\chi_Q\statWeight{\actFixed}\statWeight{\forbiddenSet\cup\actFixed}\bigl(1+\varepsilon_Q(\delta^*,\statWeight{\forbiddenSet})\bigr)
        ,
    \end{equation}
    where the inequality bounds the inner sum by \Cref{lem:bounds_on_moments:second_moment} (again applicable for every $t\in \ordCompInt{i}$ and $s\in B_t^{(i)}\setminus\{t\}$ by~\eqref{eqn:definition_of_neighborhood_of_times}'s inclusion) and uses $|B_t^{(i)}\setminus\{t\}|\leq |B_t^{(i)}|\leq 2\delta^*$ as before.

    For $b^{(i)}_3$, summing \Cref{lem:bounds_on_moments:independence} over $(t,x)\in\ordCompInt{i}\times\actFixed$ gives the bound $2|\ordCompInt{i}|\statWeight{\actFixed}\allowbreak\varepsilon_Q(\delta^*,\statWeight{\forbiddenSet})$, since the $\Pi^Q_x$ sum to the stationary mass of the target set.
    Substituting into~\eqref{eqn:conditional_AGG} yields~\eqref{eqn:poisson_process_approximation_of_indicator_array}.
\end{proof}

\begin{remark}
    The Poisson approximation of \cite[Theorem~2]{arratia1989two} may alternatively be applied to the indicators $\indicator{Y^{(i)}_t = \cdot\,\, , \traj{Y^{(i)}}{\window{t}{\widthFixed}} = \cdot\,\,}$ to obtain a joint approximation of the hits \emph{and} the windows.
    \Cref{lem:bounds_on_moments} would then also need to control the distribution and dependence of the windows; we prefer to treat these separately in \Cref{sec:decoupling_trajectory_from_hitting_times}.
\end{remark}

\subsection{\texorpdfstring{Bounding the moments: proof of \Cref{lem:bounds_on_moments}}{Bounding the moments}}\label{sec:poisson_approximation_of_the_hitting_times:moment_bounds}

Fix $i\in[K]$.
We prove (i) to (iii) in turn for this $i$.

\emph{Proof of (i).}
The $\mu_{t,x}^{(i)}$ in~\eqref{eqn:definition_of_poisson_process} are exactly the probabilities that $Y^{(i)}$ hits target state $x$ at interior time $t$, conditioned on $\avSeg{i}$.
Their deviation from the stationary distribution is bounded by \Cref{lem:relative_visitation_estimate}, applied to the stationary segment $\msf{W}\equiv Y^{(i)}$ (defined above~\eqref{eqn:definition_of_avoidance_event_for_Y}) on $\msf{T}\equiv\ordComp{i}$ under the identifications
\begin{equation}
    \label{eqn:bounds_on_moments:concentration_identifications_for_first_moment}
    \msf{S} \equiv \ordComp{i}
    ,
    \quad
    \msf{V} \equiv \forbiddenSet
    ,
    \quad
    \delta \equiv \delta^*
    ,
\end{equation}
and $\mcEex$ the sure event.
Indeed, the lemma's avoidance event $\mcA$ in~\eqref{eqn:relative_visitation_estimate:avoidance_event} is $\avSeg{i}$ in~\eqref{eqn:definition_of_avoidance_event_for_Y}, so its conclusion~\eqref{eqn:relative_visitation_estimate} for $x\in\actFixed$ and $t\in\ordCompInt{i}$ reads
\begin{equation}
    \label{eqn:bounds_on_moments:relative_deviation_bound}
    \bigl|
        \mu_{t,x}^{(i)}
        -
        \Pi^Q_x
    \bigr|
    \leq
    \Pi^Q_x\,\varepsilon_Q\bigl(\delta^*,\statWeight{\forbiddenSet}\bigr)
    .
\end{equation}
Its assumptions hold because $\mcEex$ is trivially measurable as required, the conditioning $\avSeg{i}$ has positive probability by \Cref{prop:reduction_to_stationary_segments}, and $32\psi_Q(\delta^*)\leq1$ and $20\delta^*\chi_Q\statWeight{\forbiddenSet}\leq1$ by assumption~\eqref{eqn:smallness_outline}.
Finally, every state $x$ in the target set lies in $\msf{V}^{\mathrm{c}}$ (the target and forbidden sets being disjoint by \Cref{asm:main_assumption:disjointness}) and every interior time $t$ lies in $\msf{S}$ (each interior in~\eqref{eqn:definition_of_interior_ordered_component} being a subset of its component by construction).

Adding $\Pi^Q_x$ to both sides of~\eqref{eqn:bounds_on_moments:relative_deviation_bound} bounds $\mu^{(i)}_{t,x}$ from above by $(1+\varepsilon_Q(\delta^*,\statWeight{\forbiddenSet}))\Pi^Q_x$.
Summing over states in the target set, whose stationary masses sum to $\statWeight{\actFixed}$, proves \Cref{lem:bounds_on_moments:first_moment}.

\emph{Proof of (ii).}
Fix $s,t\in\ordCompInt{i}$ with $s\neq t$.
We first bound a single term in the sum over $x$.

The remaining sum of $\mu^{(i)}_{t,x;s,y}$ over states $y$ in the target set is the joint probability of hitting the target set at time $s$ and state $x$ at time $t$, conditioned on $\avSeg{i}$.
This probability is zero if $\mu^{(i)}_{t,x}$ is zero, so assume that the latter is positive.

Then by the chain rule for conditional probability,
\begin{equation}
    \label{eqn:bounds_on_moments:rewriting_second_moment}
    \sum_{y\in\actFixed}\mu_{t,x;s,y}^{(i)}
    =
    \condP{\avSeg{i}}\bigl[
        Y^{(i)}_t = x
        ,
        Y^{(i)}_{s} \in \actFixed
    \bigr]
    =
    \mu_{t,x}^{(i)}\,
    \mbbP\bigl[
        Y^{(i)}_{s} \in \actFixed
        \mid
        \{Y^{(i)}_t = x\}
        \cap
        \avSeg{i}
    \bigr]
    ,
\end{equation}
where in the last step we expanded the definition of $\condP{\avSeg{i}}$ in~\eqref{eqn:definition_of_segment_conditional_measures}.
\Cref{cor:bound_on_visitation_probability_while_avoiding}, applied to the stationary segment $\msf{W}\equiv Y^{(i)}$ on $\msf{T}\equiv\ordComp{i}$, bounds the conditional probability in~\eqref{eqn:bounds_on_moments:rewriting_second_moment} under the identifications
\begin{equation}
    \label{eqn:bounds_on_moments:identifications_for_second_moment}
    \msf{S} \equiv \{s\}
    ,
    \quad
    \msf{S}' \equiv \ordComp{i}
    ,
    \quad
    \msf{V} \equiv \actFixed
    ,
    \quad
    \msf{V}' \equiv \forbiddenSet
    ,
    \quad
    \mcE\equiv\{Y^{(i)}_t=x\}
    .
\end{equation}
As required, $\mcE$ is $\traj{\msf{W}}{\msf{S}^{\mathrm{c}}}$-measurable since $s\neq t$, and $\mcA\cap\mcE$ has probability $\mbbP[\avSeg{i}]\mu_{t,x}^{(i)}$, positive by assumption.
\Cref{cor:bound_on_visitation_probability_while_avoiding}'s conclusion thus reads
\begin{equation}
    \label{eqn:bounds_on_moments:second_moment_bound}
    \condProbbig{Y^{(i)}_{s} \in \actFixed}{\{Y^{(i)}_t = x\}\cap\avSeg{i}}
    \leq
    \chi_Q(\statWeight{\actFixed}+\statWeight{\forbiddenSet})
    =
    \chi_Q\statWeight{\forbiddenSet\cup\actFixed}
    ,
\end{equation}
where we used $|\msf{S}\cap\msf{S}'|\leq|\msf{S}|=1$ and disjointness of the target and forbidden sets (\Cref{asm:main_assumption:disjointness}).

Substituting~\eqref{eqn:bounds_on_moments:second_moment_bound} into~\eqref{eqn:bounds_on_moments:rewriting_second_moment} and summing over $x$ in the target set yields
\begin{equation}
    \sum_{x,y\in\actFixed}\mu_{t,x;s,y}^{(i)}
    \leq
    \chi_Q\statWeight{\forbiddenSet\cup\actFixed}\sum_{x\in\actFixed}\mu_{t,x}^{(i)}
    \leq
    \chi_Q\statWeight{\actFixed}\statWeight{\forbiddenSet\cup\actFixed}\bigl(1+\varepsilon_Q(\delta^*,\statWeight{\forbiddenSet})\bigr)
    ,
\end{equation}
where in the last step we used \Cref{lem:bounds_on_moments:first_moment}.
This proves \Cref{lem:bounds_on_moments:second_moment}.

\emph{Proof of (iii).}
Fix $(t,x)\in\ordCompInt{i}\times\actFixed$, and write
\begin{equation}
    \label{eqn:bounds_on_moments:shorthand_exterior_indicators}
    I^{(i)}_{\mathrm{ext}}
    \eqdef
    {\bigl(I^{(i)}_{t',x'}\bigr)}_{\smash{(t',x')\notin B_t^{(i)} \times \actFixed}}
\end{equation}
for the indicators that $\beta^{(i)}_{t,x}$ in~\eqref{eqn:definition_of_two_moments} conditions on.
As $I^{(i)}_{t,x}$ in~\eqref{eqn:definition_of_indicator_family} is the indicator that segment $i$ hits $x$ at time $t$, $\beta^{(i)}_{t,x}$ equal
\begin{equation}
    \beta^{(i)}_{t,x}
    =
    \condE{\avSeg{i}}\Bigl[
        \bigl|
            \condP{\avSeg{i}}\bigl[Y^{(i)}_t=x\mid I^{(i)}_{\mathrm{ext}}\bigr]
            -
            \mu_{t,x}^{(i)}
        \bigr|
    \Bigr]
    .
    \label{eqn:bounds_on_moments:reduction_to_pointwise_deviation}
\end{equation}

We bound the integrand in~\eqref{eqn:bounds_on_moments:reduction_to_pointwise_deviation} for every realization $\iota^{(i)}_{\mathrm{ext}}$ of $I^{(i)}_{\mathrm{ext}}$ with positive probability under $\condP{\avSeg{i}}$. 
That integrand compares the visitation probability of $x$ at time $t$ under two conditionings (recall the definitions in~\eqref{eqn:definition_of_segment_conditional_measures} and~\eqref{eqn:definition_of_poisson_process}).
We compare both of these to the stationary probability of $x$ by the triangle inequality:
\begin{align}
    \nonumber
    &
    \Bigl|
        \condProbbig{Y^{(i)}_t=x}{\avSeg{i}\cap\{I^{(i)}_{\mathrm{ext}}=\iota^{(i)}_{\mathrm{ext}}\}}
        -
        \mu_{t,x}^{(i)}
    \Bigr|
    \\
    &
    \qquad
    \leq
    \Bigl|
        \condProbbig{Y^{(i)}_t=x}{\avSeg{i}\cap\{I^{(i)}_{\mathrm{ext}}=\iota^{(i)}_{\mathrm{ext}}\}}-\Pi^Q_x
    \Bigr|
    +
    \Bigl|\Pi^Q_x-\condProb{Y^{(i)}_t=x}{\avSeg{i}}\Bigr|
    .
    \label{eqn:bounds_on_moments:pointwise_deviation}
\end{align}

The second term on the right-hand side is exactly the deviation~\eqref{eqn:bounds_on_moments:relative_deviation_bound} bounded in Part~(i) (recalling $\mu^{(i)}_{t,x}$'s definition in~\eqref{eqn:definition_of_poisson_process}).
The first term only adds $\{I^{(i)}_{\mathrm{ext}}=\iota^{(i)}_{\mathrm{ext}}\}$ to the conditioning, so \Cref{lem:relative_visitation_estimate} bounds it under the identifications~\eqref{eqn:bounds_on_moments:concentration_identifications_for_first_moment}, but now with $\mcEex\equiv\{I^{(i)}_{\mathrm{ext}}=\iota^{(i)}_{\mathrm{ext}}\}$ in place of the sure event.
As required, this event is still $\traj{\msf{W}}{\msf{T}\setminus\window{t}{(\delta-1)}}$-measurable, because $I^{(i)}_{\mathrm{ext}}$ depends on $Y^{(i)}$ only at times in $\ordCompInt{i}\setminus B_t^{(i)}$, which lie outside $\window{t}{(\delta^*-1)}$ by the definition of $B_t^{(i)}$ in~\eqref{eqn:definition_of_neighborhood_of_times}.
The conditioning $\mcA\cap \mcEex$ has positive probability by our choice of $\iota^{(i)}_{\mathrm{ext}}$.
We thus recover the same bound as~\eqref{eqn:bounds_on_moments:relative_deviation_bound},
\begin{equation}
    \label{eqn:bounds_on_moments:relative_deviation_bound_given_exterior}
    \Bigl|
        \condProbbig{Y^{(i)}_t=x}{\avSeg{i}\cap\{I^{(i)}_{\mathrm{ext}}=\iota^{(i)}_{\mathrm{ext}}\}}
        -
        \mu_{t,x}^{(i)}
    \Bigr|
    \leq
    2\Pi^Q_x\,\varepsilon_Q(\delta^*, \statWeight{\forbiddenSet})
    .
\end{equation}
This bound is uniform in $\iota^{(i)}_{\mathrm{ext}}$, and these $\iota^{(i)}_{\mathrm{ext}}$ have full measure under $\condP{\avSeg{i}}$.
Taking $\condE{\avSeg{i}}$ thus preserves this bound, and the expectation of the left-hand side of~\eqref{eqn:bounds_on_moments:relative_deviation_bound_given_exterior} is $\beta^{(i)}_{t,x}$ by~\eqref{eqn:bounds_on_moments:reduction_to_pointwise_deviation}.
This proves \Cref{lem:bounds_on_moments:independence}.
\qed

\subsection{Bounding the mean-shift}\label{sec:bounding_the_mean_shift}

\Cref{prop:poisson_process_approximation_of_indicator_array} approximates each $I^{(i)}$ by a Poisson family with rates $\mu^{(i)}_{t,x}$, rather than the rates $\Pi^Q_x$ of $\tilde{J}$.
This section bounds the residual error.

As with $I_Y$ in~\eqref{eqn:definition_of_hitting_indicator_array}, we extend the $J^{(i)}$ in~\eqref{eqn:definition_of_poisson_process} with zeros outside the interiors to obtain
\begin{equation}
    \label{eqn:definition_of_padded_poisson_array}
    \hat{J}
    \eqdef
    (\hat{J}_{t,x})_{(t,x)\in(\horizon\setminus\pinningSetFixed)\times\actFixed}
    ,
    \quad
    \hat{J}_{t,x}
    \eqdef
    J^{(i)}_{t,x}
    \textnormal{ for } t\in\ordCompInt{i}
    ,
    \quad
    \hat{J}_{t,x}
    \eqdef
    0
    \textnormal{ otherwise}
    .
\end{equation}
\begin{lemma}
    \label{lem:bound_on_mean_shift}
    For $\tilde{J}$ as in~\eqref{eqn:definition_of_poisson_array} and $\hat{J}$ as in~\eqref{eqn:definition_of_padded_poisson_array},
    \begin{equation}
        \label{eqn:bound_on_mean_shift}
        \TV[\big]{
            \lawbig{\hat{J}}
            -
            \law{\tilde{J}}
        }
        \leq
        \statWeight{\actFixed}
        \Bigl(
            |\horizon|
            \varepsilon_Q\bigl(\delta^*,\statWeight{\forbiddenSet}\bigr)
            +
            2M(\delta^*+\widthFixed)
        \Bigr)
        .
    \end{equation}
\end{lemma}

\begin{proof}
    The total variation distance between two Poisson distributions is at most the absolute difference of their means~\cite[Example~4.1.12]{roch2024modern}.
    Since $\hat{J}$ and $\tilde{J}$ are families of independent Poisson random variables (recall~\eqref{eqn:definition_of_padded_poisson_array} and then~\eqref{eqn:definition_of_poisson_process}, and~\eqref{eqn:definition_of_poisson_array}, respectively), the subadditivity of total variation distance for product measures (\Cref{lem:subadditivity_of_total_variation}) and this bound give
    \begin{equation}
        \label{eqn:bound_on_mean_shift:mean_sum}
        \TV[\big]{
            \lawbig{\hat{J}}
            -
            \law{\tilde{J}}
        }
        \leq
        \quad
        \sum_{\mathclap{(t,x)\in(\horizon\setminus\pinningSetFixed)\times\actFixed}}
        \quad
        \bigl|
            \hat{\mu}_{t,x}
            -
            \Pi^Q_x
        \bigr|
        ,
    \end{equation}
    where $\hat{\mu}_{t,x}$ denotes the mean of $\hat{J}_{t,x}$ in~\eqref{eqn:definition_of_padded_poisson_array}, and $\Pi^Q_x$ is that of $\tilde{J}_{t,x}$.

    We split the sum in~\eqref{eqn:bound_on_mean_shift:mean_sum} according to whether $t$ is an interior time or not.
    Indeed, $\hat{\mu}_{t,x}$ vanishes outside these interiors and equals $\mu^{(i)}_{t,x}$ for times inside them.
    Thus,
    \begin{align}
        \sum_{(t,x)\in(\horizon\setminus\pinningSetFixed)\times\actFixed}
        \bigl|
            \hat{\mu}_{t,x}
            -
            \Pi^Q_x
        \bigr|
        =
        E_1
        +
        E_2
        ,
        \quad
        \mathrm{where}
        \quad
        E_1
        &
        \eqdef
        \sum_{i}
        \sum_{t\in\ordCompInt{i}}
        \sum_{x\in\actFixed}
        \bigl|
            \mu^{(i)}_{t,x}
            -
            \Pi^Q_x
        \bigr|
        \nonumber
        \\
        \mathrm{and}
        \quad
        E_2
        &
        \eqdef
        |(\horizon\setminus\pinningSetFixed)\setminus\cup_i\ordCompInt{i}|
        \statWeight{\actFixed}
        ,
        \label{eqn:bound_on_mean_shift:split}
    \end{align}
    where we further summed the $\Pi^Q_x$ in $E_2$ to the stationary mass of the target set.

    We first bound $E_1$.
    Its terms are exactly the deviations bounded in~\eqref{eqn:bounds_on_moments:relative_deviation_bound}, which holds for each $i\in[K]$ and every $(t,x)\in\ordCompInt{i}\times\actFixed$, so each term is at most $\Pi^Q_x\,\varepsilon_Q(\delta^*,\statWeight{\forbiddenSet})$.
    Substituting into $E_1$ yields
    \begin{equation}
        \label{eqn:bound_on_mean_shift:term_1_bound}
        E_1
        \leq
        |\cup_i\ordCompInt{i}\,|\,\statWeight{\actFixed}\,\varepsilon_Q\bigl(\delta^*,\statWeight{\forbiddenSet}\bigr)
        \leq
        |\horizon|
        \statWeight{\actFixed}\,\varepsilon_Q\bigl(\delta^*,\statWeight{\forbiddenSet}\bigr)
        ,
    \end{equation}
    where we again summed the stationary masses over the target set. 
    The last inequality used the fact that $\cup_i \ordCompInt{i}\subset\horizon$, which is true because the interiors lie inside their components by their definition in~\eqref{eqn:definition_of_interior_ordered_component}, and these components partition the smaller set $\horizon\setminus\pinningSetFixed_{\delta^*}$ by~\eqref{eqn:definition_of_ordered_components}.

    Next, \Cref{lem:pinning_set_size_bounds} implies that $E_2\leq 2M\statWeight{\actFixed}(\delta^*+\widthFixed)$.
    Combination with~\eqref{eqn:bound_on_mean_shift:split} and~\eqref{eqn:bound_on_mean_shift:term_1_bound} yields~\eqref{eqn:bound_on_mean_shift}.
\end{proof}

\subsection{Proof of \texorpdfstring{\Cref{prop:poisson_approximation_of_the_hitting_times}}{Poisson approximation of the hits}}\label{sec:proof_of_poisson_approximation_of_the_hitting_times}

We combine \Cref{prop:poisson_process_approximation_of_indicator_array,lem:bound_on_mean_shift} to prove \Cref{prop:poisson_approximation_of_the_hitting_times}.

\begin{proof}
    We compare each of $I_Y$ and $\tilde{J}$ with $\hat{J}$ in~\eqref{eqn:definition_of_padded_poisson_array} and then conclude by the triangle inequality.

    To compare $I_Y$ with $\hat{J}$ it suffices to compare the underlying families $(I^{(i)})_i$ and $(J^{(i)})_i$, as both $I_Y$ and $\hat{J}$ are concatenations of them padded with zeros.
    The data processing inequality (\Cref{lem:data_processing_inequality}) gives
    \begin{equation}
        \TV[\big]{
            \conditionalLawbig{
                I_Y
            }{
                \avAll
            }
            -
            \lawbig{\hat{J}}
        }
        \leq
        \TV[\big]{
            \conditionalLawbig{
                (I^{(i)})_i
            }{
                \avAll
            }
            -
            \lawbig{
                (J^{(i)})_i
            }
        }
        .
        \label{eqn:poisson_approximation_of_the_hitting_times:data_processing}
    \end{equation}
    The laws on the right-hand side both factorize over $i$; for $(J^{(i)})_i$ by definition, and for $(I^{(i)})_i$ because the segments $Y^{(i)}$ are independent, each $I^{(i)}$ records only the hits of $Y^{(i)}$, and $\avAll$ in~\eqref{eqn:definition_of_avoidance_event_for_Y} is the intersection of the $\avSeg{i}$, each of which depends only on $Y^{(i)}$.
    Hence, by the subadditivity of total variation distance for product measures (\Cref{lem:subadditivity_of_total_variation}) and \Cref{prop:poisson_process_approximation_of_indicator_array},
    \begin{align}
        \TV[\big]{
            \conditionalLawbig{(I^{(i)})_i}{\avAll}
            -
            \lawbig{(J^{(i)})_i}
        }
        &=
        \TV[\big]{
            \otimes_i\conditionalLawbig{I^{(i)}}{\avSeg{i}}
            -
            \otimes_i\lawbig{J^{(i)}}
        }
        \nonumber
        \\
        &\leq
        \sum_i
        \TV[\big]{
            \conditionalLawbig{I^{(i)}}{\avSeg{i}}
            -
            \lawbig{J^{(i)}}
        }
        \leq
        \sum_i \varepsilon_{\mathrm{seg}}^{(i)}
        .
        \label{eqn:poisson_approximation_of_the_hitting_times:independence_of_components}
    \end{align}
    Combining~\eqref{eqn:poisson_approximation_of_the_hitting_times:data_processing} and \eqref{eqn:poisson_approximation_of_the_hitting_times:independence_of_components} with \Cref{lem:bound_on_mean_shift} for the remaining difference between $\hat{J}$ and $\tilde{J}$, we conclude by the triangle inequality
    \begin{equation}
        \label{eqn:poisson_approximation_of_the_hitting_times:mean_shift}
        \TV[\big]{
            \conditionalLawbig{
                I_Y
            }{
                \avAll
            }
            -
            \law{\tilde{J}}
        }
        \leq
        \Bigl(\sum_i \varepsilon_{\mathrm{seg}}^{(i)}\Bigr)
        +
        \statWeight{\actFixed}
        \Bigl(
            |\horizon|
            \varepsilon_Q\bigl(\delta^*,\statWeight{\forbiddenSet}\bigr)
            +
            2M(\delta^*+\widthFixed)
        \Bigr)
        .
    \end{equation}
    It remains to bound the right-hand side of~\eqref{eqn:poisson_approximation_of_the_hitting_times:mean_shift} by $80\PhiMixHit+98\PhiColHit+2\PhiColPin$, for $\PhiMixHit$, $\PhiColHit$, and $\PhiColPin$ as in~\eqref{eqn:marked_segment_approximation:error_split}.

    Both terms depend on $|\horizon|\statWeight{\actFixed}\,\varepsilon_Q(\delta^*,\statWeight{\forbiddenSet})$.
    Expanding $\varepsilon_Q$ in~\eqref{eqn:relative_visitation_estimate},
    \begin{equation}
        \label{eqn:poisson_approximation_of_the_hitting_times:visitation_error_bound}
        |\horizon|\statWeight{\actFixed}\,\varepsilon_Q(\delta^*,\statWeight{\forbiddenSet})
        =
        16|\horizon|\statWeight{\actFixed}\psi_Q(\delta^*)
        +
        10|\horizon|\statWeight{\actFixed}\delta^*\chi_Q\statWeight{\forbiddenSet}
        \leq
        16\PhiMixHit+10\PhiColHit
        ,
    \end{equation}
    where in the last step we identified the first term as $16\PhiMixHit$, and bounded the second by $10\PhiColHit$ (since $\statWeight{\forbiddenSet}\leq\statWeight{\forbiddenSet\cup\actFixed}$ and $\delta^*\leq\delta^*+\widthFixed$).

    For the first summand, the definition of $\varepsilon_{\mathrm{seg}}^{(i)}$ in~\eqref{eqn:definition_of_epsilon_seg} and $\sum_i|\ordCompInt{i}|\leq|\horizon|$ give
    \begin{align}
        \nonumber
        \smash{\sum_{i}}\varepsilon_{\mathrm{seg}}^{(i)}
        \leq
        &
        8|\horizon|\delta^*\statWeight{\actFixed}^{2}\bigl(1+\varepsilon_Q(\delta^*,\statWeight{\forbiddenSet})\bigr)^2
        \\
        +
        &
        8|\horizon|\delta^*\chi_Q\statWeight{\actFixed}\statWeight{\forbiddenSet\cup\actFixed}\bigl(1+\varepsilon_Q(\delta^*,\statWeight{\forbiddenSet})\bigr)
        \nonumber
        \\
        +
        &
        4|\horizon|\statWeight{\actFixed}\,\varepsilon_Q(\delta^*,\statWeight{\forbiddenSet})
        \nonumber
        \\
        \leq
        &
        48|\horizon|\delta^*\chi_Q\statWeight{\actFixed}\statWeight{\forbiddenSet\cup\actFixed}
        +
        4(16\PhiMixHit+10\PhiColHit)
        ,
        \label{eqn:poisson_approximation_of_the_hitting_times:seg_sum_intermediate}
    \end{align}
    where the last inequality bounds the last term using~\eqref{eqn:poisson_approximation_of_the_hitting_times:visitation_error_bound} and combines the first two terms using $1+\varepsilon_Q(\delta^*,\statWeight{\forbiddenSet})\leq 2$ (by the definition of $\varepsilon_Q$ and~\eqref{eqn:smallness_outline}), $\statWeight{\actFixed}\leq\statWeight{\forbiddenSet\cup\actFixed}$, and $\chi_Q\geq1$ (\Cref{lem:chi_at_least_one}).
    The first term of~\eqref{eqn:poisson_approximation_of_the_hitting_times:seg_sum_intermediate} is at most $48\PhiColHit$ (using $\delta^*\leq \delta^*+\widthFixed$), so
    \begin{equation}
        \label{eqn:poisson_approximation_of_the_hitting_times:seg_sum_bound}
        \smash{\sum_{i}}\varepsilon_{\mathrm{seg}}^{(i)}
        \leq
        48\PhiColHit
        +
        4\bigl(16\PhiMixHit+10\PhiColHit\bigr)
        =
        64\PhiMixHit+88\PhiColHit
        .
    \end{equation}

    The second term on the right-hand side of~\eqref{eqn:poisson_approximation_of_the_hitting_times:mean_shift} is at most $16\PhiMixHit+10\PhiColHit+2\PhiColPin$ by~\eqref{eqn:poisson_approximation_of_the_hitting_times:visitation_error_bound} and $M(\delta^*+\widthFixed)\statWeight{\actFixed}\leq\PhiColPin$, the latter since $\chi_Q\geq1$ (\Cref{lem:chi_at_least_one}) and $\statWeight{\actFixed}\leq\statWeight{\forbiddenSet\cup\actFixed}$.
    Adding this to~\eqref{eqn:poisson_approximation_of_the_hitting_times:seg_sum_bound} proves \Cref{prop:poisson_approximation_of_the_hitting_times}.
\end{proof}
 \section{Decoupling the surrounding trajectory from the hitting times}\label{sec:decoupling_trajectory_from_hitting_times}

This section proves \Cref{prop:decoupling_the_hitting_times_from_the_trajectory}.

We first bound the integrand in~\eqref{eqn:decoupling_the_hitting_times_from_the_trajectory} for a fixed realization of the hitting indicators.
\Cref{sec:decomposition_into_single_hit_contributions} decomposes it into single-hit contributions, which \Cref{sec:approximation_of_the_trajectory_around_hits} then bounds.
\Cref{sec:proof_of_decoupling_the_hitting_times_from_the_trajectory} integrates over all realizations to conclude.

Until \Cref{sec:proof_of_decoupling_the_hitting_times_from_the_trajectory}, we fix a realization $\iota$ of $Y$'s hitting indicators that has positive probability given $\avAll$, and let
\begin{equation}
    \label{eqn:fixed_indicators}
    \recordEv\eqdef\{I_Y=\iota\}
\end{equation}
be the event that $Y$ reproduces these hitting indicators.
The integrand in~\eqref{eqn:decoupling_the_hitting_times_from_the_trajectory} then satisfies
\begin{align}
    \nonumber
    &
    \TV[\big]{
        \conditionalLawUnderbig{
            {(Y^{(k)}_x)}_{x,k}
        }{
            I_Y
        }{
            \condP{\avAll}
        }
        -
        \otimes_x \kappa_x^{\otimes \nHits{Y}{x}}
    }
    \\
    &
    \qquad\qquad
    =
    \TV[\big]{
        \conditionalLawbig{
            {(Y^{(k)}_x)}_{x,k}
        }{
            \avAll\cap\recordEv
        }
        -
        \otimes_x \kappa_x^{\otimes \nHitsFix{\iota}{x}}
    }
    \quad
    \textnormal{a.s. on }
    \recordEv
    ,
    \label{eqn:decoupling_the_hitting_times_from_the_trajectory:per_realization}
\end{align}
where $\nHitsFix{\iota}{x}\eqdef\sum_t\iota_{t,x}$ is the value of the number of hits $\nHits{Y}{x}$ of $x$ by $Y$ on $\recordEv$.

\subsection{Decomposition into single-hit contributions}\label{sec:decomposition_into_single_hit_contributions}

We decompose the right-hand side of~\eqref{eqn:decoupling_the_hitting_times_from_the_trajectory:per_realization} into single-hit contributions.

The first step is to reindex the family of windows.
These windows are presently indexed by the state they hit, which obscures the independence of the segments $Y^{(i)}$ from which $Y$ is built.
We therefore reindex them by the segment in which each hit occurs.

For $i\in[K]$, let
\begin{equation}
    \label{eqn:definition_of_trajectory_segment_around_hit}
    \hat{Y}^{(i,m)}
    =
    \bigl(\hat{Y}^{(i,m)}_s\bigr)_{\smash{s\in\window{0}{\widthFixed}}}
    \eqdef
    \Bigl(
        Y^{(i)}_{\hitTimeComp{\iota}{i}{m}+s}
    \Bigr)_{\smash{s\in\window{0}{\widthFixed}}}
\end{equation}
be the window of $Y^{(i)}$ around the $m$th interior hit recorded by $\iota$ in component $i$.
Here, $\hitTimeComp{\iota}{i}{1}<\ldots<\hitTimeComp{\iota}{i}{\nHitsCompFix{\iota}{i}}$ are the ordered times at which $\iota$ records a hit of the target set in component $i$, and $\hitVertexComp{\iota}{i}{m}$ is the state hit there; therefore
\begin{equation}
    \label{eqn:definition_of_hits_of_iota}
    \{
        (\hitTimeComp{\iota}{i}{m},\hitVertexComp{\iota}{i}{m}): m\in[\nHitsCompFix{\iota}{i}]
    \}
    =
    \{
        (t,x)\in\ordCompInt{i}\times \actFixed:
        \iota_{t,x}=1
    \}
    .
\end{equation}
The windows in~\eqref{eqn:definition_of_trajectory_segment_around_hit} are well-defined since $\hitTimeComp{\iota}{i}{m}$ lies in the interior~\eqref{eqn:definition_of_interior_ordered_component}, so the window lies inside a component.

On $\recordEv$, the windows in~\eqref{eqn:definition_of_trajectory_segment_around_hit} are exactly the windows in~\eqref{eqn:decoupling_the_hitting_times_from_the_trajectory:per_realization}, reindexed by the segment containing each hit (\Cref{lem:reindexing_of_hits}).

\Cref{lem:decomposition_into_single_hit_contributions} now gives the decomposition of~\eqref{eqn:decoupling_the_hitting_times_from_the_trajectory:per_realization} into single-hit contributions, one for each window in~\eqref{eqn:definition_of_trajectory_segment_around_hit}.
Like the segments, these windows are independent across $i$, so this decomposition splits into independent terms for each segment.
A proof is in \Cref{sec:proof_of_decomposition_into_single_hit_contributions}.

\begin{lemma}
    \label{lem:decomposition_into_single_hit_contributions}
    Let $\recordEvSeg{i}\eqdef\{I^{(i)}=\iota^{(i)}\}$, where $\iota^{(i)}$ is the restriction of $\iota$ in~\eqref{eqn:fixed_indicators} to $\ordCompInt{i}\times\actFixed$.
    Then
    \begin{equation}
        \label{eqn:decomposition_into_single_hit_contributions:reduction_to_segment_wise_comparisons}
        \textnormal{RHS of }\eqref{eqn:decoupling_the_hitting_times_from_the_trajectory:per_realization}
        \leq
        \sum_i
        \mathrm{TV}^{(i)}
        \quad\mathrm{and}\quad
        \mathrm{TV}^{(i)}
        \leq
        \sum_{m}
        \mbbE\bigl[
            \mathrm{TV}^{(i,m)}
            \mid
            \avSeg{i}\cap\recordEvSeg{i}
        \bigr]
        \textnormal{ for }i\in[K]
        ,
    \end{equation}
    where, for $i\in[K]$, $m\in \bigl[\nHitsCompFix{\iota}{i}\bigr]$, and $\condP{\avSeg{i}\cap\recordEvSeg{i}}\eqdef\mbbP[\,\cdot\mid\avSeg{i}\cap\recordEvSeg{i}]$,
    \begin{align}
        &
        \mathrm{TV}^{(i)}
        \eqdef
        \TV[\big]{
            \conditionalLawbig{(\hat{Y}^{(i,m)})_{m}}{\avSeg{i}\cap\recordEvSeg{i}}
            -
            \otimes_{m}
            \kappa_{\hitVertexComp{\iota}{i}{m}}
        }
        \quad
        \mathrm{and}
        \nonumber
        \\
        &
        \mathrm{TV}^{(i,m)}
        \eqdef
        \TV[\big]{
            \conditionalLawUnderbig{
                \hat{Y}^{(i,m)}
            }{
                (\hat{Y}^{(i,m')})_{m'<m}
            }{
                \condP{\avSeg{i}\cap\recordEvSeg{i}}
            }
            -
            \kappa_{\hitVertexComp{\iota}{i}{m}}
        }
        .
        \label{eqn:decomposition_into_single_hit_contributions:definition_of_single_segment_contribution}
    \end{align}
    In particular, $\avSeg{i}\cap\recordEvSeg{i}$ has positive probability for $i\in[K]$.
\end{lemma}

Each single-hit distance $\mathrm{TV}^{(i,m)}$ compares the conditional law of a window with $\kappa_{\hitVertexComp{\iota}{i}{m}}$.
These laws differ because that window is taken from a segment that is conditioned on avoiding the forbidden set, on reproducing a fixed pattern of hits, and on the preceding windows.
By contrast, $\kappa_{\hitVertexComp{\iota}{i}{m}}$ only conditions a stationary window on the hit at its center.
\Cref{lem:rewrite_of_single_hit_distance} writes these constraints in terms of avoidance and pinning events.

\begin{lemma}
    \label{lem:rewrite_of_single_hit_distance}
    Let $i\in[K]$, $m\in\bigl[\nHitsCompFix{\iota}{i}\bigr]$, and $(\mbf{y}^{(i,m')})_{m'<m}$ be a realization of the windows $(\hat{Y}^{(i,m')})_{m'<m}$.
    If this realization is attained with positive probability given $\avSeg{i}\cap\recordEvSeg{i}$, then
    \begin{equation}
        \label{eqn:rewrite_of_single_hit_distance}
        \mathrm{TV}^{(i,m)}
        \!
        =
        \TV[\big]{
            \conditionalLawbig{
                \hat{Y}^{(i,m)}
            }{
                \avAllSeg{i}\cap\pinWindows{i}{m}\cap\hitSeg{i}
            }
            -
            \conditionalLawbig{
                \hat{Y}^{(i,m)}
            }{
                \hitSegWindow{i}{m}
            }
        }
        \quad\!\!
        \textnormal{a.s. on }
        \pinWindows{i}{m}\!
        .
    \end{equation}
    Here,
    \begin{align}
        &
        \avAllSeg{i}
        \eqdef
        \avSeg{i}
        \cap
        \{
            Y^{(i)}_t\notin \actFixed
            \textnormal{ for }
            t\in \ordCompInt{i} \setminus \hitSetComp{\iota}{i}
        \}
        ,
        &
        &
        \pinWindows{i}{m}
        \eqdef
        \cap_{m'<m}\{\hat{Y}^{(i,m')}=\mbf{y}^{(i,m')}\}
        ,
        \nonumber
        \\
        &
        \hitSegWindow{i}{m'}
        \eqdef
        \bigl\{
            Y^{(i)}_{h^{(i,m')}(\iota)} = \hitVertexComp{\iota}{i}{m'}
        \bigr\}
        \textnormal{ for }
        m'\in\bigl[\nHitsCompFix{\iota}{i}\bigr]
        ,
        &
        &
        \hitSeg{i}
        \eqdef
        \cap_{m'}\hitSegWindow{i}{m'}
        .
        \label{eqn:definition_of_avoidance_event_components_for_a_single_component}
    \end{align}
    In particular, $\avAllSeg{i}\cap\pinWindows{i}{m}\cap\hitSeg{i}$ has positive probability.
\end{lemma}

\begin{proof}
  We are going to evaluate~\eqref{eqn:decomposition_into_single_hit_contributions:definition_of_single_segment_contribution} to prove~\eqref{eqn:rewrite_of_single_hit_distance}.

  \underline{Step 1.}
  We first study the left conditional probability in~\eqref{eqn:decomposition_into_single_hit_contributions:definition_of_single_segment_contribution}.
  The conditioning variables $(\hat{Y}^{(i,m')})_{m'<m}$ take the values $(\mbf{y}^{(i,m')})_{m'<m}$ on $\pinWindows{i}{m}$.
  This event has positive probability given $\avSeg{i}\cap\recordEvSeg{i}$ by our hypothesis about these values, so
  \begin{equation}
    \label{eqn:rewrite_of_single_hit_distance:first_law}
    \conditionalLawUnderbig{
      \hat{Y}^{(i,m)}
    }{
      (\hat{Y}^{(i,m')})_{m'<m}
    }{
      \condP{\avSeg{i}\cap\recordEvSeg{i}}
    }
    =
    \conditionalLawbig{
      \hat{Y}^{(i,m)}
    }{
      \avSeg{i}\cap\recordEvSeg{i}\cap\pinWindows{i}{m}
    }
    \quad
    \textnormal{a.s. on }
    \pinWindows{i}{m}
    .
  \end{equation}
  Note that the right conditional probability is well-defined because
  \begin{equation}
    \mbbP\bigl[ \avSeg{i}\cap\recordEvSeg{i}\cap\pinWindows{i}{m} \bigr]
    =
    \condProbbig{\pinWindows{i}{m}}{\avSeg{i}\cap\recordEvSeg{i}}
    \mbbP\bigl[ \avSeg{i}\cap\recordEvSeg{i} \bigr]
     > 0
     ,
    \label{eqn:rewrite_of_single_hit_distance:positivity}
  \end{equation}
  where the first factor is positive by hypothesis, and the second by \Cref{lem:decomposition_into_single_hit_contributions}.

  We now rewrite the conditioning event $\recordEvSeg{i}$, showing that
  \begin{equation}
    \label{eqn:rewrite_of_single_hit_distance:set_equality}
    \recordEvSeg{i}
    =
    \hitSeg{i}
    \cap
    \{
      Y^{(i)}_t\notin \actFixed
      \textnormal{ for }
      t\in \ordCompInt{i} \setminus \hitSetComp{\iota}{i}
    \}
    .
  \end{equation}
  Recall here that $\recordEvSeg{i}$ is defined in~\Cref{lem:decomposition_into_single_hit_contributions} as the event that $Y^{(i)}$'s hitting indicators in~\eqref{eqn:definition_of_indicator_family} are given by the realization $\iota^{(i)}$.
  These indicators record for each interior time whether $Y^{(i)}$ is at a target state and if so which one.
  Recall also that the $\hitTimeComp{\iota}{i}{m'}$ are defined below~\eqref{eqn:definition_of_trajectory_segment_around_hit} as the times at which $\iota^{(i)}$ records a hit, with $\hitVertexComp{\iota}{i}{m'}$ being the state hit at that time.

  Suppose first that $\recordEvSeg{i}$ occurs.
  The hitting indicators of $Y^{(i)}$ then record a hit of $\hitVertexComp{\iota}{i}{m'}$ at each time $\hitTimeComp{\iota}{i}{m'}$, so $Y^{(i)}$ occupies that state there, which is $\smash{\hitSeg{i}}$.
  The indicators do not record a hit at any other interior time, so $Y^{(i)}$ avoids the target set there, giving the inclusion $\subseteq$ in~\eqref{eqn:rewrite_of_single_hit_distance:set_equality}.

    Conversely, suppose that the right-hand side of~\eqref{eqn:rewrite_of_single_hit_distance:set_equality} occurs.
    At $\hitTimeComp{\iota}{i}{m'}$, the event $\hitSegWindow{i}{m'}$ places $Y^{(i)}$ at $\hitVertexComp{\iota}{i}{m'}$, so its indicators there record a hit of that state, as do those of $\iota^{(i)}$.
    The segment $Y^{(i)}$ does not occupy a target state at any other interior time, so its indicators at those times vanish; again, like those of $\iota^{(i)}$.
    The indicators of $Y^{(i)}$ therefore agree with $\iota^{(i)}$ at every interior time, which is $\recordEvSeg{i}$, proving the converse and hence~\eqref{eqn:rewrite_of_single_hit_distance:set_equality}.

    Intersecting both sides of~\eqref{eqn:rewrite_of_single_hit_distance:set_equality} with $\avSeg{i}$ and identifying $\avAllSeg{i}$ in~\eqref{eqn:definition_of_avoidance_event_components_for_a_single_component} gives
  \begin{equation}
    \label{eqn:rewrite_of_single_hit_distance:set_equality_intersection}
    \avSeg{i}\cap\recordEvSeg{i}
    =
    \avAllSeg{i}\cap\hitSeg{i}
    .
  \end{equation}
  Thus, in conclusion, the right-hand side of~\eqref{eqn:rewrite_of_single_hit_distance:first_law} equals the left conditional probability in~\eqref{eqn:rewrite_of_single_hit_distance}, as their conditioning events agree after intersecting both sides of~\eqref{eqn:rewrite_of_single_hit_distance:set_equality_intersection} with $\pinWindows{i}{m}$.
  Note, for completeness, that this common event, $\avAllSeg{i}\cap\pinWindows{i}{m}\cap\hitSeg{i}$, has positive probability by~\eqref{eqn:rewrite_of_single_hit_distance:positivity}, proving the lemma's final claim.

  \underline{Step 2.}
  We now study the right object in~\eqref{eqn:decomposition_into_single_hit_contributions:definition_of_single_segment_contribution}: $\kappa_{\hitVertexComp{\iota}{i}{m}}$.
  Its definition, given above~\eqref{eqn:definition_of_comparison_family}, says that it is the conditional law of a stationary window around a hit given its value at $t=0$ equals $\hitVertexComp{\iota}{i}{m}$.
  The random variable $\hat{Y}^{(i,m)}$ is the stationary window (recall~\eqref{eqn:definition_of_trajectory_segment_around_hit} and the definitions of the $Y^{(i)}$ above~\eqref{eqn:definition_of_avoidance_event_for_Y}) and $\hitSegWindow{i}{m}$ is the conditioning (recall~\eqref{eqn:definition_of_avoidance_event_components_for_a_single_component}) because that window is centered at $h^{(i,m')}(\iota)$.
  In short, $\kappa_{\hitVertexComp{\iota}{i}{m}}$ equals the right law in~\eqref{eqn:rewrite_of_single_hit_distance}.
  That completes the proof.
\end{proof}

\subsection{Approximation of the trajectory around hits}\label{sec:approximation_of_the_trajectory_around_hits}

Throughout this subsection we fix, besides $\iota$, a component $i\in[K]$ and one of its recorded hits $m\in\bigl[\nHitsCompFix{\iota}{i}\bigr]$.
We also fix a realization $(\mbf{y}^{(i,m')})_{m'<m}$ of the preceding windows attained with positive probability given $\smash{\avSeg{i}\cap\recordEvSeg{i}}$.

We bound the single-hit distance $\mathrm{TV}^{(i,m)}$ by splitting it into a mixing and an avoidance term.
To state this split, we define an intermediate law that conditions on
\begin{align}
    \nonumber
    \avWindow{i}{m}
    \eqdef
    \,
    &
    \bigl\{
        Y^{(i)}_t\notin \forbiddenSet
        \textnormal{ for }
        t\in \window{\hitTimeComp{\iota}{i}{m}}{\widthFixed}
    \bigr\}
    \\
    \cap
    \,
    &
    \bigl\{
        Y^{(i)}_t\notin \actFixed
        \textnormal{ for }
        t\in \bigl(\window{\hitTimeComp{\iota}{i}{m}}{\widthFixed}\cap \ordCompInt{i}\bigr)\setminus \hitSetComp{\iota}{i}
    \bigr\}
    .
    \label{eqn:definition_of_hitting_and_avoidance_event_around_single_hit}
\end{align}
This event restricts the conditions of $\avAllSeg{i}$ in~\eqref{eqn:definition_of_avoidance_event_components_for_a_single_component} to a single window.

The triangle inequality and~\eqref{eqn:rewrite_of_single_hit_distance} now give
\begin{equation}
    \label{eqn:decomposition_of_per_hit_contributions_into_mixing_and_avoidance_terms}
    \mathrm{TV}^{(i,m)}
    \leq
    \mathrm{TV}^{(i,m)}_1
    +
    \mathrm{TV}^{(i,m)}_2
    \quad
    \textnormal{a.s. on }
    \pinWindows{i}{m}
    ,
\end{equation}
where
\begin{align}
    &
    \mathrm{TV}^{(i,m)}_1
    \eqdef
    \TV[\big]{
        \conditionalLawbig{
            \hat{Y}^{(i,m)}
        }{
            \avAllSeg{i} \cap \pinWindows{i}{m} \cap \hitSeg{i}
        }
        -
        \conditionalLawbig{
            \hat{Y}^{(i,m)}
        }{
            \avWindow{i}{m} \cap \hitSegWindow{i}{m}
        }
    },
    \nonumber
    \\
    &
    \mathrm{TV}^{(i,m)}_2
    \eqdef
    \TV[\big]{
        \conditionalLawbig{
            \hat{Y}^{(i,m)}
        }{
            \avWindow{i}{m}\cap\hitSegWindow{i}{m}
        }
        -
        \conditionalLawbig{
            \hat{Y}^{(i,m)}
        }{
            \hitSegWindow{i}{m}
        }
    }.
    \label{eqn:decomposition_of_per_hit_contributions_into_mixing_and_avoidance_terms:mixing_term}
\end{align}
Here, $\mathrm{TV}^{(i,m)}_1$ isolates the effect of conditioning outside the window, while $\mathrm{TV}^{(i,m)}_2$ isolates the effect of avoidance on the window itself.
These are well-defined as each conditioning event contains $\avAllSeg{i} \cap \pinWindows{i}{m} \cap \hitSeg{i}$, which has positive probability by \Cref{lem:rewrite_of_single_hit_distance}.
We bound $\mathrm{TV}^{(i,m)}_1$ and $\mathrm{TV}^{(i,m)}_2$ in turn.

To control the mixing term, we require that the chain has enough time to mix between hits.
We therefore restrict to hitting indicators whose recorded hits are well-separated,
\begin{equation}
    \label{eqn:definition_of_event_on_which_hitting_times_are_well_separated}
    \sepRecords{i}
    \eqdef
    \{
        \iota':
        \min_{m'\neq m''}
        \bigl|
            \hitTimeComp{\iota'}{i}{m'}
            -
            \hitTimeComp{\iota'}{i}{m''}
        \bigr|
        >
        2\widthFixed + \delta^*
    \}
    .
\end{equation}
Here, the $2\widthFixed$-margin ensures that the windows $(\hat{Y}^{(i,m')})_{m'}$ do not overlap, while the $\delta^*$-buffer ensures mixing between hits.
\Cref{lem:separation_of_hitting_times} bounds the probability that $Y$'s are not separated in this way.
\begin{lemma}
    \label{lem:separation_of_hitting_times}
    If $32\psi_Q(\delta^*)\leq1$ and $20\delta^*\chi_Q\statWeight{\forbiddenSet}\leq1$, then
    \begin{equation}
        \label{eqn:separation_of_hitting_times}
        \condProbbig{
            I_Y\notin\sepRecords{i}
        }{
            \avSeg{i}
        }
        \leq
        (2\widthFixed+\delta^*)|\ordCompInt{i}|\chi_Q\statWeight{\actFixed}\statWeight{\forbiddenSet\cup\actFixed}\bigl(1+\varepsilon_Q(\delta^*,\statWeight{\forbiddenSet})\bigr)
        .
    \end{equation}
\end{lemma}
\begin{proof}
    The event in~\eqref{eqn:separation_of_hitting_times} only holds if $Y^{(i)}$ hits the target set at two interior times within $2\widthFixed+\delta^*$ steps of each other.
    A union bound over all such ordered pairs of times gives
    \begin{equation}
        \label{eqn:separation_of_hitting_times:decomposition}
        \condProbbig{I_Y\notin\sepRecords{i}}{\avSeg{i}}
        \leq
        \quad
        \sum_{\mathclap{\substack{t,s\in\ordCompInt{i}\\ 0<s-t\leq 2\widthFixed+\delta^*}}}
        \quad
        \condProbbig{Y^{(i)}_t\in\actFixed,\ Y^{(i)}_s\in\actFixed}{\avSeg{i}}
        .
    \end{equation}
    Each summand on the right-hand side is exactly the quantity \Cref{lem:bounds_on_moments:second_moment} bounds (summing~\eqref{eqn:bounds_on_moments:rewriting_second_moment} over $x\in\actFixed$) under the hypothesis~\eqref{eqn:smallness_outline}, which is the standing assumption of \Cref{sec:poisson_approximation_of_the_hitting_times}.
    Summing that bound over all times in~\eqref{eqn:separation_of_hitting_times:decomposition}, of which there are at most $(2\widthFixed+\delta^*)|\ordCompInt{i}|$, proves~\eqref{eqn:separation_of_hitting_times}.
\end{proof}

\begin{figure}[tbp]
    \centering
    \includegraphics[width=0.9\linewidth]{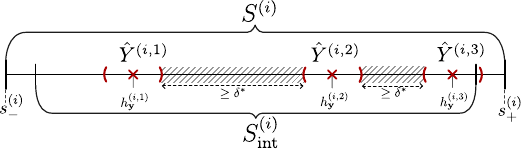}
    \caption{
        Illustration of the windows in component $i$.
        The shaded area indicates the mixing buffer used for $m=2$ in \Cref{prop:approximate_independence_of_windows_around_hits}; its left endpoint is pinned by $\pinWindows{i}{2}$ and its right endpoint by $\hitSegWindow{i}{3}$.
    }
    \label{fig:illustration_of_identifications_for_conditioning_on_hits}
\end{figure}

\Cref{prop:approximate_independence_of_windows_around_hits} bounds $\mathrm{TV}^{(i,m)}_1$ for $\iota\in\sepRecords{i}$.
It is proven in \Cref{sec:proof_of_approximate_independence_of_windows_around_hits} by applying \Cref{lem:mixing_under_avoidance} to the window around the $m$th hit, with the surrounding region as a mixing buffer.
\Cref{fig:illustration_of_identifications_for_conditioning_on_hits} depicts this setup.
\begin{proposition}
    \label{prop:approximate_independence_of_windows_around_hits}
    If $\iota\in\sepRecords{i}$, then
    \begin{equation}
        \mathrm{TV}^{(i,m)}_1
        \leq
        5\psi_Q(\delta^*)
        +
        2\delta^*\chi_Q\statWeight{\forbiddenSet\cup\actFixed}
        .
        \label{eqn:approximate_independence_of_windows_around_hits}
    \end{equation}
\end{proposition}

\Cref{lem:removing_avoidance_event} next bounds $\mathrm{TV}^{(i,m)}_2$.
Recall from \Cref{sec:trajectory_on_components_stationarity} that the influence of the avoidance event on $\traj{W}{\ordComp{i}}$ could not be neglected, as $\ordComp{i}$ may span the whole horizon, over which $\traj{W}{\ordComp{i}}$ is not unlikely to hit the forbidden set.
By contrast, the window $\hat{Y}^{(i,m)}$ spans only $2\widthFixed$ times besides its hit, so it is unlikely to visit the forbidden or target set there, limiting the effect of conditioning on $\avWindow{i}{m}$.
The details are in \Cref{sec:proof_of_removing_avoidance_event}.
\begin{lemma}
    \label{lem:removing_avoidance_event}
    It holds that
    \begin{equation}
        \label{eqn:removing_avoidance_event}
        \mathrm{TV}^{(i,m)}_2
        \leq
        2\widthFixed\chi_Q\statWeight{\forbiddenSet\cup\actFixed}
        .
    \end{equation}
\end{lemma}

\subsection{Proof of \texorpdfstring{\Cref{prop:decoupling_the_hitting_times_from_the_trajectory}}{decoupling the hits from the trajectory}}\label{sec:proof_of_decoupling_the_hitting_times_from_the_trajectory}

\begin{proof}
    Applying \Cref{lem:decomposition_into_single_hit_contributions} at $\iota=I_Y$ gives
    \begin{equation}
        \label{eqn:decoupling_the_hitting_times_from_the_trajectory:lemma_application}
        \TV[\big]{
            \conditionalLawUnderbig{
                {(Y^{(k)}_x)}_{x,k}
            }{
                I_Y
            }{
                \condP{\avAll}
            }
            -
            \otimes_x \kappa_x^{\otimes \nHits{Y}{x}}
        }
        \leq
        \sum_i\mathrm{TV}^{(i)}(I_Y)
        \quad
        \textnormal{a.s. on }
        \avAll
        ,
    \end{equation}
    where $\mathrm{TV}^{(i)}(I_Y)$ denotes the value of $\mathrm{TV}^{(i)}$ at $\iota=I_Y$.
    Here, we used that~\eqref{eqn:decoupling_the_hitting_times_from_the_trajectory:per_realization} identifies the left-hand side of~\eqref{eqn:decoupling_the_hitting_times_from_the_trajectory:lemma_application} with the distance that the lemma bounds.
    The lemma also requires that $\iota$ has positive probability given $\avAll$ (as imposed above~\eqref{eqn:fixed_indicators}), which holds almost surely on $\avAll$ for $\iota = I_Y$ since $I_Y$ takes finitely many values.

    Taking expectations given $\avAll$ of~\eqref{eqn:decoupling_the_hitting_times_from_the_trajectory:lemma_application} thus bounds the left-hand side of~\eqref{eqn:decoupling_the_hitting_times_from_the_trajectory} as
    \begin{align}        
        \mbbE\Bigl[
            \TV[\big]{
                \conditionalLawUnderbig{
                    {(Y^{(k)}_x)}_{x,k}
                }{
                    I_Y
                }{
                    \condP{\avAll}
                }
                -
                \otimes_x \kappa_x^{\otimes \nHits{Y}{x}}
            }
            \mid
            \avAll
        \Bigr]
        &
        \leq
        \sum_i\mbbE[\mathrm{TV}^{(i)}(I_Y)\mid\avAll]
        \nonumber
        \\
        &
        =
        \sum_i\mbbE[\mathrm{TV}^{(i)}(I_Y)\mid\avSeg{i}]
        ,
    \end{align}
    where in the last step we dropped the avoidance events $\avSeg{j}$ for $j\neq i$ from $\avAll=\cap_j\avSeg{j}$ in~\eqref{eqn:definition_of_avoidance_event_for_Y}, since they are independent of $Y^{(i)}$ and $\mathrm{TV}^{(i)}(I_Y)$ depends only on $Y^{(i)}$ (through $I^{(i)}$).
    We separately bound each term on the right-hand side.

    Fix $i\in[K]$.
    We distinguish indicator families whose hits are well-separated from the rest,
    \begin{equation}
        \label{eqn:decoupling_the_hitting_times_from_the_trajectory:split_on_separation}
        \mbbE\bigl[\mathrm{TV}^{(i)}(I_Y)\mid\avSeg{i}\bigr]
        \leq
        \mbbE\bigl[\indicator{I_Y\in\sepRecords{i}}\mathrm{TV}^{(i)}(I_Y)\mid\avSeg{i}\bigr]
        +
        \condProbbig{I_Y\notin\sepRecords{i}}{\avSeg{i}}
        ,
    \end{equation}
    bounding $\mathrm{TV}^{(i)}(I_Y)\leq1$ in the second term.

    For the first term of~\eqref{eqn:decoupling_the_hitting_times_from_the_trajectory:split_on_separation}, we fix $\iota\in\sepRecords{i}$ and bound $\mathrm{TV}^{(i)}$ for this $\iota$.
    \Cref{lem:decomposition_into_single_hit_contributions} bounds $\mathrm{TV}^{(i)}$ by a sum of single-hit contributions, which~\eqref{eqn:decomposition_of_per_hit_contributions_into_mixing_and_avoidance_terms} further decomposes.
    \Cref{prop:approximate_independence_of_windows_around_hits,lem:removing_avoidance_event} bound the two terms in this decomposition.
    Together with~\eqref{eqn:decomposition_of_per_hit_contributions_into_mixing_and_avoidance_terms}, these bounds give, for every $m\in\bigl[\nHitsCompFix{\iota}{i}\bigr]$ and every realization $(\mbf{y}^{(i,m')})_{m'<m}$ of the preceding windows attained with positive probability given $\avSeg{i}\cap\recordEvSeg{i}$,
    \begin{equation}
        \label{eqn:decoupling_the_hitting_times_from_the_trajectory:single_hit_bound}
        \mathrm{TV}^{(i,m)}
        \leq
        5\psi_Q(\delta^*)
        +
        2(\delta^*+\widthFixed)\chi_Q\statWeight{\forbiddenSet\cup\actFixed}
        \quad
        \textnormal{a.s. on }
        \pinWindows{i}{m}
        .
    \end{equation}
    The bound~\eqref{eqn:decoupling_the_hitting_times_from_the_trajectory:single_hit_bound} in fact holds almost surely on $\avSeg{i}\cap\recordEvSeg{i}$, since the pinning events $\pinWindows{i}{m}$ of these realizations partition it up to a null set.
    Taking conditional expectations of~\eqref{eqn:decoupling_the_hitting_times_from_the_trajectory:single_hit_bound} given $\avSeg{i}\cap\recordEvSeg{i}$ and summing over all $\nHitsCompFix{\iota}{i}$ indices $m$ then gives a bound for $\mathrm{TV}^{(i)}$ by \Cref{lem:decomposition_into_single_hit_contributions}:
    \begin{equation}
        \label{eqn:decoupling_the_hitting_times_from_the_trajectory:per_segment_bound}
        \mathrm{TV}^{(i)}
        \leq
        \Bigl(
            5\psi_Q(\delta^*)
            +
            2(\delta^*+\widthFixed)\chi_Q\statWeight{\forbiddenSet\cup\actFixed}
        \Bigr)
        \nHitsCompFix{\iota}{i}
        \quad
        \textnormal{for }
        \iota\in\sepRecords{i}
        .
    \end{equation}

    At $\iota=I_Y$, the bound~\eqref{eqn:decoupling_the_hitting_times_from_the_trajectory:per_segment_bound} holds on $\{I_Y\in\sepRecords{i}\}$, so the first term of~\eqref{eqn:decoupling_the_hitting_times_from_the_trajectory:split_on_separation} is at most
    \begin{equation}
        \label{eqn:decoupling_the_hitting_times_from_the_trajectory:first_term}
        \mbbE\bigl[\indicator{I_Y\in\sepRecords{i}}\mathrm{TV}^{(i)}(I_Y)\mid\avSeg{i}\bigr]
        \leq
        \Bigl(
            5\psi_Q(\delta^*)
            +
            2(\delta^*+\widthFixed)\chi_Q\statWeight{\forbiddenSet\cup\actFixed}
        \Bigr)
        \mbbE\bigl[\nHitsCompFix{I_Y}{i}\mid\avSeg{i}\bigr]
        ,
    \end{equation}
    where we used that $\nHitsCompFix{I_Y}{i}$ is nonnegative and bound the indicator by $1$.
    The remaining expectation of the number of interior hits of the target set by segment $i$ is, by~\eqref{eqn:definition_of_hits_of_iota} at $\iota=I_Y$, exactly the sum of $\mu^{(i)}_{t,x}$ in~\eqref{eqn:definition_of_poisson_process} over all $t,x$.
    \Cref{lem:bounds_on_moments:first_moment} (which applies by the hypothesis~\eqref{eqn:smallness_outline}) bounds this sum, giving
    \begin{equation}
        \label{eqn:decoupling_the_hitting_times_from_the_trajectory:bound_on_expected_number_of_hits}
        \mbbE\bigl[\nHitsCompFix{I_Y}{i}\mid\avSeg{i}\bigr]
        =
        \sum_{t\in\ordCompInt{i}}\sum_{x\in\actFixed} \mu^{(i)}_{t,x}
        \leq
        |\ordCompInt{i}|\statWeight{\actFixed}\bigl(1+\varepsilon_Q(\delta^*,\statWeight{\forbiddenSet})\bigr)
        .
    \end{equation}

    Substituting~\eqref{eqn:decoupling_the_hitting_times_from_the_trajectory:bound_on_expected_number_of_hits} into~\eqref{eqn:decoupling_the_hitting_times_from_the_trajectory:first_term} to bound the first term in~\eqref{eqn:decoupling_the_hitting_times_from_the_trajectory:split_on_separation} and bounding the second term by \Cref{lem:separation_of_hitting_times} (which applies by the hypothesis~\eqref{eqn:smallness_outline}) gives
    \begin{equation}
        \label{eqn:decoupling_the_hitting_times_from_the_trajectory:per_segment_epsilon}
        \mbbE\bigl[\mathrm{TV}^{(i)}(I_Y)\mid\avAll\bigr]
        \leq
        |\ordCompInt{i}|\statWeight{\actFixed}\bigl(1+\varepsilon_Q(\delta^*,\statWeight{\forbiddenSet})\bigr)
        \Bigl(
            5\psi_Q(\delta^*)
            +
            4(\delta^*+\widthFixed)\chi_Q\statWeight{\forbiddenSet\cup\actFixed}
        \Bigr)
        ,
    \end{equation}
    using $2\widthFixed+\delta^*\leq2(\delta^*+\widthFixed)$ to combine the two contributions.
        Summing~\eqref{eqn:decoupling_the_hitting_times_from_the_trajectory:per_segment_epsilon} over $i$, using $\sum_i|\ordCompInt{i}|\leq|\horizon|$ and $1+\varepsilon_Q(\delta^*,\statWeight{\forbiddenSet})\leq2$ (by~\eqref{eqn:smallness_outline} and~\eqref{eqn:relative_visitation_estimate}),
    \begin{equation}
        \label{eqn:decoupling_the_hitting_times_from_the_trajectory:sum_over_segments}
        \sum_i
        \mbbE\bigl[\mathrm{TV}^{(i)}(I_Y)\mid\avAll\bigr]
        \leq
        2|\horizon|\statWeight{\actFixed}
        \Bigl(
            5\psi_Q(\delta^*)
            +
            4(\delta^*+\widthFixed)\chi_Q\statWeight{\forbiddenSet\cup\actFixed}
        \Bigr)
        =
        10\PhiMixHit+8\PhiColHit
        ,
    \end{equation}
    where in the last step we identified $\PhiMixHit$ and $\PhiColHit$ from~\eqref{eqn:marked_segment_approximation:error_split}.
    This proves \Cref{prop:decoupling_the_hitting_times_from_the_trajectory}.
\end{proof}
 
\appendix
\section{Examples}\label{sec:parameter_estimates}

This section bounds the $\psi$-mixing and bridge coefficients in~\eqref{eqn:definition_of_psi_mixing_coefficient} and~\eqref{eqn:definition_of_bridge_coefficient} for several classes of chains.
Throughout, $Q$ is an irreducible transition matrix on $[n]$.

\subsection{Chains with positive transition probabilities}\label{sec:example_comparable_transitions}

This section concerns chains whose $k$-step transition probabilities are within a constant factor of $\Pi^Q$ (hence positive by irreducibility).
Recall here that $\tau_Q$ is the $\psi$-mixing time (defined in \Cref{cor:canonical_buffer_bound}), and that $\Lambda=\max\{1,M+|\horizon|\statWeight{\actFixed}\}$.
\begin{lemma}
    \label{lem:comparable_transitions}
    Suppose that for some $k\in\mbbN_+$ and $\eta\geq 1$,
    \begin{equation}
        \label{eqn:comparable_transitions}
        \eta^{-1}\Pi^Q_y
        \leq
        {(Q^k)}_{x,y}
        \leq
        \eta\Pi^Q_y
        \qquad
        \textnormal{for all }x,y\in[n]
        .
    \end{equation}
    Then $\tau_Q\leq k\bigl(\lceil\eta\ln(8\eta)\rceil+1\bigr)$ and, if $k=1$, $\chi_Q\leq\eta^3$.
\end{lemma}
\begin{proof}
    For the mixing time, we work with the $\ell^p(\Pi^Q)$ distances of~\cite[(4.36)]{levin2017markov}.
    Here, $\psi_Q(t)$ is exactly their $\ell^\infty$-distance $d^{(\infty)}(t)$, and submultiplicativity of this distance~\cite[Lemma~4.18]{levin2017markov} gives
    \begin{equation}
        \label{eqn:comparable_transitions:submultiplicativity}
        \psi_Q\bigl(k(t+1)\bigr)
        \leq
        d^{(1)}(kt)\,\psi_Q(k)
        \qquad
        \textnormal{for }t\geq1
        .
    \end{equation}
    Here, $d^{(1)}(kt)$ is the $\ell^{(1)}$-distance, given by $d^{(1)}(t)=2\max_x\TV{{(Q^t)}_{x,\cdot}-\Pi^Q}$.

    For $d^{(1)}(kt)$, \cite[(4.21)]{levin2017markov} gives $d^{(1)}(kt)\leq2(1-\eta^{-1})^t$ for chains satisfying the lower bound in~\eqref{eqn:comparable_transitions}.
    For $\psi_Q(k)$, subtracting $\Pi^Q_y$ from the two bounds in~\eqref{eqn:comparable_transitions} gives $|{(Q^k)}_{x,y}-\Pi^Q_y|\leq(\eta-1)\Pi^Q_y$ for all $x,y\in[n]$, so $\psi_Q(k)\leq\eta-1\leq \eta$.
    Substituting these bounds into~\eqref{eqn:comparable_transitions:submultiplicativity} gives
    $\psi_Q(k(t+1))\leq2\eta(1-\eta^{-1})^t$, which is at most $1/4$ once
    $-t\ln(1-\eta^{-1})\geq\ln(8\eta)$.
    This holds for $t=\lceil\eta\ln(8\eta)\rceil$ since $-\ln(1-\eta^{-1})\geq\eta^{-1}$, proving $\tau_Q\leq k\bigl(\lceil\eta\ln(8\eta)\rceil+1\bigr)$.

    For the bridge coefficient, suppose $k=1$ and let $x,y,z\in[n]$ with ${(Q^2)}_{x,z}>0$.
    The ratio in the bridge coefficient is then bounded as
    \begin{equation}
        \frac{Q_{x,y}Q_{y,z}}{{(Q^2)}_{x,z}\,\Pi^Q_y}
        =
        \frac{Q_{x,y}Q_{y,z}}{\Pi^Q_y\sum_{w}Q_{x,w}Q_{w,z}}
        \leq
        \frac{\eta^2\Pi^Q_y\Pi^Q_z}{\eta^{-1}\Pi^Q_y\Pi^Q_z}
        =
        \eta^3
        ,
    \end{equation}
    where the numerator uses the upper bound in~\eqref{eqn:comparable_transitions} twice and the denominator the lower bound once for $Q_{w,z}$ (the remaining sum being $1$).
    Maximizing over $x,y,z$ proves the bound for $\chi_Q$.
\end{proof}

For such chains with $k=1$, the reaching time $\tau_\ast=1/(\chi_Q\statWeight{\forbiddenSet\cup\actFixed})$ is at least $\eta^{-3}/\statWeight{\forbiddenSet\cup\actFixed}$, while $\tau_Q$ is bounded in terms of $\eta$ alone.
The separation of timescales~\eqref{eqn:separation_of_timescales} thus admits the sufficient conditions
\begin{equation}
    \Lambda\ln(e\Lambda/\varepsilon)\statWeight{\forbiddenSet\cup\actFixed}
    \leq
    c_{\eta}\varepsilon
    \qquad\text{and}\qquad
    \Lambda\widthFixed\statWeight{\forbiddenSet\cup\actFixed}
    \leq
    c_{\eta}\varepsilon
\end{equation}
for some $\eta$-dependent constant $c_{\eta}$.

\subsection{Random walks on graphs}\label{sec:example_random_walks}

This section concerns random walks on non-complete graphs.
These chains do not satisfy~\eqref{eqn:comparable_transitions} for $k=1$, as it is violated for any non-adjacent $x,y$.
\Cref{lem:common_neighbor_bound} instead controls the bridge coefficient in terms of the number of neighbors two states share.
\begin{lemma}
    \label{lem:common_neighbor_bound}
    Let $Q$ be the simple random walk on a connected graph on $[n]$.
    Write $d_x$ for the degree of $x\in[n]$, $N(x,z)$ for the number of neighbors that $x,z\in[n]$ have in common, and
    \begin{equation}
        \label{eqn:common_neighbor_bound:least_count}
        N_{\min}
        \eqdef
        \min\bigl\{N(x,z):x,z\in[n]\textnormal{ with }N(x,z)\geq1\bigr\}
    \end{equation}
    for the least positive number of common neighbors.
    Then
    \begin{equation}
        \chi_Q
        \leq
        \Bigl(\frac{\max_wd_w}{\min_wd_w}\Bigr)^{\!2}\frac{n}{N_{\min}}
        .
    \end{equation}
\end{lemma}
\begin{proof}
    Fix $x,y,z\in[n]$ with ${(Q^2)}_{x,z}>0$, and consider the corresponding ratio in the bridge coefficient's definition in~\eqref{eqn:definition_of_bridge_coefficient}.
    We first bound its denominator from below.

    The product $Q_{x,u}Q_{u,z}$ equals $1/(d_xd_u)$ for $u$ a common neighbor of $x$ and $z$, and vanishes otherwise.
    Hence ${(Q^2)}_{x,z}$ sums $1/(d_xd_u)$ over the $N(x,z)$ common neighbors.
    Bounding each common neighbor's degree by $\max_wd_w$ then gives
    \begin{equation}
        \label{eqn:common_neighbor_bound:two_step_lower}
        {(Q^2)}_{x,z}
        \geq
        \frac{N(x,z)}{d_x\max_wd_w}
        \geq
        \frac{N_{\min}}{d_x\max_wd_w}
        ,
    \end{equation}
    where in the last step we used that $N(x,z)\geq1$, as ${(Q^2)}_{x,z}>0$, so $N(x,z)\geq N_{\min}$ by~\eqref{eqn:common_neighbor_bound:least_count}.

    The numerator is at most $1/(d_xd_y)$, since $Q_{x,y}\leq1/d_x$ and $Q_{y,z}\leq1/d_y$.
    As $\Pi^Q_y=d_y/\sum_wd_w$ for the simple random walk (see, e.g.,~\cite[Section~1.5]{levin2017markov}),
    \begin{equation}
        \frac{Q_{x,y}Q_{y,z}}{{(Q^2)}_{x,z}\,\Pi^Q_y}
        \leq
        \frac{1}{d_xd_y}\,
        \frac{d_x\max_wd_w}{N_{\min}}\,
        \frac{\sum_wd_w}{d_y}
        \leq
        \Bigl(\frac{\max_wd_w}{\min_wd_w}\Bigr)^{\!2}\frac{n}{N_{\min}}
        ,
    \end{equation}
    where the first inequality uses the numerator bound and~\eqref{eqn:common_neighbor_bound:two_step_lower}, and the second uses $\sum_wd_w\leq n\max_wd_w$ and $d_y\geq\min_wd_w$ twice.
    Maximizing over $x,y,z$ proves the claim.
\end{proof}

\Cref{lem:common_neighbor_bound} covers random graphs whose average degree is $\Omega(\sqrt{n\ln n})$ as $n\rightarrow \infty$.
For these,~\eqref{eqn:comparable_transitions} holds after three steps, so \Cref{lem:comparable_transitions} still bounds $\tau_Q$.
\begin{corollary}
    \label{cor:erdos_renyi_bound}
    Let $Q$ be the simple random walk on an Erd\H{o}s--R\'enyi random graph on $[n]$, in which each pair of states is connected independently with probability $p_n$.
    There is a constant $C>0$ such that, if $np_n^2\geq C\ln n$, then with probability tending to one as $n\to\infty$,
    \begin{equation}
        \label{eqn:erdos_renyi_bound}
        \chi_Q
        \leq
        \frac{C}{p_n^2}
        ,
        \qquad
        \tau_Q
        \leq
        C
        ,
        \qquad
        \textnormal{and}
        \qquad
        \Pi^Q_z
        \leq
        \frac{C}{n}
        \quad\textnormal{for all }z\in[n]
        .
    \end{equation}
\end{corollary}
\begin{proof}
    We establish the three bounds in~\eqref{eqn:erdos_renyi_bound} on the event
    \begin{equation}
        \label{eqn:erdos_renyi_bound:ranges}
        \frac{np_n}{4}
        \leq
        d_x
        \leq
        2np_n
        \quad\textnormal{for all }x\in[n]
        ,
        \qquad
        \frac{np_n^2}{4}
        \leq
        N(x,z)
        \leq
        2np_n^2
        \quad\textnormal{for all }x\neq z
        ,
    \end{equation}
    and conclude by showing that~\eqref{eqn:erdos_renyi_bound:ranges} holds with probability tending to one for $C$ large enough.

    For $\chi_Q$, we check \Cref{lem:common_neighbor_bound}'s hypotheses.
    Every pair of distinct states has a common neighbor, so the graph is connected.
    Moreover $N_{\min}$ is at least a constant multiple of $np_n^2$ by~\eqref{eqn:erdos_renyi_bound:ranges}, the pairs $x=z$ included since $N(x,x)=d_x$ is at least a constant multiple of $np_n\geq np_n^2$.
    As the degrees differ by at most a constant factor, the lemma bounds $\chi_Q$ by a constant multiple of $1/p_n^2$.
    For the stationary distribution, $\Pi^Q_z=d_z/\sum_wd_w$ is at most a constant multiple of $1/n$ for every $z$, as the bounds on the degrees in~\eqref{eqn:erdos_renyi_bound:ranges} bound $d_z$ by $2np_n$ and $\sum_wd_w$ from below by $n^2p_n/4$.

    For $\tau_Q$, we verify~\eqref{eqn:comparable_transitions} at $k=3$ for an $\eta$ independent of $n$ and $p_n$.
    It suffices to show that ${(Q^3)}_{x,z}$ is within a constant factor of $1/n$ for all $x,z$, as $\Pi^Q_z$ is too.

    We first consider two-step transitions.
    The computation giving~\eqref{eqn:common_neighbor_bound:two_step_lower} also gives ${(Q^2)}_{u,z}\leq N(u,z)\allowbreak /(d_u\min_wd_w)$ for all $u,z$ upon bounding the common neighbors' degrees from below instead.
    For $u\neq z$, this bound,~\eqref{eqn:common_neighbor_bound:two_step_lower} and~\eqref{eqn:erdos_renyi_bound:ranges} place ${(Q^2)}_{u,z}$ within a constant factor of $1/n$; for $u=z$ the count is $N(z,z)=d_z$, so ${(Q^2)}_{z,z}$ is at most a constant multiple of $1/(np_n)$.

    Now split ${(Q^3)}_{x,z}=Q_{x,z}{(Q^2)}_{z,z}+\sum_{u\neq z}Q_{x,u}{(Q^2)}_{u,z}$.
    For the lower bound, drop the first term and bound ${(Q^2)}_{u,z}$ from below in the sum, leaving a constant multiple of $(1-Q_{x,z})/n$.
    This is a constant multiple of $1/n$ since $Q_{x,z}\leq1/d_x$ tends to zero.
    For the upper bound, the first term is at most a constant multiple of $1/{(np_n)}^2$, hence of $1/n$ as $np_n^2\geq1$, and the sum at most a constant multiple of $1/n$.
    This is~\eqref{eqn:comparable_transitions} at $k=3$, so \Cref{lem:comparable_transitions} bounds $\tau_Q$ by a constant.

    \emph{Probability bound for~\eqref{eqn:erdos_renyi_bound:ranges}.}
    We first treat the degrees.
    Each is a sum of $n-1$ independent Bernoulli random variables with mean $p_n$.
    The mean degree $(n-1)p_n$ lies in $[np_n/2,np_n]$ for $n\geq2$, so the bounds on the degrees hold as soon as no $d_x$ deviates from its mean by half of it.
    The binomial tail bound of~\cite[Theorem~2.21]{Hofstad:2016:Random}, applied with $t$ half the mean, bounds the probability of such a deviation by a quantity exponentially small in the mean.
    This bound is $o(n^{-2})$ once $C$ is large enough, since $(n-1)p_n\geq np_n^2/2\geq(C/2)\ln n$.
    A union bound over the $n$ degrees then shows that the bounds on the degrees hold with probability tending to one.

    The same argument bounds the common-neighbor counts.
    For $x\neq z$, the count $N(x,z)$ is a sum of $n-2$ independent Bernoullis, each with mean $p_n^2$, a state $y$ being a common neighbor of $x$ and $z$ if both edges $\{x,y\}$ and $\{y,z\}$ are present.
    Its mean $(n-2)p_n^2$ lies in $[np_n^2/2,np_n^2]$ for $n\geq4$, and is again at least $(C/2)\ln n$, so the tail bound is again $o(n^{-2})$.
    The union bound now runs over the fewer than $n^2$ pairs of distinct states, so the bounds on the counts hold with probability tending to one as well.
\end{proof}

The bounds on $\chi_Q$ and $\Pi^Q$ in~\eqref{eqn:erdos_renyi_bound} place the reaching time $\tau_\ast$ above a constant multiple of $np_n^2/|\forbiddenSet\cup\actFixed|$, while $\tau_Q$ is bounded by an absolute constant.
The separation of timescales~\eqref{eqn:separation_of_timescales} thus admits the sufficient conditions
\begin{equation}
    \Lambda\ln(e\Lambda/\varepsilon)\frac{|\forbiddenSet\cup\actFixed|}{np_n^2}
    \leq
    c_0\varepsilon
    \qquad\text{and}\qquad
    \Lambda\widthFixed\frac{|\forbiddenSet\cup\actFixed|}{np_n^2}
    \leq
    c_0\varepsilon
\end{equation}
for an absolute constant $c_0$.

\subsection{Chains with block structure}\label{sec:example_block_structure}

This section concerns chains whose transitions depend on the state only through its membership of a partition of the state space.
These model communities among states~\cite{Sanders:2020,Zhang.ea:2020:Spectral}.
\begin{lemma}
    \label{lem:block_structure}
    Let $K\in\mbbN$ divide $n$, let $\sigma:[n]\rightarrow[K]$ assign each state to one of $K$ equally-sized blocks, let $q$ be an irreducible $K\times K$ transition matrix whose stationary distribution is uniform, and
    \begin{equation}
        \label{eqn:block_structure:chain}
        Q_{x,y}
        \eqdef
        \frac{K}{n}q_{\sigma(x),\sigma(y)}
        \qquad
        \textnormal{for }x,y\in[n]
        .
    \end{equation}
    Then $\chi_Q\leq K$ and $\tau_Q=\tau_q$.
\end{lemma}
\begin{proof}
    We will use that the chain's stationary distribution is uniform (uniquely, as $q$ and hence $Q$ is irreducible).
    Indeed, $\sum_xQ_{x,y} = \sum_i q_{i,\sigma(y)} = 1$ since there are $n/K$ states in each block and $q$'s stationary distribution is uniform.

    For $\chi_Q$, fix $x,z\in[n]$.
    The product $Q_{x,y}Q_{y,z}$ depends on $y$ only through $\sigma(y)$, so it attains its maximum over $y$ at every state of some block.
    This gives ${(Q^2)}_{x,z}=\sum_yQ_{x,y}Q_{y,z}\geq\tfrac{n}{K}\max_yQ_{x,y}Q_{y,z}$, as each block holds $n/K$ states.
    The factor $n$ cancels against the one coming from $\Pi^Q_y=1/n$, so the bridge coefficient is at most $K$.

    For $\tau_Q$, we show that $\psi_Q(t)=\psi_q(t)$.
    Indeed, the $t$-step transition matrix is exactly $(Q^t)_{x,y}=(K/n)\allowbreak (q^t)_{\sigma(x),\sigma(y)}$ for $t\geq 1$, which together with $\Pi^Q_y=1/n$ gives $\psi_Q(t)=\max_{i,j}|K(q^t)_{i,j}-1|$.
    Since $q$'s stationary distribution is uniform, this is exactly $\psi_q(t)$.
    Hence, also $\tau_Q=\tau_q$.
\end{proof}

\begin{remark}
    \label{rem:block_structure_mixing}
    \Cref{lem:block_structure} bounds the bridge coefficient irrespective of how quickly the chain mixes.
    This shows that the bridge coefficient alone does not suffice to establish \Cref{thm:segment_approximation}.
    For example, for $K=2$, $\lambda\in(0,1)$, and $q$ the chain that changes state with probability $(1-\lambda)/2$, one can show that $\psi_q(t)=\lambda^t$ and hence $\tau_Q=\lceil\ln4/\ln(1/\lambda)\rceil$.
    This grows as $\lambda\rightarrow 1$, where $q$ becomes nearly reducible, while $\chi_Q\leq2$ throughout.
\end{remark}

\section{Proof of \texorpdfstring{\Cref{cor:canonical_buffer_bound}}{canonical buffer bound}}\label{sec:proof_of_canonical_buffer_bound}

\begin{proof}
    Write $C\eqdef106$ for the constant in~\eqref{eqn:segment_approximation}, and take $\delta^*=\lceil\log_4(2C\Lambda/\varepsilon)\rceil\tau_Q$.
    Here, $\delta^*$ is a positive integer, as \Cref{thm:segment_approximation} requires, since $\tau_Q$ (defined in the statement) is a positive integer and $\lceil\log_4(2C\Lambda/\varepsilon)\rceil\geq1$ as $2C\Lambda/\varepsilon>1$ by $C\geq1$, $\Lambda\geq1$ and $\varepsilon<1$.
    We bound $\Phi_1$ and $\Phi_2$ in~\eqref{eqn:segment_approximation:error_terms} in turn.

    For $\Phi_1$, we use that $\psi_Q$ decays exponentially for $t$ above $\tau_Q$~\cite[Theorem~5]{blum1963strong}.
    Specifically,~\cite[Proposition~4.4]{vanwerde2023matrix} gives the form that we use here: $\psi_Q(\delta^*) \leq 4^{-\lfloor \delta^*/\tau_Q\rfloor}$ for $\delta^* \geq \tau_Q$.
    Indeed, $\psi_Q(t)$ equals the $\psi$-dependence coefficient of~\cite[(2.4)]{vanwerde2023matrix} between $W_0$ and $W_t$ by~\cite[(A.2)]{vanwerde2023matrix} (as $W_0$ and $W_t$ take finitely many values), so $\tau_Q$ is the mixing time of~\cite[(2.5)]{vanwerde2023matrix}.
  The definition of $\Lambda$ together with the fact that $4^{-\lfloor\delta^*/\tau_Q\rfloor}\leq\varepsilon/(2C\Lambda)$ by our choice of $\delta^*$, implies that $\Phi_1 \leq \varepsilon/(2C)$.

    For $\Phi_2$, recall~\eqref{eqn:tau_ast}, and note then that $\Phi_2$ is at most $\Lambda(\delta^*+\widthFixed)/\tau_\ast$.
    Then set $c=\bigl(2C(2+\log_4(2C))\bigr)^{\smash{-1}}$ and assume~\eqref{eqn:separation_of_timescales} for this $c$.
    This bounds the two terms of $\Lambda(\delta^*+\widthFixed)/\tau_\ast$ for our choice of $\delta^*$ by
    \begin{equation}
        \label{eqn:canonical_buffer_bound:bounds}
        \Lambda\delta^*/\tau_\ast\leq(1+\log_4(2C))c\varepsilon
        \quad
        \textnormal{and}
        \quad
        \Lambda\widthFixed/\tau_\ast\leq c\varepsilon
        .
    \end{equation}
    Here, we also used that $\delta^*\leq\bigl(1+\log_4(2C)+\log_4(\Lambda/\varepsilon)\bigr)\tau_Q\leq(1+\log_4(2C))\ln(e\Lambda/\varepsilon)\,\tau_Q$, the second step since $\log_4(\Lambda/\varepsilon)\leq\ln(\Lambda/\varepsilon)\leq(1+\log_4(2C))\ln(\Lambda/\varepsilon)$, using $\Lambda/\varepsilon\geq1$ and $C\geq1$.
    Adding the bounds in~\eqref{eqn:canonical_buffer_bound:bounds} gives $\Phi_2\leq(2+\log_4(2C))c\varepsilon=\varepsilon/(2C)$.
    Combined with the bound for $\Phi_1$, the right-hand side of~\eqref{eqn:segment_approximation} is $C(\Phi_1+\Phi_2)\leq\varepsilon$, proving~\eqref{eqn:canonical_buffer_bound:bound}.
\end{proof}
 \section{Proofs for \texorpdfstring{\Cref{sec:technical_estimates}}{visitation and mixing estimates}}

This section contains the deferred proofs for \Cref{sec:technical_estimates}.

\subsection{Proof of \texorpdfstring{\Cref{lem:bound_on_visitation_probability}}{bound on visitation probabilities}}\label{sec:proof_of_bound_on_visitation_probability}

We use the following bound for the bridge coefficient $\chi_Q$.
Recall that $Q$ is irreducible.
\begin{lemma}
	\label{lem:chi_at_least_one}
	It holds that $\chi_Q\geq1$.
\end{lemma}
\begin{proof}
	The ratio defining $\chi_Q$ in~\eqref{eqn:definition_of_bridge_coefficient} averages to $1$ under $\Pi^Q$, since $\Pi^Q_y>0$ for all $y$ by irreducibility, so for $x,z$ such that ${(Q^2)}_{x,z}>0$,
	\begin{equation}
		\sum_y \Pi^Q_y\,\frac{Q_{x,y}Q_{y,z}}{{(Q^2)}_{x,z}\,\Pi^Q_y}
		=
		\frac{\sum_y Q_{x,y}Q_{y,z}}{{(Q^2)}_{x,z}}
		=
		1
		.
	\end{equation}
	Hence, at least one of these ratios is at least $1$.
	Maximizing over $x,y,z$ proves the claim.
\end{proof}

\begin{proof}[Proof of \Cref{lem:bound_on_visitation_probability}]
	Recall that $\chi_Q$ is defined in \eqref{eqn:definition_of_bridge_coefficient}, and let $\Pi^Q$ denote $Q$'s stationary distribution so that $\Pi^Q_z>0$ for all $z$ since $Q$ is irreducible.
	It suffices to show for $t\in \msf{S}$ and $y\in \msf{V}$ that
	\begin{equation}
		\label{eqn:bound_on_visitation_probability:sufficient_condition}
		\mbbP\bigl[\msf{W}_t = y \mid \mcE\bigr]\leq \chi_Q\Pi^Q_y
		.
	\end{equation}
	This would yield~\eqref{eqn:bound_on_visitation_probability} by a union bound after summing~\eqref{eqn:bound_on_visitation_probability:sufficient_condition} over $t\in\msf{S}$ and $y\in\msf{V}$, since $\sum_{y\in\msf{V}}\Pi^Q_y=\statWeight{\msf{V}}$.
	
	Fix $t\in \msf{S}$ and $y\in \msf{V}$, and let $I_t \eqdef \msf{T}\setminus \{t\}$.
	Then $\msf{S}^{\mathrm{c}}\subset I_t$, so $\mcE$ is $\traj{\msf{W}}{I_t}$-measurable (as it is $\traj{\msf{W}}{\msf{S}^c}$-measurable).
	We can therefore write $\mcE$ as a union over atoms of $\traj{\msf{W}}{I_t}$.
	Specifically, let
	\begin{equation}
		\mcX
		\eqdef
		\bigl\{
		\mathbf{x} = (x_s)_{s\in I_t}
		:
		\{\traj{\msf{W}}{I_t}=\mbf{x}\}\subset \mcE \textnormal{ and } \mbbP\bigl[\traj{\msf{W}}{I_t}=\mbf{x}\bigr]>0
		\bigr\}
		.
	\end{equation}
	Then
	\begin{equation}
		\label{eqn:bound_on_visitation_probability:decomposition_of_conditional_probability}
		\mbbP\bigl[\msf{W}_t = y \mid \mcE\bigr]
		=
		{\mbbP[\,\mcE\,]}^{-1}
		\sum_{\mbf{x}\in\mcX}
		\mbbP\bigl[\traj{\msf{W}}{I_t}=\mbf{x}\bigr]
		\mbbP\bigl[\msf{W}_t = y\mid \traj{\msf{W}}{I_t}=\mbf{x}\bigr]
		.
	\end{equation}
	We bound $\mbbP\bigl[\msf{W}_t = y\mid \traj{\msf{W}}{I_t}=\mbf{x}\bigr]$ for a fixed $\mbf{x}\in\mcX$.

	Here, conditioning $\msf{W}_t$ on $\traj{\msf{W}}{I_t}$ is the same as conditioning on $\msf{W}$ at times adjacent to $t$ in $\msf{T}$, because a \gls{MC} is a Markov random field~\cite[Proposition~2.1]{chandgotia2014one}.
	Extending $\msf{W}$ by one step to the left and right of $\msf{T}$ by stationarity, which leaves the law of $\traj{\msf{W}}{\msf{T}}$ unchanged (recall $\msf{W}$'s properties in \Cref{sec:technical_estimates}), we may also condition on the trivial event that $\msf{W}_{t\pm1}\in[n]$ when $t\pm1\notin\msf{T}$.
	This amounts to conditioning on $\msf{W}_{t\pm 1}\in A_{\pm}$ for $A_{\pm}\eqdef \{x_{t\pm 1}\}$ if $t\pm 1\in \msf{T}$ and $A_{\pm}\eqdef [n]$ otherwise, giving
	\begin{align}
		\nonumber
		\mbbP\bigl[\msf{W}_t = y\mid \traj{\msf{W}}{I_t}=\mbf{x}\bigr]
		&
		=
		\mbbP\bigl[\msf{W}_t = y\mid \msf{W}_{t-1}\in A_-, \msf{W}_{t+1}\in A_+\bigr]
		\\
		&
		=
		\frac{\sum_{x\in A_-}\sum_{z\in A_+}\Pi^Q_xQ_{x,y}Q_{y,z}}{\sum_{x\in A_-}\sum_{z\in A_+}\Pi^Q_x(Q^2)_{x,z}}
		.
		\label{eqn:bound_on_visitation_probability:conditioning_on_adjacent_times}
	\end{align}
	The numerator in~\eqref{eqn:bound_on_visitation_probability:conditioning_on_adjacent_times} is the probability that $\msf{W}$ equals $y$ at time $t$ and lies in $A_\pm$ at time $t\pm1$ (by stationarity and the Markov property), while the denominator is the same probability without the constraint at time $t$.
	The latter probability is positive as $\mbf{x}\in\mcX$.
	Their ratio is thus exactly the claimed conditional probability.

	The summand in the numerator of~\eqref{eqn:bound_on_visitation_probability:conditioning_on_adjacent_times} is bounded as
	\begin{equation}
		\label{eqn:bound_on_visitation_probability:pointwise_chi_bound}
		\Pi^Q_xQ_{x,y}Q_{y,z}
		\leq
		\chi_Q\Pi^Q_x\Pi^Q_y{(Q^2)}_{x,z}
		\qquad
		\textnormal{for all }x,z\in[n]
		,
	\end{equation}
	which holds by the definition~\eqref{eqn:definition_of_bridge_coefficient} of $\chi_Q$ upon multiplying by $\Pi^Q_x$ when ${(Q^2)}_{x,z}>0$, and immediately otherwise, as then both sides vanish by $Q_{x,y}Q_{y,z}\leq{(Q^2)}_{x,z}=0$.
	Substituting~\eqref{eqn:bound_on_visitation_probability:pointwise_chi_bound} into~\eqref{eqn:bound_on_visitation_probability:conditioning_on_adjacent_times} bounds the numerator by $\chi_Q\Pi^Q_y$ times the denominator, which subsequently cancels (being positive).
	Thus,~\eqref{eqn:bound_on_visitation_probability:conditioning_on_adjacent_times}'s last line is at most $\chi_Q\Pi^Q_y$.
	Substituting this into~\eqref{eqn:bound_on_visitation_probability:decomposition_of_conditional_probability} and using that $\sum_{\mbf{x}\in \mcX}\mbbP[\traj{\msf{W}}{I_t}=\mbf{x}] = \mbbP[\mcE]$ proves~\eqref{eqn:bound_on_visitation_probability:sufficient_condition} and thus \Cref{lem:bound_on_visitation_probability}.
\end{proof}

\subsection{Proof of \texorpdfstring{\Cref{cor:bound_on_visitation_probability_while_avoiding}}{bound on visitation probability under avoidance}}\label{sec:proof_of_bound_on_visitation_probability_while_avoiding}

\begin{proof}
	We cannot apply \Cref{lem:bound_on_visitation_probability} directly because $\mcA$ need not be $\traj{\msf{W}}{\msf{S}^{\mathrm{c}}}$-measurable.
	We therefore first remove all times in $\msf{S}$ from $\mcA$.
	Specifically, define
	\begin{equation}
		\label{eqn:bound_on_visitation_probability_while_avoiding:definition_of_reduced_avoidance_event}
		\mcAred
		\eqdef
		\{\msf{W}_t\notin \msf{V}'\textnormal{ for }t\in \msf{S}'\setminus \msf{S}\}
		.
	\end{equation}
	We may now apply \Cref{lem:bound_on_visitation_probability} with $\mcE\equiv \mcAred\cap\mcE$.
	Indeed, $\mcAred\cap\mcE$ is $\traj{\msf{W}}{\msf{S}^{\mathrm{c}}}$-measurable since $\msf{S}'\setminus \msf{S}\subset \msf{S}^{\mathrm{c}}$, and has positive probability since it is implied by $\mcA\cap\mcE$, which has positive probability by assumption.
	Thus,
	\begin{equation}
		\label{eqn:bound_on_visitation_probability_while_avoiding:application_of_base_lemma}
		\condProb{\exists t\in \msf{S} : \msf{W}_t \in \msf{V}}{\mcAred\cap\mcE}
		\leq
		|\msf{S}|\chi_Q\statWeight{\msf{V}}
		.
	\end{equation}
	By the triangle inequality it remains to show that
	\begin{equation}
		\label{eqn:bound_on_visitation_probability_while_avoiding:sufficient_condition}
		\bigl|
		\condProb{\exists t\in \msf{S} : \msf{W}_t \in \msf{V}}{\mcA\cap\mcE}
		-
		\condProb{\exists t\in \msf{S} : \msf{W}_t \in \msf{V}}{\mcAred\cap\mcE}
		\bigr|
		\leq
		|\msf{S}\cap\msf{S}'|\chi_Q\statWeight{\msf{V}'}
		.
	\end{equation}
	\Cref{lem:TV_distance_under_different_conditionings} bounds the left-hand side of~\eqref{eqn:bound_on_visitation_probability_while_avoiding:sufficient_condition} by $\condProb{\mcA^{\mathrm{c}}}{\mcAred\cap\mcE}$ (since $\mcE^{\mathrm{c}}$ has zero conditional probability).
	On $\mcAred$, $\msf{W}$ already avoids $\msf{V}'$ for times in $\msf{S}'\setminus \msf{S}$, so $\mcA$ only fails when the chain hits $\msf{V}'$ at times in $\msf{S}\cap\msf{S}'$,
	\begin{equation}
		\label{eqn:bound_on_visitation_probability_while_avoiding:simplified_event}
		\condProb{\mcA^{\mathrm{c}}}{\mcAred\cap\mcE}
		=
		\condProb{\exists t\in \msf{S}\cap\msf{S}':\msf{W}_t\in \msf{V}'}{\mcAred\cap\mcE}
		.
	\end{equation}
	Application of \Cref{lem:bound_on_visitation_probability} with $\msf{S}\equiv \msf{S}\cap\msf{S}'$, $\msf{V}\equiv \msf{V}'$, and $\mcE\equiv \mcAred\cap\mcE$ bounds \eqref{eqn:bound_on_visitation_probability_while_avoiding:simplified_event} by $|\msf{S}\cap\msf{S}'|\chi_Q\statWeight{\msf{V}'}$ (the event being $\traj{\msf{W}}{(\msf{S}\cap\msf{S}')^{\mathrm{c}}}$-measurable as $\msf{S}'\setminus \msf{S}\subset\msf{S}^{\mathrm{c}}$),
	proving~\eqref{eqn:bound_on_visitation_probability_while_avoiding:sufficient_condition}.
\end{proof}

\subsection{\texorpdfstring{Setup for \Cref{lem:mixing_under_avoidance,lem:relative_visitation_estimate}: $\psi$-mixing bounds}{Psi-mixing bounds}}\label{sec:psi_mixing_bound}

The proofs of \Cref{lem:mixing_under_avoidance,lem:relative_visitation_estimate} below use \Cref{lem:psi_mixing_bound}.
It bounds the relative shift in probability of an event under conditioning in terms of the $\psi$-mixing coefficient in~\eqref{eqn:definition_of_psi_mixing_coefficient}.
\begin{lemma}
	\label{lem:psi_mixing_bound}
	For random variables $X$ and $Y$, let
	\begin{equation}
		\label{eqn:psi_mixing_bound:psi_function_for_random_variables}
		\bar{\psi}(X, Y)
		\eqdef
		\sup_{\mcA\in \sigma(X):\mbbP[\mcA]>0}
		\sup_{\mcB\in \sigma(Y):\mbbP[\mcB]>0}
		\frac{|\mbbP[\mcB\mid \mcA]-\mbbP[\mcB]|}{\mbbP[\mcB]}
		.
	\end{equation}
	Let $[m_-:m_+]\subset \msf{T}$ and $\msf{A}\subset \msf{T}$, with $\msf{T}\subset\mbbZ$ a finite interval, be separated by at least $\tau\geq 1$ steps, meaning $\msf{A}\cap(m_--\tau:m_++\tau)=\emptyset$.
	If $\psi_Q(\tau)\leq 1/3$ then
	\begin{equation}
		\label{eqn:psi_mixing_bound}
		\bar{\psi}\bigl(\traj{\msf{W}}{[m_-:m_+]}, \traj{\msf{W}}{\msf{A}}\bigr)
		=
		\bar{\psi}\bigl(\traj{\msf{W}}{\msf{A}}, \traj{\msf{W}}{[m_-:m_+]}\bigr)
		\leq
		5\psi_Q(\tau)
		.
	\end{equation}
\end{lemma}

We also require the following elementary inequality.
It bounds relative deviations between two quantities by comparing each to a common reference value.
\begin{lemma}
	\label{lem:relative_distance_bound}
	Let $p,q,r\in\mbbR$ with $r>0$.
	If $|p/r-1|\vee|q/r-1|\leq u$ for some $u\leq 1/3$, then
	\begin{equation}
		\Bigl|\frac{p}{q}-1\Bigr|
		\leq
		3u
		.
	\end{equation}
\end{lemma}
\begin{proof}
	Note that $|q/r-1|\leq u<1$ implies that $q>0$.
	Hence, since $q,r>0$,
	\begin{equation}
		\label{eqn:relative_distance_bound:first_identity}
		\Bigl|\frac{p}{q}-1\Bigr|
		=
		\Bigl|\frac{p/r}{q/r}-1\Bigr|
		=
		\Bigl|\frac{(p/r-1)-(q/r-1)}{q/r}\Bigr|
		.
	\end{equation}
	The claim follows on bounding the numerator of~\eqref{eqn:relative_distance_bound:first_identity} by $2u$ using the triangle inequality, and its denominator by $|q/r|\geq 1-|q/r-1|\geq 1-u\geq 2/3$.
\end{proof}

\begin{proof}[Proof of \Cref{lem:psi_mixing_bound}]
	The equality in~\eqref{eqn:psi_mixing_bound} holds because $\bar{\psi}$ is symmetric in its arguments, since for $\mcA$, $\mcB$ with $\mbbP[\mcA]>0$ and $\mbbP[\mcB]>0$,
	\begin{equation}
		\label{eqn:psi_mixing_bound:symmetry}
		\frac{|\mbbP[\mcB\mid \mcA] - \mbbP[\mcB]|}{\mbbP[\mcB]}
		=
		\frac{|\mbbP[\mcA \cap \mcB] - \mbbP[\mcA]\mbbP[\mcB]|}{\mbbP[\mcA]\mbbP[\mcB]}
		=
		\frac{|\mbbP[\mcA\mid \mcB] - \mbbP[\mcA]|}{\mbbP[\mcA]}
		.
	\end{equation}
	It thus remains to prove the inequality.

	Write $\msf{A}_-\eqdef \msf{A}\cap(-\infty:m_-)$ and $\msf{A}_+\eqdef \msf{A}\cap(m_+:\infty)$ for the parts of $\msf{A}$ before and after $[m_-:m_+]$, which partition $\msf{A}$ because $\msf{A}$ is disjoint from $(m_--\tau:m_++\tau)$.

	We will use the following one-sided estimate, proved at the end: for $\msf{L},\msf{R}\subset\msf{T}$ separated by at least $\tau$, meaning $\max\msf{L}\leq \min\msf{R}-\tau$,
	\begin{equation}
		\label{eqn:psi_mixing_bound:one_sided}
		\bar{\psi}(\traj{\msf{W}}{\msf{L}}, \traj{\msf{W}}{\msf{R}})
		=
		\bar{\psi}(\traj{\msf{W}}{\msf{R}}, \traj{\msf{W}}{\msf{L}})
		\leq
		\psi_Q(\tau)
		.
	\end{equation}

	The claim is immediate if $\msf{A}$ is empty.
	Moreover, if $\msf{A}_+$ is empty then $\bar{\psi}(\traj{\msf{W}}{\msf{A}}, \traj{\msf{W}}{[m_-:m_+]})\leq \psi_Q(\tau)\leq 5\psi_Q(\tau)$ by~\eqref{eqn:psi_mixing_bound:one_sided} with $\msf{L}\equiv\msf{A}_-$ and $\msf{R}\equiv[m_-:m_+]$, valid since $m_--\max\msf{A}_-\geq \tau$.
	The case that $\msf{A}_-$ is empty is symmetric by the equality in~\eqref{eqn:psi_mixing_bound:one_sided}.
	Assume therefore that $\msf{A}_-$ and $\msf{A}_+$ are both nonempty, and set $t_L\eqdef \max\msf{A}_-$, so that $m_--t_L\geq \tau$.

	Write $\mcX$ for the support of $\bigl(\traj{\msf{W}}{\msf{A}_-},\traj{\msf{W}}{\msf{A}_+}\bigr)$ and $\mcY$ for the support of $\traj{\msf{W}}{[m_-:m_+]}$, both finite sets.
	Then~\cite[(A.2)]{vanwerde2023matrix} reduces the suprema in~\eqref{eqn:psi_mixing_bound:psi_function_for_random_variables} to maxima over $\mcX$ and $\mcY$,
	\begin{equation}
		\label{eqn:psi_mixing_bound:bound_on_singletons}
		\bar{\psi}(\traj{\msf{W}}{\msf{A}},\traj{\msf{W}}{[m_-:m_+]})
		\leq
		\max_{(\mathbf{x},\mathbf{z})\in \mcX}
		\max_{\mathbf{y}\in\mcY}
		\Bigl|
			\frac{
				\mbbP[\traj{\msf{W}}{[m_-:m_+]}=\mathbf{y}\mid \traj{\msf{W}}{\msf{A}_-} = \mathbf{x}, \traj{\msf{W}}{\msf{A}_+}=\mathbf{z}]
			}{
				\mbbP[\traj{\msf{W}}{[m_-:m_+]}=\mathbf{y}]
			}
			-1
		\Bigr|
		.
	\end{equation}
	As $[m_-:m_+]$ lies between $\msf{A}_-$ and $\msf{A}_+$, the Markov property reduces~\eqref{eqn:psi_mixing_bound:bound_on_singletons}'s conditioning to
	\begin{align}
		 &
		\frac{
			\mbbP[\traj{\msf{W}}{[m_-:m_+]}=\mathbf{y}\mid \traj{\msf{W}}{\msf{A}_-} = \mathbf{x}, \traj{\msf{W}}{\msf{A}_+}=\mathbf{z}]
		}{
			\mbbP[\traj{\msf{W}}{[m_-:m_+]}=\mathbf{y}]
		}
		\nonumber
		\\
		 &
		\qquad
		=
		\frac{
			\mbbP[\traj{\msf{W}}{[m_-:m_+]}=\mathbf{y}\mid \msf{W}_{t_L} = x_{t_L}]
		}{
			\mbbP[\traj{\msf{W}}{[m_-:m_+]}=\mathbf{y}]
		}
		\frac{
			\mbbP[\traj{\msf{W}}{\msf{A}_+}=\mathbf{z}\mid \msf{W}_{m_+} = y_{m_+}]
		}{
			\mbbP[\traj{\msf{W}}{\msf{A}_+}=\mathbf{z} \mid \msf{W}_{t_L} = x_{t_L}]
		}
		.
		\label{eqn:psi_mixing_bound:factorization_of_the_ratio}
	\end{align}
	Its two factors deviate from $1$ by
	\begin{align}
		 &
		\Delta(\mathbf{x},\mathbf{y})
		\eqdef
		\Bigl|
			\frac{
				\mbbP[\traj{\msf{W}}{[m_-:m_+]}=\mathbf{y}\mid \msf{W}_{t_L} = x_{t_L}]
			}{
				\mbbP[\traj{\msf{W}}{[m_-:m_+]}=\mathbf{y}]
			}
			-
			1
		\Bigr|
		\label{eqn:psi_mixing_bound:definition_of_Delta}
		\\
		 &
		R(\mathbf{x},\mathbf{y},\mathbf{z})
		\eqdef
		\biggl|
		\frac{
			\mbbP[\traj{\msf{W}}{\msf{A}_+}=\mathbf{z}\mid \msf{W}_{m_+} = y_{m_+}]
		}{
			\mbbP[\traj{\msf{W}}{\msf{A}_+}=\mathbf{z} \mid \msf{W}_{t_L} = x_{t_L}]
		}
		-
		1
		\biggr|
		.
		\label{eqn:psi_mixing_bound:definition_of_R}
	\end{align}
	We bound $R(\mathbf{x},\mathbf{y},\mathbf{z})$ and $\Delta(\mathbf{x},\mathbf{y})$ in turn.

	For $R(\mathbf{x},\mathbf{y},\mathbf{z})$, we use \Cref{lem:relative_distance_bound} with $p$ and $q$ the numerator and denominator of the ratio in~\eqref{eqn:psi_mixing_bound:definition_of_R}, and $r\equiv\mbbP[\traj{\msf{W}}{\msf{A}_+}=\mathbf{z}]$.
	Then $r>0$ because $(\mathbf{x},\mathbf{z})$ lies in the support $\mcX$.
	Moreover, $|p/r-1|$ and $|q/r-1|$ are at most $\psi_Q(\tau)$ by~\eqref{eqn:psi_mixing_bound:one_sided}, applied with $\msf{R}\equiv\msf{A}_+$ and, respectively, $\msf{L}\equiv\{m_+\}$ and $\msf{L}\equiv\{t_L\}$.
	Its separation hypothesis holds because $\msf{A}_+$ is at least $\tau$ away from $m_+$ by assumption, hence also from $t_L$.
	Since $\psi_Q(\tau)\leq 1/3$ by assumption, the lemma thus gives $R(\mathbf{x},\mathbf{y},\mathbf{z})\leq3\psi_Q(\tau)$.

	For $\Delta(\mathbf{x},\mathbf{y})$, \eqref{eqn:psi_mixing_bound:one_sided} with $\msf{L} \equiv \{t_L\}$ and $\msf{R}\equiv[m_-:m_+]$, which have separation $m_--t_L\geq\tau$, gives $\Delta(\mathbf{x},\mathbf{y})\leq \psi_Q(\tau)$.
	The right-hand side of~\eqref{eqn:psi_mixing_bound:factorization_of_the_ratio} is therefore a product of a factor within $\psi_Q(\tau)$ of $1$ and a factor within $3\psi_Q(\tau)$ of $1$, so maximizing over $(\mathbf{x},\mathbf{z})\in\mcX$ and $\mathbf{y}\in\mcY$ bounds~\eqref{eqn:psi_mixing_bound:bound_on_singletons} by
	\begin{align}
		\bar{\psi}(\traj{\msf{W}}{\msf{A}},\traj{\msf{W}}{[m_-:m_+]})
		 &
		\leq
		\bigl(1+\psi_Q(\tau)\bigr)
		\bigl(1+3\psi_Q(\tau)\bigr)
		-
		1
		\nonumber
		\\
		 &
		=
		4\psi_Q(\tau)
		+
		3\psi_Q(\tau)^2
		\leq
		5\psi_Q(\tau)
		,
	\end{align}
	the last step since $3\psi_Q(\tau)\leq 1$.
	This proves~\eqref{eqn:psi_mixing_bound}.

	\emph{Proof of~\eqref{eqn:psi_mixing_bound:one_sided}.}
	The equality is immediate by symmetry of $\bar{\psi}$ (recall~\eqref{eqn:psi_mixing_bound:symmetry}).
	For the inequality, fix $\mcA\in \sigma(\traj{\msf{W}}{\msf{L}})$ and $\mcB\in \sigma(\traj{\msf{W}}{\msf{R}})$ with $\mbbP[\mcA]>0$ and $\mbbP[\mcB]>0$.
	Set $t_L\eqdef \max\msf{L}$ and $t_R\eqdef \min\msf{R}$, the endpoints of $\msf{L}$ and $\msf{R}$ closest to each other, so that $t_R-t_L\geq\tau$.
	Since $\mcA$ and $\mcB$ are measurable with respect to the chain at times up to $t_L$ and from $t_R$ onwards, respectively, the Markov property at time $t_R$ and stationarity give
	\begin{equation}
		\label{eqn:psi_mixing_bound:one_sided_averages}
		\condProb{\mcB}{\mcA}
		=
		\sum_v \condProb{\msf{W}_{t_R}=v}{\mcA}\,\condProb{\mcB}{\msf{W}_{t_R}=v}
		,
		\qquad
		\mbbP[\mcB]
		=
		\sum_v \Pi^Q_v\,\condProb{\mcB}{\msf{W}_{t_R}=v}
		.
	\end{equation}
	We compare the weights $\condProb{\msf{W}_{t_R}=v}{\mcA}$ and $\Pi^Q_v$.
	Conditioning further on $\msf{W}_{t_L}$ writes $\condProb{\msf{W}_{t_R}=v}{\mcA}=\sum_u \condProb{\msf{W}_{t_L}=u}{\mcA}\,(Q^{t_R-t_L})_{u,v}$, so that
	\begin{equation}
		\label{eqn:psi_mixing_bound:one_sided_weights}
		\bigl|\condProb{\msf{W}_{t_R}=v}{\mcA}-\Pi^Q_v\bigr|
		\leq
		\sum_u \condProb{\msf{W}_{t_L}=u}{\mcA}\bigl|(Q^{t_R-t_L})_{u,v}-\Pi^Q_v\bigr|
		\leq
		\psi_Q(t_R-t_L)\Pi^Q_v
		,
	\end{equation}
	the first step by the triangle inequality and the second by the definition~\eqref{eqn:definition_of_psi_mixing_coefficient} of $\psi_Q$.
	Subtracting the two identities in~\eqref{eqn:psi_mixing_bound:one_sided_averages} and inserting~\eqref{eqn:psi_mixing_bound:one_sided_weights} thus gives $|\condProb{\mcB}{\mcA}-\mbbP[\mcB]|\leq \psi_Q(t_R-t_L)\mbbP[\mcB]\leq\psi_Q(\tau)\mbbP[\mcB]$, the last step since $t_R-t_L\geq\tau$ and $\psi_Q$ is nonincreasing (see, e.g.,~\cite[p.~10]{blum1963strong}).
	This proves~\eqref{eqn:psi_mixing_bound:one_sided}.
\end{proof}

\subsection{Proof of \texorpdfstring{\Cref{lem:mixing_under_avoidance}}{mixing under avoidance}}\label{sec:proof_of_mixing_under_avoidance}

\begin{proof}[Proof of \Cref{lem:mixing_under_avoidance}]
	When no set is avoided, the lemma reduces to the following bound.
	For every $\traj{\msf{W}}{\msf{T} \setminus(\msf{s}_- -\delta:\msf{s}_++\delta)}$-measurable event $\mcEex$ with $\mbbP[\mcEin\cap \mcEex]>0$,
	\begin{equation}
		\TV[\big]{
			\conditionalLawbig{\traj{\msf{W}}{[\msf{s}_-:\msf{s}_+]}}{\mcEin \cap \mcEex}
			-
			\conditionalLawbig{\traj{\msf{W}}{[\msf{s}_-:\msf{s}_+]}}{\mcEin}
		}
		\leq
		5\psi_Q(\delta)
		.
		\label{eqn:mixing_under_avoidance:no_avoidance}
	\end{equation}
	We deduce the lemma from~\eqref{eqn:mixing_under_avoidance:no_avoidance}, and prove~\eqref{eqn:mixing_under_avoidance:no_avoidance} at the end.

	To reduce to~\eqref{eqn:mixing_under_avoidance:no_avoidance}, we first remove from $\mcAex$ those times that are within $\delta$ steps of $[\msf{s}_-:\msf{s}_+]$.
	Specifically, define
	\begin{equation}
		\label{eqn:mixing_under_avoidance:definition_of_reduced_avoidance_event}
		\mcAred
		\eqdef
		\cap_j
		\{
		\msf{W}_t\notin \msf{V}_j
		\textnormal{ for }
		t\in \msf{S}_j\setminus (\msf{s}_--\delta:\msf{s}_++\delta)
		\}
		.
	\end{equation}
	Then $\mcAred$ is $\traj{\msf{W}}{\msf{T} \setminus (\msf{s}_- -\delta:\msf{s}_++\delta)}$-measurable by construction, and it has positive probability since it is implied by $\mcAex$, which has positive probability by assumption.
	Application of~\eqref{eqn:mixing_under_avoidance:no_avoidance} with $\mcAred\cap\mcEex$ in place of $\mcEex$ therefore gives
	\begin{equation}
		\label{eqn:mixing_under_avoidance:application_of_no_avoidance_bound}
		\TV[\big]{
			\conditionalLawbig{\traj{\msf{W}}{[\msf{s}_-:\msf{s}_+]}}{\mcEin\cap\mcEex\cap\mcAred}
			-
			\conditionalLawbig{\traj{\msf{W}}{[\msf{s}_-:\msf{s}_+]}}{\mcEin}
		}
		\leq
		5\psi_Q(\delta)
		.
	\end{equation}
	By the triangle inequality it remains to show that
	\begin{equation}
		\label{eqn:mixing_under_avoidance:sufficient_condition}
		\TV[\big]{
			\conditionalLawbig{\traj{\msf{W}}{[\msf{s}_-:\msf{s}_+]}}{\mcEin\cap\mcEex\cap\mcAex}
			-
			\conditionalLawbig{\traj{\msf{W}}{[\msf{s}_-:\msf{s}_+]}}{\mcEin\cap\mcEex\cap\mcAred}
		}
		\leq
		2\delta\chi_Q\statWeight{\cup_j\msf{V}_j}
		.
	\end{equation}

	\Cref{lem:TV_distance_under_different_conditionings} bounds the left-hand side of~\eqref{eqn:mixing_under_avoidance:sufficient_condition} by $\condProbbig{(\mcAex)^{\mathrm{c}}}{\mcEin\cap\mcEex\cap\mcAred}$ (using that $(\mcEin\cap\mcEex)^{\mathrm{c}}$ has probability zero under the conditioning).
	The event $\mcAex$ fails whenever $\msf{W}$ hits $\cup_j \msf{V}_j$ at some time in $\cup_j\msf{S}_j$, and since $\msf{W}$ already avoids this set at times outside $(\msf{s}_--\delta:\msf{s}_++\delta)$ on $\mcAred$, we conclude that
	\begin{align}
		 &
		\TV[\big]{
			\conditionalLawbig{\traj{\msf{W}}{[\msf{s}_-:\msf{s}_+]}}{\mcEin\cap\mcEex\cap\mcAex}
			-
			\conditionalLawbig{\traj{\msf{W}}{[\msf{s}_-:\msf{s}_+]}}{\mcEin\cap\mcEex\cap\mcAred}
		}
		\nonumber
		\\
		 &
		\qquad
		\leq
		\condProbbig{\exists t \in \cup_j \msf{S}_j \cap (\msf{s}_--\delta:\msf{s}_++\delta): \msf{W}_t\in \cup_j\msf{V}_j}{\mcEin\cap\mcEex\cap\mcAred}
		.
		\label{eqn:mixing_under_avoidance:replacing_with_Ared}
	\end{align}

	\Cref{lem:bound_on_visitation_probability} bounds the right-hand side of~\eqref{eqn:mixing_under_avoidance:replacing_with_Ared} under the identifications
	\begin{equation}
		\label{eqn:mixing_under_avoidance:identifications}
		\msf{V}
		\equiv
		\cup_j \msf{V}_j
		,
		\quad
		\msf{S} \equiv \cup_j\msf{S}_j \cap (\msf{s}_--\delta:\msf{s}_++\delta)
		,
		\quad
		\mcE\equiv\mcEin\cap\mcEex\cap\mcAred
		.
	\end{equation}
	As required, $\mcE$ has positive probability by assumption ($\mcAred$ containing $\mcAex$).
	To verify that $\mcE$ is $\traj{\msf{W}}{\msf{S}^{\mathrm{c}}}$-measurable, note firstly that this holds for $\mcEin$ as it is $\traj{\msf{W}}{[\msf{s}_-:\msf{s}_+]}$-measurable and $\cup_j \msf{S}_j$ is disjoint from $[\msf{s}_-:\msf{s}_+]$ by assumption.
	It also holds for $\mcAred$ and $\mcEex$ as these only depend on $\msf{W}$ outside $(\msf{s}_- -\delta:\msf{s}_++\delta)$, which excludes all times in $\msf{S}$.

	We thus obtain \Cref{lem:bound_on_visitation_probability}'s conclusion, which implies~\eqref{eqn:mixing_under_avoidance:sufficient_condition} since $|\msf{S}|\leq 2\delta$ (as $\cup_j\msf{S}_j$ is disjoint from $[\msf{s}_-:\msf{s}_+]$ and so leaves at most $\delta$ times of $\msf{S}$ on either side of it).
	It remains to prove~\eqref{eqn:mixing_under_avoidance:no_avoidance}.

	\emph{Proof of~\eqref{eqn:mixing_under_avoidance:no_avoidance}.}
	Since total variation distance is bounded by $1$, the claim is trivial for $\psi_Q(\delta)\geq 1/5$.
	Assume therefore that $\psi_Q(\delta)<1/5$.

	For $\mbf{y}=(y_t)_{t=\msf{s}_-}^{\msf{s}_+}$, let
	\begin{equation}
		\label{eqn:mixing_under_avoidance:interior_event_def}
		\mcEin_{\mbf{y}}
		\eqdef
		\mcEin \cap \{\traj{\msf{W}}{[\msf{s}_-:\msf{s}_+]}=\mathbf{y}\}
		.
	\end{equation}
	\Cref{lem:total_variation_bound_for_conditional_distributions} with $X \equiv \traj{\msf{W}}{[\msf{s}_-:\msf{s}_+]}$, $\mcE \equiv \mcEin$, $\mbbP^{(1)} \equiv \mbbP[\,\cdot\mid \mcEex]$ and $\mbbP^{(2)} \equiv \mbbP$ gives
	\begin{align}
		\TV[\big]{
			\mbbP\bigl[
				\traj{\msf{W}}{[\msf{s}_-:\msf{s}_+]} \in \cdot \mid \mcEin\cap \mcEex
			\bigr]
			\!-\!
			\mbbP\bigl[
				\traj{\msf{W}}{[\msf{s}_-:\msf{s}_+]} \in \cdot \mid \mcEin
			\bigr]
		}
		\nonumber
		&
		\\
		\leq
		\mbbP[\mcEin]^{-1}
		\sum_{\mathbf{y}}
		&
		\bigl|
		\mbbP[\mcEin_{\mbf{y}} \mid \mcEex]
		-
		\mbbP[\mcEin_{\mbf{y}} ]
		\bigr|
		.
		\label{eqn:mixing_under_avoidance:removing_conditioning}
	\end{align}
	We will prove that for every $\mbf{y}$,
	\begin{equation}
		\label{eqn:mixing_under_avoidance:no_avoidance_sufficient_condition}
		|
			\mbbP[\mcEin_{\mbf{y}}\mid \mcEex]
			-
			\mbbP
			[\mcEin_{\mbf{y}}]
		|
		\leq
		5\psi_Q(\delta)
		\mbbP
		[\mcEin_{\mbf{y}}]
		.
	\end{equation}
	Since $\sum_{\mbf{y}}\mbbP[\mcEin_{\mbf{y}}] = \mbbP[\mcEin]$ by the law of total probability, this would prove~\eqref{eqn:mixing_under_avoidance:no_avoidance}.

	Fix $\mbf{y}$.
	If $\mbbP[\mcEin_{\mbf{y}}]=0$, then also $\mbbP[\mcEin_{\mbf{y}}\mid\mcEex]=0$, so both sides of~\eqref{eqn:mixing_under_avoidance:no_avoidance_sufficient_condition} vanish.
	Assume therefore that $\mbbP[\mcEin_{\mbf{y}}]>0$.
	The event $\mcEin_{\mbf{y}}$ is $\traj{\msf{W}}{[\msf{s}_-:\msf{s}_+]}$-measurable, and $\mcEex$ is $\traj{\msf{W}}{\msf{A}}$-measurable with $\msf{A}\eqdef \msf{T}\setminus(\msf{s}_--\delta:\msf{s}_++\delta)$, so $\msf{A}$ is separated from $[\msf{s}_-:\msf{s}_+]$ by $\delta$ steps.
	Since $\psi_Q(\delta)<1/5\leq1/3$, \Cref{lem:psi_mixing_bound} applies and gives
	\begin{equation}
		\frac{
			\bigl|
				\mbbP[\mcEin_{\mbf{y}}\mid \mcEex]
				-
				\mbbP[\mcEin_{\mbf{y}}]
			\bigr|
		}{
			\mbbP
			[\mcEin_{\mbf{y}}]
		}
		\leq
		\bar{\psi}\bigl(\traj{\msf{W}}{\msf{A}}, \traj{\msf{W}}{[\msf{s}_-:\msf{s}_+]}\bigr)
		\leq
		5\psi_Q(\delta)
		,
		\label{eqn:mixing_under_avoidance:application_of_psi_mixing_lemma}
	\end{equation}
	where the first inequality holds because $\mcEex\in\sigma(\traj{\msf{W}}{\msf{A}})$ and $\mcEin_{\mbf{y}}\in\sigma(\traj{\msf{W}}{[\msf{s}_-:\msf{s}_+]})$, and both have positive probability by assumption.
	This gives~\eqref{eqn:mixing_under_avoidance:no_avoidance_sufficient_condition}, and thus~\eqref{eqn:mixing_under_avoidance:no_avoidance}.
\end{proof}

\subsection{Proof of \texorpdfstring{\Cref{lem:relative_visitation_estimate}}{relative visitation estimate}}\label{sec:proof_of_relative_visitation_estimate}

\begin{proof}
	[Proof of \Cref{lem:relative_visitation_estimate}]
	Fix $t\in \msf{S}$ and $x\in \msf{V}^{\mathrm{c}}$.
	Dividing both sides of~\eqref{eqn:relative_visitation_estimate} by $\Pi^Q_x$, it suffices to show that
	\begin{equation}
		\label{eqn:relative_visitation_estimate:stationary_distribution_bound}
		\biggl|
			\frac{\mbbP[\msf{W}_t = x \mid \mcA\cap\mcEex]}{\mbbP[\msf{W}_t = x]}
			-
			1
		\biggr|
		\leq
		\varepsilon_Q(\delta,\statWeight{\msf{V}})
		,
	\end{equation}
	where the denominator on the left-hand side is exactly $\Pi^Q_x$ by stationarity (and positive by irreducibility).
	
	To prove~\eqref{eqn:relative_visitation_estimate:stationary_distribution_bound}, we split the ratio into two factors by inserting the conditioning on $\{\msf{W}_t\notin \msf{V}\}$, which has positive probability since $x\notin \msf{V}$ and $\mbbP[\msf{W}_t = x]>0$,
	\begin{align}
		\frac{\mbbP[\msf{W}_t = x \mid \mcA\cap\mcEex]}{\mbbP[\msf{W}_t = x]}
		=
		\frac{\mbbP[\msf{W}_t = x\mid \msf{W}_t\notin \msf{V}]}{\mbbP[\msf{W}_t = x]}
		\frac{\mbbP[\msf{W}_t = x \mid \mcA\cap\mcEex]}{\mbbP[\msf{W}_t = x\mid \msf{W}_t\notin \msf{V}]}
		.
		\label{eqn:relative_visitation_estimate:factorization_of_the_ratio}
	\end{align}
	Its two factors deviate from $1$ by
	\begin{equation}
		\label{eqn:relative_visitation_estimate:definition_of_two_contributions}
		R_1
		\eqdef
		\biggl|
		\frac{\mbbP[\msf{W}_t = x\mid \msf{W}_t\notin \msf{V}]}{\mbbP[\msf{W}_t = x]}
		-
		1
		\biggr|
		\quad
		\mathrm{and}
		\quad
		R_2
		\eqdef
		\biggl|
		\frac{\mbbP[\msf{W}_t = x \mid \mcA\cap\mcEex]}{\mbbP[\msf{W}_t = x\mid \msf{W}_t\notin \msf{V}]}
		-
		1
		\biggr|
		.
	\end{equation}
	Here, $R_1$ controls the immediate effect of avoiding $\msf{V}$ at time $t$, while $R_2$ captures the indirect effect of avoiding $\msf{V}$ at times \emph{other} than $t$.
	We bound $R_1$ and $R_2$ in turn.

	For $R_1$, the ratio simplifies because hitting $x$ already forces $\msf{W}_t$ to avoid $\msf{V}$ (since $x\notin \msf{V}$).
	Hence, using Bayes' rule we get
	\begin{equation}
		R_1
		=
		\biggl|
			\frac{1}{\mbbP[\msf{W}_t \notin \msf{V}]}
			-
			1
		\biggr|
		=
		\frac{\mbbP[\msf{W}_t \in \msf{V}]}{1-\mbbP[\msf{W}_t \in \msf{V}]}
		.
	\end{equation}
	\Cref{lem:bound_on_visitation_probability} gives $\mbbP[\msf{W}_t\in\msf{V}]\leq \chi_Q\statWeight{\msf{V}}$, which is at most $1/20$ by the assumption $20\delta\chi_Q\statWeight{\msf{V}}\leq1$ and $\delta\geq1$, so
	\begin{equation}
		\label{eqn:relative_visitation_estimate:bound_on_first_ratio}
		R_1
		\leq
		\frac{\chi_Q\statWeight{\msf{V}}}{1-\chi_Q\statWeight{\msf{V}}}
		\leq
		\frac{5}{4}\chi_Q\statWeight{\msf{V}}
		.
	\end{equation}

	For $R_2$, we again use that hitting $x$ forces $\msf{W}_t$ to avoid $\msf{V}$, which the avoidance event $\mcA$ now implies (since $t\in \msf{S}$).
	Hence, by Bayes' rule again,
	\begin{equation}
		\label{eqn:relative_visitation_estimate:second_ratio_identity}
		R_2
		=
		\biggl|
			\frac{\mbbP[\mcA\cap\mcEex\mid \msf{W}_t = x]}{\mbbP[\mcA\cap\mcEex\mid \msf{W}_t\notin \msf{V}]}
			-
			1
		\biggr|
		.
	\end{equation}
	We approximate $\mcA\cap\mcEex$, in both the numerator and the denominator of $R_2$, by
	\begin{equation}
		\label{eqn:relative_visitation_estimate:definition_of_exterior_event}
		\tilde{\mcE}^{\mathrm{ex}}
		\eqdef
		\mcEex
		\cap
		\{\msf{W}_s\notin \msf{V} \textnormal{ for }s\in \msf{S}\setminus \window{t}{(\delta-1)}\}
		\supseteq
		\mcA\cap\mcEex
		,
	\end{equation}
	which imposes avoidance of $\msf{V}$ only outside the $(\delta-1)$-time window around $t$.
	The resulting change to $R_2$ is bounded since these events differ only when $\msf{W}$ hits $\msf{V}$ within that $(\delta-1)$-time window, which is rare.
	Specifically, we will show that
	\begin{equation}
		\label{eqn:relative_visitation_estimate:hitting_bound}
		\biggl|
		\frac{\mbbP[\mcA\cap\mcEex\mid \msf{W}_t = x]}{\mbbP[\tilde{\mcE}^{\mathrm{ex}}\mid \msf{W}_t = x]}
		-
		1
		\biggr|
		\vee
		\biggl|
		\frac{\mbbP[\mcA\cap\mcEex\mid \msf{W}_t \notin \msf{V}]}{\mbbP[\tilde{\mcE}^{\mathrm{ex}}\mid \msf{W}_t \notin \msf{V}]}
		-
		1
		\biggr|
		\leq
		2\delta\chi_Q\statWeight{\msf{V}}
		.
	\end{equation}
	Meanwhile, the probability of $\tilde{\mcE}^{\mathrm{ex}}$ does not change much depending on whether we condition on $\{\msf{W}_t = x\}$ or on $\{\msf{W}_t\notin\msf{V}\}$, as it is determined by $\msf{W}$ at distance at least $\delta$ from $t$.
	In particular,
	\begin{equation}
		\label{eqn:relative_visitation_estimate:mixing_bound}
		\biggl|
		\frac{\mbbP[\tilde{\mcE}^{\mathrm{ex}}\mid \msf{W}_t = x]}{\mbbP[\tilde{\mcE}^{\mathrm{ex}}]}
		-
		1
		\biggr|
		\vee
		\biggl|
		\frac{\mbbP[\tilde{\mcE}^{\mathrm{ex}}\mid \msf{W}_t \notin \msf{V}]}{\mbbP[\tilde{\mcE}^{\mathrm{ex}}]}
		-
		1
		\biggr|
		\leq
		5\psi_Q(\delta)
		.
	\end{equation}
	Both \eqref{eqn:relative_visitation_estimate:hitting_bound} and \eqref{eqn:relative_visitation_estimate:mixing_bound} are proven below.

	To bound $R_2$, we now apply \Cref{lem:relative_distance_bound} with $p$ and $q$ the numerator and denominator of the ratio in~\eqref{eqn:relative_visitation_estimate:second_ratio_identity} so that $|p/q-1|=R_2$.
	We compare these to the reference $r\equiv\mbbP[\tilde{\mcE}^{\mathrm{ex}}]$.
	The hypothesis $r>0$ holds by the inclusion in~\eqref{eqn:relative_visitation_estimate:definition_of_exterior_event} and the assumed positivity of $\mbbP[\mcA\cap\mcEex]$.
	For the remaining hypothesis, we further split $p/r$ and $q/r$ by inserting the probability of $\tilde{\mcE}^{\mathrm{ex}}$ under the respective conditionings,
	\begin{equation}
		\frac{p}{r}
		=
		\frac{\mbbP[\mcA\cap\mcEex\mid \msf{W}_t = x]}{\mbbP[\tilde{\mcE}^{\mathrm{ex}}\mid \msf{W}_t = x]}
		\frac{\mbbP[\tilde{\mcE}^{\mathrm{ex}}\mid \msf{W}_t = x]}{\mbbP[\tilde{\mcE}^{\mathrm{ex}}]}
		,
		\qquad
		\frac{q}{r}
		=
		\frac{\mbbP[\mcA\cap\mcEex\mid \msf{W}_t\notin \msf{V}]}{\mbbP[\tilde{\mcE}^{\mathrm{ex}}\mid \msf{W}_t \notin \msf{V}]}
		\frac{\mbbP[\tilde{\mcE}^{\mathrm{ex}}\mid \msf{W}_t \notin \msf{V}]}{\mbbP[\tilde{\mcE}^{\mathrm{ex}}]}
		.
		\nonumber
	\end{equation}
	The two fractions in $p/r$ are within $2\delta\chi_Q\statWeight{\msf{V}}$ and $5\psi_Q(\delta)$ of $1$ by~\eqref{eqn:relative_visitation_estimate:hitting_bound} and~\eqref{eqn:relative_visitation_estimate:mixing_bound}, respectively, and the same holds for $q/r$.
	Hence, with $u\eqdef 5\psi_Q(\delta)+\tfrac{5}{2}\delta\chi_Q\statWeight{\msf{V}}$,
	\begin{equation}
		\label{eqn:relative_visitation_estimate:reference_bound}
		\Bigl|\frac{p}{r}-1\Bigr|
		\vee
		\Bigl|\frac{q}{r}-1\Bigr|
		\leq
		\bigl(1+2\delta\chi_Q\statWeight{\msf{V}}\bigr)\bigl(1+5\psi_Q(\delta)\bigr)
		-
		1
		\leq
		u
		\leq
		\tfrac{1}{3}
		,
	\end{equation}
	where the last two steps use the assumptions $\psi_Q(\delta)\leq1/32$ and $\delta\chi_Q\statWeight{\msf{V}}\leq1/20$.
	\Cref{lem:relative_distance_bound} thus yields
	\begin{equation}
		\label{eqn:relative_visitation_estimate:bound_on_ratio}
		R_2
		\leq
		3u
		=
		15\psi_Q(\delta)+\frac{15}{2}\delta\chi_Q\statWeight{\msf{V}}
		.
	\end{equation}

	Thus,~\eqref{eqn:relative_visitation_estimate:bound_on_first_ratio} and~\eqref{eqn:relative_visitation_estimate:bound_on_ratio} bound the deviations from $1$ of the two factors of the ratio in~\eqref{eqn:relative_visitation_estimate:factorization_of_the_ratio}.
	Combining them,
	\begin{align}
		\nonumber
		\biggl|
		\frac{\mbbP[\msf{W}_t = x \mid \mcA\cap\mcEex]}{\mbbP[\msf{W}_t = x]}
		-
		1
		\biggr|
		\nonumber
		&
		\leq
		\bigl(1+R_1\bigr)\bigl(1+R_2\bigr)
		-
		1
		\leq
		2R_1+R_2
		\\
		&
		\leq
		15\psi_Q(\delta)+10\delta\chi_Q\statWeight{\msf{V}}
		\leq
		\varepsilon_Q(\delta,\statWeight{\msf{V}})
		,
	\end{align}
	where the second step uses $R_2\leq1$, as $u\leq1/3$ in~\eqref{eqn:relative_visitation_estimate:reference_bound}, and the third~\eqref{eqn:relative_visitation_estimate:bound_on_first_ratio} and~\eqref{eqn:relative_visitation_estimate:bound_on_ratio} together with $\chi_Q\statWeight{\msf{V}}\leq\delta\chi_Q\statWeight{\msf{V}}$ as $\delta\geq1$.
	This proves~\eqref{eqn:relative_visitation_estimate:stationary_distribution_bound} and hence the relative estimate~\eqref{eqn:relative_visitation_estimate}.
	It remains to prove~\eqref{eqn:relative_visitation_estimate:hitting_bound} and~\eqref{eqn:relative_visitation_estimate:mixing_bound}.

	\emph{Proof of~\eqref{eqn:relative_visitation_estimate:mixing_bound}.}
	We use \Cref{lem:psi_mixing_bound}.
	Indeed, the conditioning events only depend on $\msf{W}$ at time $t$, while $\tilde{\mcE}^{\mathrm{ex}}$ is $\traj{\msf{W}}{\msf{T}\setminus\window{t}{(\delta-1)}}$-measurable, as both events in its definition~\eqref{eqn:relative_visitation_estimate:definition_of_exterior_event} are.
	Hence, setting $\msf{A}\equiv\msf{T}\setminus(t-\delta:t+\delta)$ and $m_{\pm}=t$, we get \Cref{lem:psi_mixing_bound}'s conclusion for $\tau=\delta$, as $\psi_Q(\delta)\leq1/32\leq1/3$ by assumption.
	This bounds each ratio in~\eqref{eqn:relative_visitation_estimate:mixing_bound} by $5\psi_Q(\delta)$.

	\emph{Proof of~\eqref{eqn:relative_visitation_estimate:hitting_bound}.}
	We bound the first term in~\eqref{eqn:relative_visitation_estimate:hitting_bound}; the proof for the second is identical upon replacing $\{\msf{W}_t=x\}$ with $\{\msf{W}_t\notin\msf{V}\}$.

	Note that $\mcA\cap \mcEex = \mcA\cap\tilde{\mcE}^{\mathrm{ex}}$ because $\tilde{\mcE}^{\mathrm{ex}}$ in~\eqref{eqn:relative_visitation_estimate:definition_of_exterior_event} only restricts $\mcEex$ through avoidance constraints already implied by $\mcA$.
	The ratio in the first term of~\eqref{eqn:relative_visitation_estimate:hitting_bound} is therefore the conditional probability of the avoidance event given $\tilde{\mcE}^{\mathrm{ex}}$ and given the hit of $x$ at time $t$.
	Its deviation from $1$ is the conditional probability that $\mcA$ fails.
	Given $\tilde{\mcE}^{\mathrm{ex}}$, this can only occur when $\msf{W}$ hits $\msf{V}$ at a time inside the $(\delta-1)$-time window around $t$, while $\{\msf{W}_t = x\}$ prevents such a hit at time $t$ (since $x\notin \msf{V}$).
	Thus,
	\begin{align}
		\nonumber
		\biggl|
		\frac{\mbbP[\mcA\cap\mcEex\mid \msf{W}_t = x]}{\mbbP[\tilde{\mcE}^{\mathrm{ex}}\mid \msf{W}_t = x]}
		-
		1
		\biggr|
		&
		=
		\mbbP\bigl[\mcA^{\mathrm{c}}\mid \tilde{\mcE}^{\mathrm{ex}}\cap\{\msf{W}_t = x\} \bigr]
		\\
		&
		=
		\mbbP[
			\exists s\in \msf{S}\cap \window{t}{(\delta-1)}\setminus\{t\}
			:
			\msf{W}_s\in \msf{V}
			\mid \msf{W}_t = x, \tilde{\mcE}^{\mathrm{ex}}
		]
		.
	\end{align}
	The last line is bounded by \Cref{lem:bound_on_visitation_probability} with times $\msf{S}\cap \window{t}{(\delta-1)}\setminus \{t\}$, states $\msf{V}$, and event $\{\msf{W}_t=x\}\cap\tilde{\mcE}^{\mathrm{ex}}$.
	This event depends only on the trajectory outside $\msf{S}\cap \window{t}{(\delta-1)}\setminus \{t\}$ by our choice of $\tilde{\mcE}^{\mathrm{ex}}$.
	The lemma thus yields a bound of $|\msf{S}\cap \window{t}{(\delta-1)}\setminus \{t\}|\chi_Q\statWeight{\msf{V}}$, which is at most $2\delta\chi_Q\statWeight{\msf{V}}$, since $|\msf{S}\cap \window{t}{(\delta-1)}\setminus \{t\}|<2\delta$.
	This proves~\eqref{eqn:relative_visitation_estimate:hitting_bound}.
\end{proof}

 \section{Proofs for \texorpdfstring{\Cref{sec:reduction_to_stationary_segments}}{reduction to independent and stationary segments}}

This section contains the deferred proofs for \Cref{sec:reduction_to_stationary_segments}.

\subsection{Proof of \texorpdfstring{\Cref{lem:pinning_set_size_bounds}}{pinning set size bounds}}\label{sec:proof_of_pinning_set_size_bounds}

\begin{proof}
	Both bounds follow from the claim that each of the $M$ maximal runs of nonpinned times remains a contiguous run after removing a $\delta^*$-neighborhood from each pinned time, one that is at most $\delta^*$ times shorter at each end.

	The bound for $K$ then follows since $K$ counts the maximal runs of $\horizon\setminus \pinningSetFixed_{\delta^*}$, which are precisely the nonempty runs from the claim.

	The bound for $|(\horizon\setminus \pinningSetFixed)\setminus \cup_i \ordCompInt{i}|$ follows because the claim leaves at most $2\delta^*$ times of each maximal run of nonpinned times outside its component, while at most $2\widthFixed$ times of that component lie outside its interior~\eqref{eqn:definition_of_interior_ordered_component} (see also \Cref{fig:illustration_of_forbidden_hits}).
	Summing $2\delta^*+2\widthFixed$ over the $M$ runs gives the bound $2M(\delta^*+\widthFixed)$.

	The claim holds because a maximal run of $\horizon\setminus \pinningSetFixed$ consists of consecutive nonpinned times, so every pinned time lies strictly to its left or strictly to its right.
	Removing those times within $\delta^*$ of a pinned time thus removes at most the first and the last $\delta^*$ times of the run.
\end{proof}

\subsection{Proof of \texorpdfstring{\Cref{lem:structure_of_buffered_components}}{structure of the buffered components}}\label{sec:proof_of_structure_of_buffered_components}

\begin{proof}
	See~\eqref{eqn:definition_of_padded_pinning_set} to~\eqref{eqn:definition_of_interior_ordered_component}, and~\eqref{eqn:definition_of_buffered_components} and~\eqref{eqn:definition_of_window_end_points} for the definitions used throughout; \Cref{fig:illustration_of_buffered_components} depicts these.

	Fix $i\in[K]$.
	The two endpoints $\tLeftRight{i}$ are symmetric, so we argue throughout for the left endpoint $\tLeft{i}$.
	It is well-defined, as the maximum in~\eqref{eqn:definition_of_window_end_points} is over a set that is nonempty (since $\horizon^{\mathrm{c}}$ contains $\min\horizon-1$) and bounded from above by $\sLeft{i}$.
	The buffered component is thus also well-defined, being the interval between these endpoints.

	We prove the remaining items in reverse order, as (i) and (ii) both draw on (iii).

	\emph{Proof of (iii).}
	One direction is immediate, as $\tLeft{i}$ is pinned or outside the horizon by~\eqref{eqn:definition_of_window_end_points}, hence pinned as soon as it lies in the horizon.

	Conversely, let $\tLeft{i}$ be pinned and consider the maximal run of pinned times containing it.
	This run ends at $\tLeft{i}$, since $\tLeft{i}$ is the rightmost pinned time left of $\sLeft{i}$, which is nonpinned by definition in~\eqref{eqn:definition_of_ordered_components} (recall also~\eqref{eqn:definition_of_padded_pinning_set}).
	The run must meet the horizon by \Cref{asm:main_assumption:runs}, so its rightmost point $\tLeft{i}$ cannot lie to the left of the horizon.
	That endpoint cannot lie to the right of the horizon either, as it precedes $\sLeft{i}$ (which lies in the horizon).
	The horizon being an interval, we conclude that $\tLeft{i}$ lies in it.

	\emph{Proof of (ii).}
	Suppose $\tLeft{i}$ is pinned.
	It lies at least $\delta^*$ to the left of $\sLeft{i}$, which keeps distance $\delta^*$ from every pinned time (by construction of the components in~\eqref{eqn:definition_of_ordered_components} to which it belongs; see~\eqref{eqn:definition_of_padded_pinning_set} in particular).
	It remains to show that it also lies at most $\delta^*$ to the left of $\sLeft{i}$.

	Suppose instead that $\tLeft{i}$ lies more than $\delta^*$ to the left of $\sLeft{i}$.
	It is then at least $\delta^*$ from the preceding time $\sLeft{i}-1$.
	Assuming this preceding time lies in the horizon (proven below), there must still be some pinned time within $\delta^*$ of $\sLeft{i}-1$, as otherwise it would belong to the component since these are maximal runs.
	That pinned time must lie to the left of $\sLeft{i}$, because $\sLeft{i}$ itself keeps distance $\delta^*$ from every pinned time.
	Thus, there is a pinned time between $\tLeft{i}$ and $\sLeft{i}-1$, contradicting $\tLeft{i}$'s maximality.

	The time $\sLeft{i}-1$ does in fact lie in the horizon, because it lies between $\tLeft{i}$ and $\sLeft{i}$.
	Both of these lie in the horizon, $\tLeft{i}$ in particular by (iii) since it is pinned, hence so does $\sLeft{i}-1$ (the horizon being an interval).

	\emph{Proof of (i).}
	For the separation, it suffices to consider times to the left of the buffered component (the right side being symmetric), as it is an interval.
	All such times are separated from the buffered component when its left endpoint $\tLeft{i}$ is pinned, as that endpoint then lies in $\paddedOrdCompBoundary{i}$ by~\eqref{eqn:definition_of_buffered_components}.
	We show that if $\tLeft{i}$ is not pinned, then no time of $\horizon\cup \pinningSetFixed$ lies before it, leaving nothing to separate.

	Indeed, no time of the horizon lies before $\tLeft{i}$, which lies outside the horizon by (iii) (not being pinned) and to its left (preceding $\sLeft{i}$).
	No pinned time lies before $\tLeft{i}$ either, as $\tLeft{i}$ would separate those pinned times from the horizon, contradicting \Cref{asm:main_assumption:runs} (since $\tLeft{i}$ is not pinned).

	Finally, $(\horizon \cup \pinningSetFixed) \setminus \paddedOrdComp{i}$ contains every other component, because these components lie in the horizon and no buffered component intersects more than one component.
	The latter holds because the components in~\eqref{eqn:definition_of_ordered_components} are separated by runs of $\pinningSetFixed_{\delta^*}$ and thus by pinned times, but no such times lie in a buffered component's interior (noted below~\eqref{eqn:definition_of_window_end_points}).
\end{proof}

\subsection{Proof of \texorpdfstring{\Cref{lem:measurability_of_avoidance_and_pinning_events}}{measurability of the avoidance and pinning events}}\label{sec:proof_of_measurability_of_avoidance_and_pinning_events}

\begin{proof}
  Fix $i\in[K]$.
  That $\avoidPastCompBuf{W}{i}$ and $\pinningComp{W}{i}$ in~\eqref{eqn:definition_of_avoidance_and_pinning_events_on_components} are $\traj{W}{\paddedOrdComp{i}}$-measurable holds as each constrains the trajectory only at times in that buffered component by construction.

  For the decomposition, let us construct the event explicitly.
  We claim that
  \begin{equation}
    \mcE^{(i)}_W
    =
    \bigl\{ W_t\notin \forbiddenSet \textnormal{ for }t\in (\horizon\setminus\pinningSetFixed)\setminus\paddedOrdComp{i} \bigr\}
    \cap
    \bigl\{ \traj{W}{\pinningSetFixed\setminus\paddedOrdComp{i}} = \traj{\mbf{w}}{\pinningSetFixed\setminus\paddedOrdComp{i}} \bigr\}
  \end{equation}
  satisfies the two necessary properties.
  First, this event is indeed $\traj{W}{\paddedOrdCompExterior{i}}$-measurable since it is the intersection of two such measurable events.
  Second, by~\eqref{eqn:definition_of_avoidance_and_pinning_events},
  \begin{equation}
    \avoidPast{W}\cap\pinning{W}
    =
    \bigl\{ W_t\notin \forbiddenSet \textnormal{ for }t\in (\horizon\setminus\pinningSetFixed)\cap\paddedOrdComp{i} \bigr\}
    \cap
    \bigl\{ \traj{W}{\pinningSetFixed\cap\paddedOrdComp{i}} = \traj{\mbf{w}}{\pinningSetFixed\cap\paddedOrdComp{i}} \bigr\}
    \cap
    \mcE^{(i)}_W
    .
  \end{equation}
  The first two events on the right-hand side are $\avoidPastCompBuf{W}{i}$ and $\pinningComp{W}{i}$, respectively, by the definitions~\eqref{eqn:definition_of_avoidance_and_pinning_events_on_components} and~\eqref{eqn:definition_of_buffered_components}, and
  \begin{equation}
	(\horizon\setminus\pinningSetFixed)\cap[\tLeft{i}:\tRight{i}]=(\tLeft{i}:\tRight{i})
	\quad
	\mathrm{and}
	\quad
	\pinningSetFixed\cap[\tLeft{i}:\tRight{i}]=\pinningSetFixed \cap \{\tLeft{i},\tRight{i}\}
	.
  \end{equation}
  Both identities hold because $\tLeftRight{i}$ lie outside $\horizon\setminus\pinningSetFixed$ by definition~\eqref{eqn:definition_of_window_end_points}, while the enclosed times $(\tLeft{i}:\tRight{i})$ lie inside it as noted below that definition.
  So the event satisfies~\eqref{eqn:measurability_of_avoidance_and_pinning_events}.

  Finally, the event $\avoidPastCompBuf{W}{i}\cap\pinningComp{W}{i}$ occurs with positive probability because~\eqref{eqn:measurability_of_avoidance_and_pinning_events} shows that this event contains $\avoidPast{W}\cap\pinning{W}$,
  which occurs with positive probability by \Cref{asm:main_assumption:positivity}.
\end{proof}
 \section{Proofs for \texorpdfstring{\Cref{sec:decoupling_trajectory_from_hitting_times}}{decoupling the trajectory from the hits}}

This section contains the deferred proofs for \Cref{sec:decoupling_trajectory_from_hitting_times}.
Throughout, the realization $\iota$ of $Y$'s hitting indicators and the event $\recordEv$ in~\eqref{eqn:fixed_indicators} are fixed as in \Cref{sec:decoupling_trajectory_from_hitting_times}.

\subsection{Proof of \texorpdfstring{\Cref{lem:decomposition_into_single_hit_contributions}}{decomposition into single-hit contributions}}\label{sec:proof_of_decomposition_into_single_hit_contributions}

\Cref{lem:reindexing_of_hits} verifies that~\eqref{eqn:definition_of_trajectory_segment_around_hit} is indeed a reindexing of the windows.
\begin{lemma}
    \label{lem:reindexing_of_hits}
	On $\recordEv$, there exists a bijection $(x,k)\mapsto (i_x(k),m_x(k))$ from $\bigl\{(x,k):x\in\actFixed,\, k\in\bigl[\nHits{Y}{x}\bigr]\bigr\}$ onto $\bigl\{(i,m):i\in[K],\, m\in\bigl[\nHitsCompFix{\iota}{i}\bigr]\bigr\}$, and under it
    \begin{equation}
        \label{eqn:reindexing_of_hits_identity}
        Y^{(k)}_x = \hat{Y}^{(i_x(k),m_x(k))}
        .
    \end{equation}
\end{lemma}
\begin{proof}
	We construct such a bijection.
	For each target state $x$, let
	\begin{equation}
		\label{eqn:index_set_of_x_hits}
		\Lambda_x
		\eqdef
		\Bigl\{
			(i,m)
			:
			\hitVertexComp{\iota}{i}{m}=x
		\Bigr\}
	\end{equation}
	denote the indices of the windows which hit $x$ at $t=0$.
	Define $(i_x(k),m_x(k))$ as its $k$th element under lexicographic order of $(i,m)$.
	We prove the claim for this map.

	Assume $\recordEv$ in~\eqref{eqn:fixed_indicators} holds.
    The map sends $(x,k)$ to the $k$th element of $\Lambda_x$.
    That set counts the hits of $x$ recorded by $\iota$ by~\eqref{eqn:definition_of_hits_of_iota}'s characterization of the $\hitVertexComp{\iota}{i}{m}$, of which there are $\nHitsFix{\iota}{x} = \nHits{Y}{x}$ on $\recordEv$ (recall its definition below~\eqref{eqn:decoupling_the_hitting_times_from_the_trajectory:per_realization}).
    The map's restriction to a fixed $x$ therefore enumerates $\Lambda_x$, giving a bijection from $\bigl[\nHits{Y}{x}\bigr]$ onto $\Lambda_x$.
	The domain and co-domain of the enumerations $\bigl[|\Lambda_x|\bigr]\rightarrow\Lambda_x$ therefore partition the domain and co-domain of the full map, so the latter is a bijection.

    It remains to show~\eqref{eqn:reindexing_of_hits_identity}.
	Both sides are windows of $Y$ around one of its hits (for the right-hand side because it is a window of one of its segments).
	It thus suffices to show that these hits occur at the same time.

	The left-hand side is centered at the $k$th hit of $x$ by $Y$, which is the $k$th hit of $x$ recorded by $\iota$ on $\recordEv$.
    This is also the $m_x(k)$th hit of the target set recorded on segment $i_x(k)$; indeed, the segments are a time-ordered partition~\eqref{eqn:definition_of_ordered_components}, so lexicographic order on $\Lambda_x$ coincides with chronological order of the associated hitting times $\hitTimeComp{\iota}{i}{m}$ (defined below~\eqref{eqn:definition_of_trajectory_segment_around_hit}).
	Thus, both sides are windows centered around $\hitTimeComp{\iota}{i_x(k)}{m_x(k)}$ (the right-hand side by definition), proving the claim.
\end{proof}

\begin{proof}[Proof of \Cref{lem:decomposition_into_single_hit_contributions}]
	We first show the bound for~\eqref{eqn:decoupling_the_hitting_times_from_the_trajectory:per_realization}.
	Reindexing both the windows and kernels in~\eqref{eqn:decoupling_the_hitting_times_from_the_trajectory:per_realization} by segment preserves the total variation distance since, on $\recordEv$, reindexing is a deterministic bijection by \Cref{lem:reindexing_of_hits}.
	In particular, it sends $(Y^{(k)}_x)_{x,k}$ to $(\hat{Y}^{(i,m)})_{i,m}$ and $\otimes_x\kappa_x^{\otimes\nHitsFix{\iota}{x}}$ to $\otimes_{i,m}\kappa_{\hitVertexComp{\iota}{i}{m}}$ (as $\hitVertexComp{\iota}{i}{m}$ is the state of hit $(i,m)$), so
	\begin{equation}
		\label{eqn:decomposition_into_single_hit_contributions:reindexed}
		\textnormal{RHS of }\eqref{eqn:decoupling_the_hitting_times_from_the_trajectory:per_realization}
		=
		\TV[\big]{
			\conditionalLawbig{(\hat{Y}^{(i,m)})_{i,m}}{\avAll\cap\recordEv}
			-
			\otimes_{i,m}\kappa_{\hitVertexComp{\iota}{i}{m}}
		}
		\quad
		\textnormal{a.s. on }
		\recordEv
		.
	\end{equation}
	Both laws in~\eqref{eqn:decomposition_into_single_hit_contributions:reindexed} are in fact product measures, since the $Y^{(i)}$ are independent, and the conditioning factorizes as $\cap_i(\avSeg{i}\cap\recordEvSeg{i})$, each term depending only on $Y^{(i)}$.
	Here, the factorization for $\recordEv$ in~\eqref{eqn:fixed_indicators} holds because $I_Y$ in~\eqref{eqn:definition_of_hitting_indicator_array} is determined by the $I^{(i)}$ fixed by $\recordEvSeg{i}$ ($I_Y$ vanishing identically outside the interiors where the $I^{(i)}$ are defined).
	Subadditivity of total variation distance for product measures (\Cref{lem:subadditivity_of_total_variation}) thus gives
	\begin{align}
		\textnormal{RHS of }\eqref{eqn:decomposition_into_single_hit_contributions:reindexed}
		&=
		\TV[\big]{
			\otimes_i \conditionalLawbig{(\hat{Y}^{(i,m)})_m}{\avSeg{i}\cap\recordEvSeg{i}}
			-
			\otimes_i \bigl(\otimes_m\kappa_{\hitVertexComp{\iota}{i}{m}}\bigr)
		}
		\nonumber
		\\
		&\leq
		\sum_i
		\TV[\big]{
			\conditionalLawbig{(\hat{Y}^{(i,m)})_m}{\avSeg{i}\cap\recordEvSeg{i}}
			-
			\otimes_m\kappa_{\hitVertexComp{\iota}{i}{m}}
		}
		=
		\sum_i \mathrm{TV}^{(i)}
		,
		\nonumber
	\end{align}
	where in the last equality we have identified $\mathrm{TV}^{(i)}$.
	Each conditioning event $\avSeg{i}\cap\recordEvSeg{i}$ has positive probability since it contains $\avAll\cap\recordEv$, which has positive probability because $\mbbP[\avAll]>0$ by \Cref{prop:reduction_to_stationary_segments} and $\iota$ was chosen in \Cref{sec:decoupling_trajectory_from_hitting_times} to have positive probability given $\avAll$.
	This gives the lemma's final claim.

	It remains to bound $\mathrm{TV}^{(i)}$.
	Fix $i\in[K]$ and apply \Cref{lem:total_variation_distance_joint_distribution_independent_RVs} under $\mbbP\equiv\condP{\avSeg{i}\cap\recordEvSeg{i}}$, with $L\equiv\nHitsCompFix{\iota}{i}$ (the deterministic number of windows in $\mathrm{TV}^{(i)}$), $X_m\equiv\hat{Y}^{(i,m)}$, and $Q_m\equiv\kappa_{\smash{\hitVertexComp{\iota}{i}{m}}}$.
	\Cref{lem:total_variation_distance_joint_distribution_independent_RVs}'s implication is then exactly the second bound in~\eqref{eqn:decomposition_into_single_hit_contributions:reduction_to_segment_wise_comparisons}.
\end{proof}

\subsection{Proof of \texorpdfstring{\Cref{prop:approximate_independence_of_windows_around_hits}}{approximate independence of the windows around hits}}\label{sec:proof_of_approximate_independence_of_windows_around_hits}

\begin{proof}
	Recall that $i$, $m$, and $(\mbf{y}^{(i,m')})_{m'<m}$ are fixed as in \Cref{sec:approximation_of_the_trajectory_around_hits}, and write $h^*\eqdef\hitTimeComp{\iota}{i}{m}$.

	The term $\mathrm{TV}^{(i,m)}_1$ in~\eqref{eqn:decomposition_of_per_hit_contributions_into_mixing_and_avoidance_terms:mixing_term} compares the law of the window $\hat{Y}^{(i,m)}$ given $\avAllSeg{i}\cap\pinWindows{i}{m}\cap\hitSeg{i}$ with its law given $\avWindow{i}{m}\cap\hitSegWindow{i}{m}$.
	\Cref{lem:mixing_under_avoidance}, applied to the stationary segment $Y^{(i)}$ on $\msf{T}\equiv\ordComp{i}$, bounds it under the identifications
	\begin{gather}
		\msf{S}_1\equiv\ordComp{i}\setminus\window{h^*}{\widthFixed}
		,\quad
		\msf{V}_1\equiv\forbiddenSet
		,\quad
		\msf{S}_2\equiv\ordCompInt{i}\setminus(\hitSetComp{\iota}{i}\cup\window{h^*}{\widthFixed})
		,\quad
		\msf{V}_2\equiv\actFixed
		,
		\label{eqn:approximate_independence_of_windows_around_hits:def_of_times}
		\\
		\nonumber
		\delta\equiv\delta^*
		,\quad
		[\msf{s}_{-}:\msf{s}_{+}]\equiv\window{h^*}{\widthFixed}
		,
		\quad
		\mcEin\equiv\avWindow{i}{m}\cap\hitSegWindow{i}{m}
		,\quad
		\mcEex\equiv\pinWindows{i}{m}\cap\bigl(\cap_{m'\neq m}\hitSegWindow{i}{m'}\bigr)
		.
	\end{gather}
	To see this, note that $\traj{\msf{W}}{[\msf{s}_-:\msf{s}_+]}$ coincides with the window $\hat{Y}^{(i,m)}$ in~\eqref{eqn:definition_of_trajectory_segment_around_hit} up to the deterministic time shift $s=t-h^*$, which does not affect total variation distances between its conditional laws.
	The lemma thus bounds the distance between this window's law given $\mcEin\cap\mcEex\cap\mcAex$ and that given $\mcEin$.
	These conditioning events equal those in $\mathrm{TV}^{(i,m)}_1$; this is immediate for $\mcEin$, and follows for $\mcEin\cap\mcEex\cap\mcAex$ because, for $\mcAex$ as in~\eqref{eqn:mixing_under_avoidance:avoidance_event},
	\begin{equation}
		\mcAex \cap \avWindow{i}{m}
		=
		\avAllSeg{i}
		,
	\end{equation}
	while the hitting events of $\mcEin$ and $\mcEex$ together give $\hitSeg{i}$ in~\eqref{eqn:definition_of_avoidance_event_components_for_a_single_component}.
	Hence $\mcEin\cap\mcEex\cap\mcAex = \avAllSeg{i} \cap \pinWindows{i}{m} \cap \hitSeg{i}$ as required.
	\Cref{lem:mixing_under_avoidance}'s conclusion~\eqref{eqn:mixing_under_avoidance} is then exactly~\eqref{eqn:approximate_independence_of_windows_around_hits} as $\cup_j\msf{V}_j=\forbiddenSet\cup\actFixed$.
	It remains to check its hypotheses.

	As required, $[\msf{s}_-:\msf{s}_+]$ lies in component $i$, being a time window around a hitting time in that component's interior, and the sets $\msf{S}_1$ and $\msf{S}_2$ are disjoint from the window by construction.
	The event $\mcEin$ is $\traj{\msf{W}}{[\msf{s}_-:\msf{s}_+]}$-measurable, as its two events, defined in~\eqref{eqn:definition_of_avoidance_event_components_for_a_single_component} and~\eqref{eqn:definition_of_hitting_and_avoidance_event_around_single_hit}, constrain $Y^{(i)}$ only on the time window around $h^*$.
	The full conditioning $\mcEin\cap\mcEex\cap\mcAex$ has positive probability by \Cref{lem:rewrite_of_single_hit_distance}, which applies for $(\mbf{y}^{(i,m')})_{m'<m}$ fixed as in \Cref{sec:approximation_of_the_trajectory_around_hits}.

	Finally, $\mcEex$ is $\traj{\msf{W}}{\msf{T}\setminus(\msf{s}_--\delta^*:\msf{s}_++\delta^*)}$-measurable, since $\mcEex$ constrains $Y^{(i)}$ only on windows other than $(i,m)$, separated from it by at least $\delta^*$ steps when $\iota\in\sepRecords{i}$ by~\eqref{eqn:definition_of_event_on_which_hitting_times_are_well_separated}.
	\Cref{lem:mixing_under_avoidance} therefore yields~\eqref{eqn:approximate_independence_of_windows_around_hits}.
\end{proof}

\subsection{Proof of \texorpdfstring{\Cref{lem:removing_avoidance_event}}{removing the avoidance event}}\label{sec:proof_of_removing_avoidance_event}

\begin{proof}
	Recall that $i$ and $m$ are fixed as in \Cref{sec:approximation_of_the_trajectory_around_hits}, and write $h^*\eqdef\hitTimeComp{\iota}{i}{m}\in\ordCompInt{i}$ (by~\eqref{eqn:definition_of_hits_of_iota}).

	The term $\mathrm{TV}^{(i,m)}_2$ in~\eqref{eqn:decomposition_of_per_hit_contributions_into_mixing_and_avoidance_terms:mixing_term} compares the law of a window given $\avWindow{i}{m}\cap\hitSegWindow{i}{m}$ with that given only $\hitSegWindow{i}{m}$.
	Both of these events have positive probability by \Cref{lem:decomposition_into_single_hit_contributions}, because they contain $\avSeg{i}\cap\recordEvSeg{i}$.
	Indeed, this event equals $\avAllSeg{i}\cap\hitSeg{i}$ by~\eqref{eqn:rewrite_of_single_hit_distance:set_equality_intersection}, while $\hitSeg{i}\subseteq\hitSegWindow{i}{m}$ and $\avAllSeg{i}\subseteq\avWindow{i}{m}$ by construction (examine~\eqref{eqn:definition_of_avoidance_event_for_Y},~\eqref{eqn:definition_of_avoidance_event_components_for_a_single_component} and~\eqref{eqn:definition_of_hitting_and_avoidance_event_around_single_hit} specifically).
	The total variation distance between the window's conditional laws is therefore bounded by the conditional probability that $\avWindow{i}{m}$ fails (\Cref{lem:TV_distance_under_different_conditionings}):
	\begin{equation}
		\label{eqn:removing_avoidance_event:bound_by_visitation_probability}
		\mathrm{TV}^{(i,m)}_2
		\leq
		\condProbbig{(\avWindow{i}{m})^{\mathrm{c}}}{\hitSegWindow{i}{m}}
		.
	\end{equation}
	
	On $\hitSegWindow{i}{m}$, the chain hits a target state at $h^*$.
	The event $\avWindow{i}{m}$ meanwhile requires the window to avoid the forbidden set at each time, and the target set at interior times other than $\iota$'s hitting times (which includes $h^*$).
	Conditional on hitting the target set at $h^*$, the window automatically avoids the forbidden set there (these sets being disjoint by \Cref{asm:main_assumption:disjointness}), while the remaining avoidance constraints fail whenever the window hits the target or forbidden set at a time other than $h^*$, so
	\begin{equation}
		\label{eqn:removing_avoidance_event:event_inclusion}
		\condProbbig{(\avWindow{i}{m})^{\mathrm{c}}}{\hitSegWindow{i}{m}}
		\leq
		\condProbbig{\exists t\in\window{h^*}{\widthFixed}\setminus\{h^*\}:Y^{(i)}_t\in\forbiddenSet\cup\actFixed}{\hitSegWindow{i}{m}}
		.
	\end{equation}

	\Cref{lem:bound_on_visitation_probability}, applied to the stationary segment $Y^{(i)}$ on $\msf{T}\equiv\ordComp{i}$, bounds the right-hand side of~\eqref{eqn:removing_avoidance_event:event_inclusion} under the identifications
	\begin{equation}
		\msf{S}\equiv\window{h^*}{\widthFixed}\setminus\{h^*\}
		,\quad
		\msf{V}\equiv\forbiddenSet\cup\actFixed
		,\quad
		\mcE\equiv\hitSegWindow{i}{m}
		.
	\end{equation}
	As required, $\msf{S}$ lies in $\msf{T}$ since it is a time window around a hitting time $h^*$ in component $i$'s interior, which lies in that component by construction in~\eqref{eqn:definition_of_interior_ordered_component}.
	Moreover, $\mcE$ is $\traj{\msf{W}}{\msf{S}^{\mathrm{c}}}$-measurable as it constrains the segment only at $h^*$, which by construction is not in $\msf{S}$ (removed in~\eqref{eqn:removing_avoidance_event:event_inclusion}).
	Finally, $\mcE$ has positive probability, given by $\Pi^Q_{\hitVertexComp{\iota}{i}{m}}$ by stationarity (recall the definition~\eqref{eqn:definition_of_avoidance_event_components_for_a_single_component}), hence positive by irreducibility.

	\Cref{lem:bound_on_visitation_probability}'s conclusion thus bounds the right-hand side of~\eqref{eqn:removing_avoidance_event:event_inclusion} by $2\widthFixed\chi_Q\statWeight{\forbiddenSet\cup\actFixed}$ (since $|\msf{S}|=2\widthFixed$), giving~\eqref{eqn:removing_avoidance_event} upon substitution in~\eqref{eqn:removing_avoidance_event:bound_by_visitation_probability}.
\end{proof}
 \section{Total variation distance lemmas}
\label{sec:total_variation_lemmas}

We collect properties of total variation distance.

\subsection{Elementary properties}

\begin{lemma}
	[Subadditivity of total variation distance for product measures]
	\label{lem:subadditivity_of_total_variation}
	Let $L\in\mbbN$.
	For $i\in [L]$, let $X_i$ and $Y_i$ be two random variables taking values in the same countable set.
	Then, for any probability measures $\mbbP^{(1)}$ and $\mbbP^{(2)}$,
	\begin{equation}
		\TV{
			\otimes_i \lawUnder{X_i}{\mbbP^{(1)}}
			-
			\otimes_i \lawUnder{Y_i}{\mbbP^{(2)}}
		}
		\leq
		\sum_i
		\TV{
			\lawUnder{X_i}{\mbbP^{(1)}}
			-
			\lawUnder{Y_i}{\mbbP^{(2)}}
		}
		.
	\end{equation}
\end{lemma}
\begin{proof}
	This is the total variation bound in~\cite[Proposition~A.1.1]{barbour1992poisson}, applied with laws $\mu_i\equiv \lawUnder{X_i}{\mbbP^{(1)}}$ and $\nu_i\equiv \lawUnder{Y_i}{\mbbP^{(2)}}$.
\end{proof}

\begin{lemma}
	[Data processing inequality]
	\label{lem:data_processing_inequality}
	Let $X$ and $Y$ be random variables taking values in the same countable set, and let $g$ be a function on that set.
	Then, for any probability measures $\mbbP^{(1)}$ and $\mbbP^{(2)}$,
	\begin{equation}
		\TV{
			\lawUnder{g(X)}{\mbbP^{(1)}}
			-
			\lawUnder{g(Y)}{\mbbP^{(2)}}
		}
		\leq
		\TV{
			\lawUnder{X}{\mbbP^{(1)}}
			-
			\lawUnder{Y}{\mbbP^{(2)}}
		}
		.
	\end{equation}
\end{lemma}
\begin{proof}
	This is~\cite[Lemma~4.1.19]{roch2024modern}, applied with laws $\mu_X\equiv\lawUnder{X}{\mbbP^{(1)}}$ and $\mu_Y\equiv\lawUnder{Y}{\mbbP^{(2)}}$, and map $h\equiv g$, which is measurable as its domain is countable.
\end{proof}

\subsection{Conditioning and joint laws}

\begin{lemma}
	\label{lem:TV_distance_under_different_conditionings}
	For any events $\mcE\subset \mcE'$ with $\mbbP[\mcE]>0$,
	\begin{equation}
		\label{eqn:TV_distance_under_different_conditionings}
		\TV{
			\mbbP[\,\cdot\,\mid \mcE]
			-
			\mbbP[\,\cdot\,\mid \mcE']
		}
		\leq
		\condProb{\mcE^{\mathrm{c}}}{\mcE'}
		.
	\end{equation}
\end{lemma}
\begin{proof}
	We may assume $\mbbP[\mcE'\cap \mcE^{\mathrm{c}}]>0$, as the two conditionings otherwise coincide.

	The conditioning on $\mcE'$ can be written as a mixture of conditioning on $\mcE'\cap \mcE$ and conditioning on $\mcE'\cap \mcE^{\mathrm{c}}$ using the law of total probability.
	The former is just $\mcE$ since $\mcE\subset \mcE'$, so
	\begin{align}
		\mbbP[\,\cdot\,\mid \mcE']
		&
		=
		\condProb{\mcE}{\mcE'}
		\mbbP[\,\cdot\,\mid \mcE]
		+
		\condProb{\mcE^{\mathrm{c}}}{\mcE'}
		\mbbP[\,\cdot\,\mid \mcE'\cap \mcE^{\mathrm{c}}]
		\nonumber
		\\
		&
		=
		\mbbP[\,\cdot\,\mid \mcE]
		+
		\condProb{\mcE^{\mathrm{c}}}{\mcE'}
		\bigl(
		\mbbP[\,\cdot\,\mid \mcE'\cap \mcE^{\mathrm{c}}]
		-
		\mbbP[\,\cdot\,\mid \mcE]
		\bigr)
		,
		\label{eqn:TV_distance_under_different_conditionings:mixture}
	\end{align}
	where the second equality uses $\condProb{\mcE}{\mcE'}=1-\condProb{\mcE^{\mathrm{c}}}{\mcE'}$.
	Rearranging~\eqref{eqn:TV_distance_under_different_conditionings:mixture} and taking the total variation distance proves~\eqref{eqn:TV_distance_under_different_conditionings} as $\TV{\mbbP[\,\cdot\,\mid \mcE'\cap \mcE^{\mathrm{c}}]-\mbbP[\,\cdot\,\mid \mcE]}$ is at most $1$ being a total variation distance.
\end{proof}

\begin{lemma}
	\label{lem:total_variation_bound_for_conditional_distributions}
	Let $X$ be a random variable taking values in a countable set, and let $\mcE$ be an event.
	For any two probability measures $\mbbP^{(1)}$ and $\mbbP^{(2)}$ with $\mbbP^{(1)}[\mcE]>0$ and $\mbbP^{(2)}[\mcE]>0$,
	\begin{equation}
		\label{eqn:total_variation_bound_for_conditional_distributions}
		\TV{
			\conditionalLawUnder{X}{\mcE}{\mbbP^{(1)}} - \conditionalLawUnder{X}{\mcE}{\mbbP^{(2)}}
		}
		\leq
		\frac{1}{\mbbP^{(2)}[\mcE]}
		\sum_{x}
		\bigl|
			\mbbP^{(1)}\bigl[\mcE\cap \{X=x\}\bigr]
			-
			\mbbP^{(2)}\bigl[\mcE\cap \{X=x\}\bigr]
		\bigr|
		.
	\end{equation}
\end{lemma}
\begin{proof}
	Using that $\TV{\mu-\nu}=(1/2)\sum_x |\mu(x)-\nu(x)|$ for two distributions $\mu,\nu$ on a countable set,
	\begin{align}
		 &
		2
		\TV[\big]{
			\conditionalLawUnder{X}{\mcE}{\mbbP^{(1)}} - \conditionalLawUnder{X}{\mcE}{\mbbP^{(2)}}
		}
		=
		\sum_{x}
		\Bigl|
			\frac{\mbbP^{(1)}\bigl[\mcE\cap \{X=x\}\bigr]}{\mbbP^{(1)}[\mcE]}
			-
			\frac{\mbbP^{(2)}\bigl[\mcE\cap \{X=x\}\bigr]}{\mbbP^{(2)}[\mcE]}
		\Bigr|
		\nonumber
		\\
		 &
		 \qquad
		\leq
		\mbbP^{(1)}[\mcE]
		\Bigl|
			\frac{1}{\mbbP^{(1)}[\mcE]}
			-
			\frac{1}{\mbbP^{(2)}[\mcE]}
		\Bigr|
		+
		\frac{1}{\mbbP^{(2)}[\mcE]}
		\sum_{x}
		\bigl|
			\mbbP^{(1)}\bigl[\mcE\cap \{X=x\}\bigr]
			-
			\mbbP^{(2)}\bigl[\mcE\cap \{X=x\}\bigr]
		\bigr|
		.
		\label{eqn:total_variation_bound_for_conditional_distributions:triangle_inequality_application}
	\end{align}
	Here the inequality adds and subtracts $\mbbP^{(1)}[\mcE\cap\{X=x\}]/\mbbP^{(2)}[\mcE]$, applies the triangle inequality, and sums $\sum_x\mbbP^{(1)}[\mcE\cap\{X=x\}]=\mbbP^{(1)}[\mcE]$ in the first resulting term.

	For the first term on the right-hand side of~\eqref{eqn:total_variation_bound_for_conditional_distributions:triangle_inequality_application},
	\begin{align}
		\mbbP^{(1)}[\mcE]
		\Bigl|
		\frac{1}{\mbbP^{(1)}[\mcE]}
		-
		\frac{1}{\mbbP^{(2)}[\mcE]}
		\Bigr|
		 &
		=
		\Bigl|
		\frac{\mbbP^{(2)}[\mcE]-\mbbP^{(1)}[\mcE]}{\mbbP^{(2)}[\mcE]}
		\Bigr|
		\nonumber
		\\
		 &
		\leq
		\frac{1}{\mbbP^{(2)}[\mcE]}
		\sum_{x}
		\bigl|
			\mbbP^{(2)}\bigl[\mcE\cap \{X=x\}\bigr]
			-
			\mbbP^{(1)}\bigl[\mcE\cap \{X=x\}\bigr]
		\bigr|
		,
		\label{eqn:total_variation_bound_for_conditional_distributions:first_term_bound}
	\end{align}
	where the inequality writes each $\mbbP^{(j)}[\mcE]$ as $\sum_x\mbbP^{(j)}[\mcE\cap\{X=x\}]$ by the law of total probability and applies the triangle inequality.
	Combination of~\eqref{eqn:total_variation_bound_for_conditional_distributions:triangle_inequality_application} and~\eqref{eqn:total_variation_bound_for_conditional_distributions:first_term_bound} yields~\eqref{eqn:total_variation_bound_for_conditional_distributions} after dividing both sides by $2$.
\end{proof}

\begin{lemma}
	\label{lem:total_variation_distance_joint_distribution_basic}
	Let $\mbbP$ and $\mbbQ$ be probability measures and, for $i=1,2$, let $X_i$ be a random variable under $\mbbP$ and $Y_i$ under $\mbbQ$, with $X_i$ and $Y_i$ taking values in a common countable set.
	Let $\smash[b]{\kappa^{\mbbQ}_{Y_2\mid Y_1}(\,\cdot\,)}$ be a kernel satisfying $\kappa^{\mbbQ}_{Y_2\mid Y_1}(Y_1) = \conditionalLawUnder{Y_2}{Y_1}{\mbbQ}$ almost surely under $\mbbQ$.
	Then
	\begin{align}
		\label{eqn:total_variation_distance_joint_distribution_basic}
		 &
		\TV{
			\lawUnder{(X_1,X_2)}{\mbbP}
			-
			\lawUnder{(Y_1,Y_2)}{\mbbQ}
		}
		\\
		 &
		\leq
		\TV{
			\lawUnder{X_1}{\mbbP}
			-
			\lawUnder{Y_1}{\mbbQ}
		}
		+
		\mbbE_{\mbbP}[
			\TV{
				\conditionalLawUnder{X_2}{X_1}{\mbbP}
				-
				\kappa^{\mbbQ}_{Y_2\mid Y_1}(X_1)
			}
		]
		.
		\nonumber
	\end{align}
\end{lemma}
\begin{proof}
	We couple $\lawUnder{(X_1,X_2)}{\mbbP}$ and $\lawUnder{(Y_1,Y_2)}{\mbbQ}$ as follows.
	(i) Sample $(X_1,Y_1)$ from a maximal coupling of $\lawUnder{X_1}{\mbbP}$ and $\lawUnder{Y_1}{\mbbQ}$, which exists by~\cite[Theorem~7.7(b)]{polyanskiy2025information} (its assumption holds because the diagonal of a countable set is measurable).
	(ii) If $X_1 = Y_1$, sample $(X_2,Y_2)$ from a maximal coupling of $\conditionalLawUnder{X_2}{X_1}{\mbbP}$ and $\conditionalLawUnder{Y_2}{Y_1}{\mbbQ}$; otherwise, sample them independently from these laws.
	Let $\tilde{\mbbP}$ denote the resulting probability measure.

	By the coupling inequality~\cite[Lemma~4.1.11]{roch2024modern} applied under $\tilde{\mbbP}$,
	\begin{align}
		\nonumber
		\TV{
			\lawUnder{(X_1,X_2)}{\mbbP}
			-
			\lawUnder{(Y_1,Y_2)}{\mbbQ}
		}
		&
		\leq
		\tilde{\mbbP}[(X_1,X_2)\neq (Y_1,Y_2)]
		\\
		&
		=
		\tilde{\mbbP}[X_1 \neq Y_1] + \tilde{\mbbP}[X_1 = Y_1, X_2\neq Y_2]
		.
		\label{eqn:total_variation_distance_joint_distribution_basic:coupling_bound}
	\end{align}
	Here, $\tilde{\mbbP}[X_1\neq Y_1]$ equals the first term of~\eqref{eqn:total_variation_distance_joint_distribution_basic}'s bound by maximality of the coupling in (i), so it remains to bound $\tilde{\mbbP}[X_1 = Y_1, X_2\neq Y_2]$.

	Conditioning this probability on $(X_1,Y_1)$ using the tower property and using maximality of the coupling in (ii) on $\{X_1=Y_1\}$,
	\begin{align}
		\label{eqn:total_variation_distance_joint_distribution_basic:second_stage_identity}
		\tilde{\mbbP}[X_1 = Y_1, X_2\neq Y_2]
		 &
		=
		\mbbE_{\tilde{\mbbP}}[
			\indicator{X_1=Y_1}
			\tilde{\mbbP}[X_2 \neq Y_2\mid X_1,Y_1]
		]
		\nonumber
		\\
		 &
		=
		\mbbE_{\tilde{\mbbP}}[
			\indicator{X_1=Y_1}
			\TV{
				\conditionalLawUnder{X_2}{X_1}{\mbbP}
				-
				\conditionalLawUnder{Y_2}{Y_1}{\mbbQ}
			}
		]
		\nonumber
		\\
		 &
		=
		\mbbE_{\tilde{\mbbP}}[
			\indicator{X_1=Y_1}
			\TV{
				\conditionalLawUnder{X_2}{X_1}{\mbbP}
				-
				\kappa^{\mbbQ}_{Y_2\mid Y_1}(X_1)
			}
		]
		,
	\end{align}
	where the third equality uses the hypothesis to identify $\kappa^{\mbbQ}_{Y_2\mid Y_1}(Y_1)$ after substituting $Y_1$ for $X_1$ under the indicator.
	Bounding $\indicator{X_1=Y_1}\leq 1$ in~\eqref{eqn:total_variation_distance_joint_distribution_basic:second_stage_identity} leaves an $X_1$-measurable integrand, whose expectations under $\tilde{\mbbP}$ and under $\mbbP$ agree as the two measures share the $X_1$-marginal by construction, so
	\begin{equation}
		\label{eqn:total_variation_distance_joint_distribution_basic:second_stage_bound}
		\tilde{\mbbP}[X_1 = Y_1, X_2\neq Y_2]
		\leq
		\mbbE_{\mbbP}[
			\TV{
				\conditionalLawUnder{X_2}{X_1}{\mbbP}
				-
				\kappa^{\mbbQ}_{Y_2\mid Y_1}(X_1)
			}
		]
		.
	\end{equation}
	Substituting~\eqref{eqn:total_variation_distance_joint_distribution_basic:second_stage_bound} into~\eqref{eqn:total_variation_distance_joint_distribution_basic:coupling_bound} proves~\eqref{eqn:total_variation_distance_joint_distribution_basic}.
\end{proof}

\begin{lemma}
	\label{lem:total_variation_distance_joint_distribution_independent_RVs}
	Let $L\in\mbbN$.
	For $k\in[L]$, let $X_k$ be a random variable taking values in a countable set and $Q_k$ a probability measure on that set.
	Then, for any probability measure $\mbbP$,
	\begin{equation}
		\label{eqn:total_variation_distance_joint_distribution_independent_RVs}
		\TV[\big]{
			\law{(X_k)_k}
			-
			\otimes_{k} Q_k
		}
		\leq
		\sum_{k}
		\mbbE\Bigl[
			\TV[\big]{
				\conditionalLaw{X_k}{(X_l)_{l<k}}
				-
				Q_k
			}
		\Bigr]
		,
	\end{equation}
	where the $k=1$ term conditions on the empty family and so equals $\TV{\law{X_1}-Q_1}$.
\end{lemma}
\begin{proof}
	For $L=0$ both sides of~\eqref{eqn:total_variation_distance_joint_distribution_independent_RVs} vanish, and for $L=1$ it is an identity.

	For $L\geq 2$ we argue by induction.
	The base case $L=2$ is \Cref{lem:total_variation_distance_joint_distribution_basic} applied with the measures $\mbbP$, $X_1$, and $X_2$ as here, $\mbbQ\equiv Q_1\otimes Q_2$, $Y_1$ and $Y_2$ the coordinates of $\mbbQ$, and $\kappa^{\mbbQ}_{Y_2\mid Y_1}\equiv Q_2$, the latter satisfying the hypothesis by construction.

	For $L\geq 3$, assume the lemma holds up to $L-1$.
	We reduce to this case by separating $X_1$ from the remaining variables, applying the induction hypothesis at $L=2$ to $X_1$ and $(X_k)_{2\leq k\leq L}$ with the measures $Q_1$ and $\otimes_{2\leq k\leq L}Q_k$, so that
	\begin{align}
		\nonumber
		 &
		\TV[\big]{
			\law{(X_k)_k}
			-
			\otimes_k Q_k
		}
		\\
		 &
		 \quad
		\leq
		\TV[\big]{
			\law{X_1}
			-
			Q_1
		}
		+
		\mbbE\Bigl[
			\TV[\big]{
				\conditionalLaw{(X_k)_{2\leq k\leq L}}{X_1}
				-
				\otimes_{2\leq k\leq L} Q_k
			}
		\Bigr]
		.
		\label{eqn:total_variation_distance_joint_distribution_independent_RVs:peeling}
	\end{align}
	The integrand in~\eqref{eqn:total_variation_distance_joint_distribution_independent_RVs:peeling}'s expectation is the left-hand side of~\eqref{eqn:total_variation_distance_joint_distribution_independent_RVs} for the $L-1$ variables $(X_k)_{2\leq k\leq L}$ and the measures $(Q_k)_{2\leq k\leq L}$, under the conditional measure given $X_1$.
	The induction hypothesis at $L-1$ therefore bounds it almost surely by
	\begin{equation}
		\label{eqn:total_variation_distance_joint_distribution_independent_RVs:induction_hypothesis}
		\sum_{k\geq2}
		\mbbE\Bigl[
			\TV[\big]{
				\conditionalLaw{X_k}{(X_l)_{l<k}}
				-
				Q_k
			}
			\bigm|
			X_1
		\Bigr]
		,
	\end{equation}
	where conditioning on $(X_l)_{2\leq l<k}$ given $X_1$ amounts to conditioning on $(X_l)_{l<k}$.
	Substituting~\eqref{eqn:total_variation_distance_joint_distribution_independent_RVs:induction_hypothesis} into~\eqref{eqn:total_variation_distance_joint_distribution_independent_RVs:peeling} and using the tower property proves~\eqref{eqn:total_variation_distance_joint_distribution_independent_RVs}.
\end{proof}
 
\section*{Acknowledgements}
This work is part of Valuable AI, a research collaboration between the Eindhoven University of Technology and the Koninklijke KPN N.V. Parts of this research have been funded by the EAISI's IMPULS program, and by Holland High Tech | TKI HTSM via the PPS allowance scheme for public-private partnerships. 
\section*{Declaration of generative AI and AI-assisted technologies in the manuscript preparation process}
During the preparation of this work the authors used Qwen 3.8 27B and Claude Opus 4.8--5 to review proofs and writing, and to assist with literature search.
After using this tool/service, the authors reviewed and edited the content as needed and take full responsibility for the content of the published article.


\begin{thebibliography}{10}
\expandafter\ifx\csname url\endcsname\relax
  \def\url#1{\texttt{#1}}\fi
\expandafter\ifx\csname urlprefix\endcsname\relax\def\urlprefix{URL }\fi
\expandafter\ifx\csname href\endcsname\relax
  \def\href#1#2{#2} \def\path#1{#1}\fi

\bibitem{AldousBrown:1993:Inequalities}
D.~J. Aldous, M.~Brown, Inequalities for rare events in time-reversible
  {M}arkov chains {II}, Stochastic Processes and their Applications 44~(1)
  (1993) 15--25.
\newblock \href {https://doi.org/10.1016/0304-4149(93)90035-3}
  {\path{doi:10.1016/0304-4149(93)90035-3}}.

\bibitem{Erhardsson:1999:Compound}
T.~Erhardsson, Compound {Poisson} approximation for {Markov} chains using
  stein's method, The Annals of Probability 27~(1) (1999) 565--596.

\bibitem{Hsiau:1997:Compound}
S.-R. Hsiau, Compound {Poisson} limit theorems for {Markov} chains, Journal of
  Applied Probability 34~(1) (1997) 24--34.

\bibitem{BarbourMansson:2002:Compound}
A.~D. Barbour, M.~M{\aa}nsson, Compound {P}oisson process approximation, The
  Annals of Probability 30~(3) (2002) 1492--1537.
\newblock \href {https://doi.org/10.1214/aop/1029867135}
  {\path{doi:10.1214/aop/1029867135}}.

\bibitem{reinert1998compound}
G.~Reinert, S.~Schbath, Compound {P}oisson and {P}oisson process approximations
  for occurrences of multiple words in {M}arkov chains, Journal of
  Computational Biology 5~(2) (1998) 223--253.
\newblock \href {https://doi.org/10.1089/cmb.1998.5.223}
  {\path{doi:10.1089/cmb.1998.5.223}}.

\bibitem{AbadiVergne:2008:Sharp}
M.~Abadi, N.~Vergne, Sharp errors for point-wise {P}oisson approximations in
  mixing processes, Nonlinearity 21~(12) (2008) 2871--2885.
\newblock \href {https://doi.org/10.1088/0951-7715/21/12/008}
  {\path{doi:10.1088/0951-7715/21/12/008}}.

\bibitem{ChenXia:2004:Palm}
L.~H.~Y. Chen, A.~Xia, Stein's method, {P}alm theory and {P}oisson process
  approximation, The Annals of Probability 32~(3B) (2004) 2545--2569.
\newblock \href {https://doi.org/10.1214/009117904000000027}
  {\path{doi:10.1214/009117904000000027}}.

\bibitem{GalloHaydnVaienti:2021:Visits}
S.~Gallo, N.~Haydn, S.~Vaienti, Number of visits in arbitrary sets for
  {$\phi$}-mixing dynamics, Annales de l'Institut Henri Poincar\'{e},
  Probabilit\'{e}s et Statistiques 60~(2) (2024) 1150--1187.
\newblock \href {https://doi.org/10.1214/22-AIHP1350}
  {\path{doi:10.1214/22-AIHP1350}}.

\bibitem{LucariniEtAl:2016:Extremes}
V.~Lucarini, D.~Faranda, A.~C.~M. Freitas, J.~M. Freitas, M.~Holland, T.~Kuna,
  M.~Nicol, M.~Todd, S.~Vaienti, Extremes and Recurrence in Dynamical Systems,
  Pure and Applied Mathematics, John Wiley \& Sons, 2016.
\newblock \href {https://doi.org/10.1002/9781118632321}
  {\path{doi:10.1002/9781118632321}}.

\bibitem{Vigon:2011:Homogeneous}
V.~Vigon, ({H}omogeneous) {M}arkovian bridges, Annales de l'Institut Henri
  Poincar\'{e}, Probabilit\'{e}s et Statistiques 47~(3) (2011) 875--916.
\newblock \href {https://doi.org/10.1214/10-AIHP391}
  {\path{doi:10.1214/10-AIHP391}}.

\bibitem{Chung:1967:Markov}
K.~L. Chung, {M}arkov Chains with Stationary Transition Probabilities, 2nd
  Edition, no. 104 in Grundlehren der mathematischen Wissenschaften, Springer,
  1967.
\newblock \href {https://doi.org/10.1007/978-3-642-62015-7}
  {\path{doi:10.1007/978-3-642-62015-7}}.

\bibitem{arratia1989two}
R.~Arratia, L.~Goldstein, L.~Gordon, Two moments suffice for {P}oisson
  approximations: the {C}hen--{S}tein method, The Annals of Probability 17~(1)
  (1989) 9--25.
\newblock \href {https://doi.org/10.1214/aop/1176991491}
  {\path{doi:10.1214/aop/1176991491}}.

\bibitem{Springer.ea:2024:Unsupervised}
S.~Springer, A.~Laio, V.~M. Galfi, V.~Lucarini, Unsupervised detection of
  large-scale weather patterns in the northern hemisphere via {M}arkov state
  modelling: from blockings to teleconnections, npj Climate and Atmospheric
  Science 7 (2024) 105.
\newblock \href {https://doi.org/10.1038/s41612-024-00659-5}
  {\path{doi:10.1038/s41612-024-00659-5}}.

\bibitem{Miloshevich.ea:2024:Extreme}
G.~Miloshevich, D.~Lucente, P.~Yiou, F.~Bouchet, Extreme heat wave sampling and
  prediction with analog {M}arkov chain and comparisons with deep learning,
  Environmental Data Science 3 (2024) e9.
\newblock \href {https://doi.org/10.1017/eds.2024.7}
  {\path{doi:10.1017/eds.2024.7}}.

\bibitem{Lorenz:1969:Atmospheric}
E.~N. Lorenz, Atmospheric predictability as revealed by naturally occurring
  analogues, Journal of the Atmospheric Sciences 26~(4) (1969) 636--646.
\newblock \href {https://doi.org/10.1175/1520-0469(1969)26<636:APARBN>2.0.CO;2}
  {\path{doi:10.1175/1520-0469(1969)26<636:APARBN>2.0.CO;2}}.

\bibitem{YiouDeandreis:2019:Stochastic}
P.~Yiou, C.~D{\'e}andr{\'e}is, Stochastic ensemble climate forecast with an
  analogue model, Geoscientific Model Development 12~(2) (2019) 723--734.
\newblock \href {https://doi.org/10.5194/gmd-12-723-2019}
  {\path{doi:10.5194/gmd-12-723-2019}}.

\bibitem{Platzer.ea:2021:Probability}
P.~Platzer, P.~Yiou, P.~Naveau, J.-F. Filipot, M.~Thi{\'e}baut, P.~Tandeo,
  Probability distributions for analog-to-target distances, Journal of the
  Atmospheric Sciences 78~(10) (2021) 3317--3335.
\newblock \href {https://doi.org/10.1175/JAS-D-20-0382.1}
  {\path{doi:10.1175/JAS-D-20-0382.1}}.

\bibitem{Wang.ea:2016:Overview}
J.~Wang, F.~Yang, T.~Chen, S.~L. Shah, An overview of industrial alarm systems:
  main causes for alarm overloading, research status, and open problems, IEEE
  Transactions on Automation Science and Engineering 13~(2) (2016) 1045--1061.
\newblock \href {https://doi.org/10.1109/TASE.2015.2464234}
  {\path{doi:10.1109/TASE.2015.2464234}}.

\bibitem{Venkatasubramanian.ea:2003:Review}
V.~Venkatasubramanian, R.~Rengaswamy, S.~N. Kavuri, K.~Yin, A review of process
  fault detection and diagnosis {P}art {III}: process history based methods,
  Computers \& Chemical Engineering 27~(3) (2003) 327--346.
\newblock \href {https://doi.org/10.1016/S0098-1354(02)00162-X}
  {\path{doi:10.1016/S0098-1354(02)00162-X}}.

\bibitem{blum1963strong}
J.~R. Blum, D.~L. Hanson, L.~H. Koopmans, On the strong law of large numbers
  for a class of stochastic processes, Zeitschrift f\"ur
  Wahrscheinlichkeitstheorie und Verwandte Gebiete 2~(1) (1963) 1--11.
\newblock \href {https://doi.org/10.1007/BF00535293}
  {\path{doi:10.1007/BF00535293}}.

\bibitem{Chen:1975:Poisson}
L.~H. Chen, {Poisson} approximation for dependent trials, The Annals of
  Probability 3~(3) (1975) 534--545.

\bibitem{roquain2007improved}
E.~Roquain, S.~Schbath, Improved compound {P}oisson approximation for the
  number of occurrences of any rare word family in a stationary {M}arkov chain,
  Advances in Applied Probability 39~(1) (2007) 128--140.
\newblock \href {https://doi.org/10.1239/aap/1175266472}
  {\path{doi:10.1239/aap/1175266472}}.

\bibitem{KiferRapaport:2014:Poisson}
Y.~Kifer, A.~Rapaport, Poisson and compound {P}oisson approximations in
  conventional and nonconventional setups, Probability Theory and Related
  Fields 160~(3--4) (2014) 797--831.
\newblock \href {https://doi.org/10.1007/s00440-013-0541-9}
  {\path{doi:10.1007/s00440-013-0541-9}}.

\bibitem{Sanders_2023}
J.~Sanders, A.~Van~Werde, Singular value distribution of dense random matrices
  with block {M}arkovian dependence, Stochastic Processes and their
  Applications 158 (2023) 453--504.
\newblock \href {https://doi.org/10.1016/j.spa.2023.01.001}
  {\path{doi:10.1016/j.spa.2023.01.001}}.

\bibitem{Nummelin:1984:General}
E.~Nummelin, General Irreducible {M}arkov Chains and Non-Negative Operators,
  no.~83 in Cambridge Tracts in Mathematics, Cambridge University Press, 1984.
\newblock \href {https://doi.org/10.1017/CBO9780511526237}
  {\path{doi:10.1017/CBO9780511526237}}.

\bibitem{levin2017markov}
D.~A. Levin, Y.~Peres, {M}arkov Chains and Mixing Times, 2nd Edition, American
  Mathematical Society, 2017.
\newblock \href {https://doi.org/10.1090/mbk/107} {\path{doi:10.1090/mbk/107}}.

\bibitem{BasrakSegers:2009:Regularly}
B.~Basrak, J.~Segers, Regularly varying multivariate time series, Stochastic
  Processes and their Applications 119~(4) (2009) 1055--1080.
\newblock \href {https://doi.org/10.1016/j.spa.2008.05.004}
  {\path{doi:10.1016/j.spa.2008.05.004}}.

\bibitem{JanssenSegers:2014:Markov}
A.~Janssen, J.~Segers, Markov tail chains, Journal of Applied Probability
  51~(4) (2014) 1133--1153.
\newblock \href {https://doi.org/10.1239/jap/1421763332}
  {\path{doi:10.1239/jap/1421763332}}.

\bibitem{planinic2023palm}
H.~Planini{\'c}, Palm theory for extremes of stationary regularly varying time
  series and random fields, Extremes 26~(1) (2023) 45--82.
\newblock \href {https://doi.org/10.1007/s10687-022-00447-5}
  {\path{doi:10.1007/s10687-022-00447-5}}.

\bibitem{MikoschWintenberger:2024:Extreme}
T.~Mikosch, O.~Wintenberger, Extreme Value Theory for Time Series: Models with
  Power-Law Tails, Springer Series in Operations Research and Financial
  Engineering, Springer, 2024.
\newblock \href {https://doi.org/10.1007/978-3-031-59156-3}
  {\path{doi:10.1007/978-3-031-59156-3}}.

\bibitem{ResnickZeber:2013:Clustering}
S.~I. Resnick, D.~Zeber, Clustering of {M}arkov chain exceedances, Bernoulli
  19~(4) (2013) 1419--1448.
\newblock \href {https://doi.org/10.3150/12-BEJSP08}
  {\path{doi:10.3150/12-BEJSP08}}.

\bibitem{ChampagnatVillemonais:2016:Exponential}
N.~Champagnat, D.~Villemonais, Exponential convergence to quasi-stationary
  distribution and {$Q$}-process, Probability Theory and Related Fields
  164~(1--2) (2016) 243--283.
\newblock \href {https://doi.org/10.1007/s00440-014-0611-7}
  {\path{doi:10.1007/s00440-014-0611-7}}.

\bibitem{ChampagnatVillemonais:2023:General}
N.~Champagnat, D.~Villemonais, General criteria for the study of
  quasi-stationarity, Electronic Journal of Probability 28 (2023) 1--84.
\newblock \href {https://doi.org/10.1214/22-EJP880}
  {\path{doi:10.1214/22-EJP880}}.

\bibitem{ColletMartinezSanMartin:2013:Quasi}
P.~Collet, S.~Mart{\'\i}nez, J.~San~Mart{\'\i}n, Quasi-Stationary
  Distributions: {M}arkov Chains, Diffusions and Dynamical Systems, Probability
  and Its Applications, Springer, 2013.
\newblock \href {https://doi.org/10.1007/978-3-642-33131-2}
  {\path{doi:10.1007/978-3-642-33131-2}}.

\bibitem{GlynnThorisson:2001:Taboo}
P.~W. Glynn, H.~Thorisson, Two-sided taboo limits for {M}arkov processes and
  associated perfect simulation, Stochastic Processes and their Applications
  91~(1) (2001) 1--20.
\newblock \href {https://doi.org/10.1016/S0304-4149(00)00050-8}
  {\path{doi:10.1016/S0304-4149(00)00050-8}}.

\bibitem{BassolsCornudellaCastro:2026:Conditional}
B.~Bassols~Cornudella, M.~M. Castro, Conditional stable laws and rare-event
  limits for absorbing {M}arkov chains (2026).
\newblock \href {http://arxiv.org/abs/2609.22499} {\path{arXiv:2609.22499}}.

\bibitem{chandgotia2014one}
N.~Chandgotia, G.~Han, B.~Marcus, T.~Meyerovitch, R.~Pavlov, One-dimensional
  {M}arkov random fields, {M}arkov chains and topological {M}arkov fields,
  Proceedings of the American Mathematical Society 142~(1) (2014) 227--242.
\newblock \href {https://doi.org/10.1090/S0002-9939-2013-11741-7}
  {\path{doi:10.1090/S0002-9939-2013-11741-7}}.

\bibitem{roch2024modern}
S.~Roch, Modern Discrete Probability: An Essential Toolkit, Cambridge Series in
  Statistical and Probabilistic Mathematics, Cambridge University Press, 2024.
\newblock \href {https://doi.org/10.1017/9781009305129}
  {\path{doi:10.1017/9781009305129}}.

\bibitem{Hofstad:2016:Random}
R.~van~der Hofstad, Random Graphs and Complex Networks, Vol.~1 of Cambridge
  Series in Statistical and Probabilistic Mathematics, Cambridge University
  Press, 2016.
\newblock \href {https://doi.org/10.1017/9781316779422}
  {\path{doi:10.1017/9781316779422}}.

\bibitem{Sanders:2020}
J.~Sanders, A.~Prouti{\`e}re, S.-Y. Yun, Clustering in block {M}arkov chains,
  The Annals of Statistics 48~(6) (2020) 3488--3512.
\newblock \href {https://doi.org/10.1214/19-AOS1939}
  {\path{doi:10.1214/19-AOS1939}}.

\bibitem{Zhang.ea:2020:Spectral}
A.~Zhang, M.~Wang, Spectral state compression of {Markov} processes, {IEEE}
  {Transactions} on {Information} {Theory} 66~(5) (2020) 3202--3231.

\bibitem{vanwerde2023matrix}
A.~Van~Werde, J.~Sanders, Sharp concentration for sums of matrices with
  {M}arkovian dependence through universality, Probability Theory and Related
  Fields 195~(3--4) (2026) 813--869.
\newblock \href {https://doi.org/10.1007/s00440-026-01482-0}
  {\path{doi:10.1007/s00440-026-01482-0}}.

\bibitem{barbour1992poisson}
A.~D. Barbour, L.~Holst, S.~Janson, {P}oisson Approximation, no.~2 in Oxford
  Studies in Probability, Clarendon Press, 1992.
\newblock \href {https://doi.org/10.1093/oso/9780198522355.001.0001}
  {\path{doi:10.1093/oso/9780198522355.001.0001}}.

\bibitem{polyanskiy2025information}
Y.~Polyanskiy, Y.~Wu, Information Theory: From Coding to Learning, Cambridge
  University Press, 2025.
\newblock \href {https://doi.org/10.1017/9781108966351}
  {\path{doi:10.1017/9781108966351}}.

\end{thebibliography}
\end{document}